%% file: main.tex
\pdfoutput=1
\documentclass[11pt]{article}

\usepackage[margin=1in]{geometry} % arXiv-friendly margin
\usepackage[T1]{fontenc}
\usepackage[utf8]{inputenc}
\usepackage{lmodern}              % robust Latin Modern fonts
\usepackage{microtype}
\usepackage{setspace}
\usepackage{parskip}              % readable paragraphs for preprints
\usepackage{amsmath,amssymb,amsfonts,amsthm,mathtools}
\usepackage{bm,bbm}
\numberwithin{equation}{section}

\usepackage{graphicx}
\usepackage{subcaption}
\usepackage{booktabs,longtable}
\usepackage{array}
\usepackage{enumitem}
\usepackage{xcolor}
\usepackage{caption}
\setlist[itemize]{leftmargin=1.5em,itemsep=0.2em,topsep=0.2em}
\setlist[enumerate]{leftmargin=1.7em,itemsep=0.2em,topsep=0.2em}

\usepackage[numbers,sort&compress]{natbib}
\usepackage[colorlinks=true,
            linkcolor=blue!50!black,
            citecolor=blue!50!black,
            urlcolor=blue!50!black]{hyperref}
\newcommand{\doi}[1]{doi: \begingroup\urlstyle{rm}\href{https://doi.org/#1}{\nolinkurl{#1}}\endgroup}
\usepackage[nameinlink,capitalise,noabbrev]{cleveref}

\theoremstyle{plain}
\newtheorem{theorem}{Theorem}[section]
\newtheorem{proposition}{Proposition}[section]
\newtheorem{lemma}{Lemma}[section]
\newtheorem{corollary}{Corollary}[section]

\theoremstyle{definition}

\newtheorem{assumption}{Assumption}[section]

\theoremstyle{remark}

\crefname{assumption}{Assumption}{Assumptions}
\Crefname{assumption}{Assumption}{Assumptions}
\crefname{theorem}{Theorem}{Theorems}
\Crefname{theorem}{Theorem}{Theorems}
\crefname{lemma}{Lemma}{Lemmas}
\Crefname{lemma}{Lemma}{Lemmas}
\crefname{proposition}{Proposition}{Propositions}
\Crefname{proposition}{Proposition}{Propositions}
\crefname{corollary}{Corollary}{Corollaries}
\Crefname{corollary}{Corollary}{Corollaries}
\crefname{definition}{Definition}{Definitions}
\Crefname{definition}{Definition}{Definitions}
\crefname{remark}{Remark}{Remarks}
\Crefname{remark}{Remark}{Remarks}
\crefname{example}{Example}{Examples}
\Crefname{example}{Example}{Examples}
\crefname{figure}{Figure}{Figures}
\Crefname{figure}{Figure}{Figures}
\crefname{subfigure}{Figure}{Figures}
\Crefname{subfigure}{Figure}{Figures}
\crefname{table}{Table}{Tables}
\Crefname{table}{Table}{Tables}
\crefname{subtable}{Table}{Tables}
\Crefname{subtable}{Table}{Tables}
\crefname{section}{Section}{Sections}
\Crefname{section}{Section}{Sections}
\crefname{subsection}{Section}{Sections}
\Crefname{subsection}{Section}{Sections}
\crefname{subsubsection}{Section}{Sections}
\Crefname{subsubsection}{Section}{Sections}
\crefname{appendix}{Appendix}{Appendices}
\Crefname{appendix}{Appendix}{Appendices}
\crefname{equation}{Equation}{Equations}
\Crefname{equation}{Equation}{Equations}

\newcommand{\R}{\mathbb{R}}
\newcommand{\E}{\mathbb{E}}
\newcommand{\Prob}{\mathbb{P}}

\newcommand{\Cov}{\operatorname{Cov}}
\newcommand{\ind}{\mathbbm{1}}

\newcommand{\pto}{\xrightarrow{\mathrm p}}

\usepackage{tikz,needspace,placeins,float,mathrsfs}
\usetikzlibrary{arrows.meta,calc,decorations.pathreplacing,positioning}
\DeclareMathOperator{\dist}{dist}
\DeclareMathOperator{\supp}{supp}
\newcommand{\manuscripttable}{\setlength{\tabcolsep}{4.2pt}\renewcommand{\arraystretch}{1.12}}
\title{\LARGE\normalfont Simultaneous Inference for Integral Curves of Noisy Vector Fields under Geometric Dependence}
\author{Soyeong Oh\quad Lyudmila Sakhanenko\thanks{Corresponding author.}\\[0.4em]
\small Department of Statistics and Probability, Michigan State University\\
\small \href{mailto:ohsoyeon@msu.edu}{ohsoyeon@msu.edu}\quad\href{mailto:sakhanen@msu.edu}{sakhanen@msu.edu}}
\date{December 2026}
\begin{document}
\maketitle
\begin{abstract}
Integral curves estimated from common noisy observations have joint uncertainty that marginal limits alone cannot describe. We establish a joint functional Gaussian limit for a fixed family of trajectories of kernel-estimated vector fields under independent uniform random design. The cross-covariance is an integral over matching sets of population paths, distinguishing isolated intersections from overlaps of positive measure. A finite-bandwidth bound accounts for nearby nonmatching portions. For contact inference at a prespecified point, normal projection eliminates the leading random-design signal. This cancellation permits feasible bias-corrected studentization with vanishing pilot bandwidths at least a fixed positive multiple of the main bandwidth, without requiring pointwise Hessian consistency. Under normal-space nondegeneracy, the resulting tests have asymptotically valid marginal $p$-values, yielding asymptotic false discovery rate control for declarations of noncontact in a fixed family by the Benjamini--Yekutieli procedure. The joint law characterizes limiting rejection behavior, while a noncentral chi-square limit describes directional local power and the resolution advantage over strict undersmoothing at the trajectory bias--variance balance. Synthetic experiments with successive alignments and spatially varying measurement covariance distinguish the effects of pilot variability, finite-bandwidth design variation and joint propagation. The adjustment improves calibration but substantial miscalibration and low near-contact power persist in some geometries.
\end{abstract}

\section{Introduction}

When several integral curves are estimated from the same noisy observations of a vector field, uncertainty in the field propagates to all the fitted curves. Their sampling errors can therefore be dependent even if the observations are independent. This problem arises in diffusion magnetic resonance imaging (dMRI), where local diffusion orientations are used to reconstruct white matter pathways \citep{Zhang2022TractographyReview}. Different pathways may cross or follow a common direction over an extended region before diverging. Such bottleneck configurations are a recognized source of ambiguity in tractography \citep{MaierHein2017Challenge,schilling2022prevalence}. Acquisition noise and preprocessing choices further affect the reliability of the reconstructed pathways \citep{DellAcqua2025,Schilling2026Preprocessing}. We study how common observations induce joint uncertainty in estimated pathways and how it affects inference on their contact with a prescribed point. This statistical question is distinct from establishing anatomical connectivity from diffusion measurements alone.

Several approaches to uncertainty quantification in diffusion imaging work at the level of local orientations or reconstructed pathways. For example, \citet{JonesPierpaoli2005} use the bootstrap to assess tracking variability, and \citet{ManzanoPatron2025} propagate posterior uncertainty in fiber orientations through probabilistic tractography. Neural representations of orientation distributions and multi-fiber models also facilitate estimation and uncertainty quantification for local diffusion parameters \citep{ConsagraNingRathi2024,ConsagraNingRathi2025}. These approaches characterize reconstruction uncertainty at the level of orientations or pathways. Our analysis instead concerns the joint sampling distribution of integral curves derived from a nonparametric field estimate shared across trajectories.

A mathematical basis for this problem is provided by \citet{koltchinskii2007integral}, who derive a functional Gaussian limit for an estimated integral curve and develop minimum-distance tests for contact with a prescribed set. Subsequent work addresses numerical approximation \citep{Sakhanenko2012Numerical} and extends trajectory inference to higher-order tensor and diffusion signal models \citep{CarmichaelSakhanenko2015HARDI,Sakhanenko2021HARDI}. More broadly, \citet{WeiPanaretos2018} study uncertainty in solutions of empirically estimated evolution equations, while \citet{DaiLi2024} construct confidence bands for regulatory functions in ordinary differential equation models. Recent work establishes confidence regions for a density gradient line, including a discussion of propagated bias correction \citep{AriasCastroQiao2026}, and simultaneous confidence tubes for an integral curve on a Riemannian manifold under passive and active sampling \citep{ChangHuMostajeran2026}. Our focus is not simultaneity over time along one curve alone, but the cross-covariance between curves and its consequences for simultaneous contact inference.

We observe a fixed collection of vector channels at common independent uniform random locations, allowing their measurement errors at each location to be dependent. Each population curve follows one of the fields from a prespecified initial point. Even for independent measurement errors across channels, kernel estimates constructed from common locations share random-design fluctuations. Conversely, correlated measurement errors need not induce nonzero limiting cross-covariance between curves with spatially separated paths. We derive a joint functional Gaussian limit and express its cross-covariance as an integral over the times at which one population path belongs to the other. The representation requires regularity and injectivity of the individual paths, but does not impose a finite-interval decomposition or other restrictions on the pairwise intersection sets. Isolated intersections yield zero limiting cross-covariance, whereas matching sets of positive measure may contribute through the propagated response second moments. A separate finite-bandwidth bound quantifies the role of spatial proximity.

At a prespecified target, we test the null hypothesis that a population curve contains the target against the alternative of noncontact. At an interior contact, minimization over time leads to a normal projection that removes the first-order tangential displacement. The variational equation also implies that the projection removes the leading random-design contribution. As a result, the covariance of the projected error can be estimated using scores linear in the observed responses, even when the bias estimate contributes to the limiting distribution. We estimate the smoothing bias using a local quadratic fit \citep{Lu1996Multivariate} and propagate it along the fitted curve, accounting for the pilot's contribution to the integrated influence covariance. Appropriate variance estimation after bias correction is well established for nonparametric pointwise inference \citep{CalonicoCattaneoFarrell2018,CalonicoCattaneoFarrell2022}. For integral curves, however, the pilot is evaluated along an estimated path and its error propagates through an estimated variational equation. We control these two effects directly and show that the projected procedure remains valid when the vanishing pilot bandwidth is at least a fixed positive multiple of the main bandwidth, without requiring pointwise Hessian consistency. The corrected trajectory has distinct kernel contributions from the design signal and the measurement error, but only the latter survives the projection. The resulting covariance adjustment can be essential for first-order calibration.

For a fixed family of contact hypotheses, marginal lower-tail validity suffices for asymptotic false discovery rate (FDR) control by the Benjamini--Yekutieli (BY) procedure \citep{benjamini2001control}, without estimating the off-diagonal covariance blocks. The off-diagonal blocks characterize dependence between contact statistics and their limiting rejection behavior under specified null and consistent fixed-alternative configurations. Unlike dependence-adaptive thresholding procedures such as conditional calibration \citep{fithian2022conditional}, the present rejection rule does not exploit an estimated dependence structure to increase power. The local noncentral chi-square law explains why equal-length displacements in different directions have different detection probabilities. At the trajectory bias--variance balance it also gives an asymptotic resolution advantage over strict undersmoothing. In contrast to locationwise tests of diffusion directions \citep{schwartzman2008false}, the units of inference here are trajectories. Rejections are declarations of noncontact. Nonrejection does not establish connectivity.

\Cref{sec:model} develops the joint trajectory limit and geometric covariance representation. \Cref{sec:dependent-fdr-main} establishes feasible contact inference, the marginal FDR guarantee and local power. \Cref{sec:numerical} examines finite-bandwidth dependence, compares corrected and uncorrected procedures with undersmoothing, and evaluates global- and mixed-null configurations under heterogeneous geometries and measurement distributions. The simulations also expose substantial finite-sample miscalibration in several adverse configurations. \Cref{sec:discussion} discusses the implications and limitations of the results. Supporting proofs and further numerical diagnostics are given in the appendices.

\section{Statistical Model and Joint Trajectory Asymptotics}\label{sec:model}
\subsection{Statistical model and kernel estimation}
\label{subsec:standing-assumptions}
The observation, smoothness, kernel, path and main-bandwidth conditions in this subsection are referred to as the standing conditions. They are imposed throughout the theory unless stated otherwise. Unless otherwise stated, limits are taken as the number of observations $n$ tends to infinity, with the time horizon $T>0$ and the initial points fixed.

Let $d\ge2$ be the spatial dimension, with $d=3$ in the diffusion-imaging examples. Let $G\subset\R^d$ be measurable and write $\operatorname{Leb}$ for Lebesgue measure. Choose $G_0\Subset G_1\Subset G$, where $G_1$ is open, $\overline{G_0}$ is compact in $G_1$ and $\overline{G_1}$ is compact in the interior of $G$. Write $\dist(\bm x,S)=\inf_{\bm y\in S}\|\bm x-\bm y\|$ for the distance from a point to a set. Spatial integrals without a specified domain are over $\R^d$. The notation $\|\cdot\|$ denotes the Euclidean norm for vectors and the induced operator norm for matrices. We use $\|\cdot\|_{\mathrm F}$ for the Frobenius norm and $\|\cdot\|_{\infty,S}$ for the supremum norm over a set $S$. For functions of time, the omitted domain in $\|\cdot\|_\infty$ is $[0,T]$. For a spatial kernel $Q$, write $\|Q\|_1=\int|Q|$ and $\|Q\|_\infty=\sup_{\bm x\in\R^d}|Q(\bm x)|$. The notation $\ind\{E\}$ denotes the indicator of an event or condition $E$. The same operator-norm convention applies to derivatives as multilinear maps. In proofs, $C$ denotes a finite positive constant that may change between occurrences and may depend on the fixed model but not on $n$.

Let $\bm v_1,\ldots,\bm v_L:G\to\R^d$ be a fixed finite collection of directional vector fields and let $m$ be the fixed number of trajectories. We use $i,j\in\{1,\ldots,m\}$ for trajectory indices and $\ell,k\in\{1,\ldots,L\}$ for field or channel indices, except when a local index is specified. Trajectory $i$ is assigned a field label $\ell_i$ and an initial point $\bm x_{0,i}$. Several trajectories may follow the same field, so $m$ need not equal $L$.

At observation location $\bm X_r\in G$, we observe a vector $\bm Y_{\ell r}\in\R^d$ for each channel $\ell$. The observation index $r=1,\ldots,n$ refers to a sampling unit, not a trajectory. Sums over $r$ without explicit limits run from $1$ to $n$. Write $\bm Y_r=(\bm Y_{1r}^\top,\ldots,\bm Y_{Lr}^\top)^\top\in\R^{dL}$ and let $(\bm X,\bm Y)$ denote a generic observation pair with $\bm Y=(\bm Y_1^\top,\ldots,\bm Y_L^\top)^\top$.
Assume \(G\) has unit Lebesgue volume, the pairs \((\bm{X}_r,\bm{Y}_r)\) are i.i.d.,
\(\bm{X}_r\sim\operatorname{Unif}(G)\), and
\begin{equation}\label{eq:observation-model}
\bm{Y}_{\ell r}=\bm{v}_\ell(\bm{X}_r)+\bm{\varepsilon}_{\ell r},
\qquad \ell=1,\ldots,L.
\end{equation}
Here $\bm\varepsilon_{\ell r}\in\R^d$ is the measurement error in channel $\ell$ at location $\bm X_r$. Conditionally on $\bm{X}_r=\bm{x}$, assume
$\E(\bm{\varepsilon}_{\ell r}\mid \bm{X}_r=\bm{x})=0$ and write
$\bm{\Omega}_{\ell k}(\bm{x})=\E(\bm{\varepsilon}_{\ell r}\bm{\varepsilon}_{kr}^\top
\mid \bm{X}_r=\bm{x})$.  The block covariance
$\bm{\Omega}(\bm{x})=\{\bm{\Omega}_{\ell k}(\bm{x})\}_{\ell,k\le L}$ is positive
semidefinite, with $\bm{\Omega}_{k\ell}=\bm{\Omega}_{\ell k}^\top$
and continuous blocks on $G_1$.  Define
\begin{equation}\label{eq:response-second-moment}
\bm{H}_{\ell k}(\bm{x})
:=
\E\!\left(\bm{Y}_{\ell r}\bm{Y}_{kr}^{\top}\mid \bm{X}_r=\bm{x}\right)
=
\bm{v}_\ell(\bm{x})\bm{v}_k(\bm{x})^{\top}+\bm{\Omega}_{\ell k}(\bm{x}).
\end{equation}
In \eqref{eq:observation-model}, the fields and their population trajectories are deterministic. The conditional covariance of the responses is $\bm{\Omega}(\bm{x})$, whereas $\bm{H}_{\ell k}(\bm{x})$ is a conditional second moment. The distinction in \eqref{eq:response-second-moment} matters because the unnormalized kernel estimator propagates fluctuations of the shared random design as well as measurement errors.

Assume the fields are measurable on $G$, with $\bm{v}_\ell|_{G_1}\in C^2(G_1;\mathbb R^d)$ uniformly over
$\ell\le L$, and
$\sup_{\bm{x}\in G_1}\E(\|\bm{Y}_r\|^{4+\nu}\mid \bm{X}_r=\bm{x})<\infty$
for some $\nu>0$.
Write $h=h(n)>0$ for the deterministic main bandwidth. For a kernel $Q$ and any bandwidth $\rho>0$, use the rescaling $Q_\rho(\bm x)=\rho^{-d}Q(\bm x/\rho)$. The main kernel $K$ is twice continuously differentiable with compact support and satisfies
\[
K\in C_c^2(\mathbb R^d),
\qquad
\int K(\bm{z})\,d\bm{z}=1,
\qquad
\int \bm{z}K(\bm{z})\,d\bm{z}=0,
\qquad
\supp(K)\subset\{\bm{z}:\|\bm{z}\|\le c_K\},
\]
where $c_K>0$ is a fixed support bound, taken large enough to include the support of the pilot kernel defined in Section~\ref{sec:dependent-fdr}. The symbols $D$ and $D^2$ applied to a function denote its first and second derivatives, with $D^0$ the function itself. Since $G_0\Subset G_1$, fix $\delta>0$ such that the compact set
\[
G_0^\delta:=\{\bm{x}\in\mathbb R^d:
    \dist(\bm{x},\overline{G_0})\le\delta\}\Subset G_1.
\]
For sufficiently small bandwidths, the kernel neighborhoods of points in $G_0$ are contained in $G_0^\delta$. In particular, continuity of
$D^j\bm{v}_\ell$ on $G_1$ implies
$\max_{\ell\le L}\|D^j\bm{v}_\ell\|_{\infty,G_0^\delta}<\infty$ for $j=0,1,2$. Conditional Jensen's inequality and $\bm{\varepsilon}_{\ell r}=\bm{Y}_{\ell r}-\bm{v}_\ell(\bm{X}_r)$ also give a uniform conditional $(4+\nu)$-moment bound for the errors on $G_1$ (up to design-null sets). Appendix~\ref{app:trajectory} proves that the estimated trajectories remain in $G_0$ with probability tending to one.

Compact support and the bounded first two derivatives of \(K\) permit the
spatial-net argument used for the uniform stochastic bounds below.  No separate
entropy restriction on the translated kernel classes is needed.

Use the unnormalized kernel estimator of \citet{koltchinskii2007integral},
\begin{equation}\label{eq:kernel-estimator}
\widehat{\bm{v}}_\ell(\bm{x})
=
\frac1{nh^d}
\sum_{r=1}^{n}
K\!\left(\frac{\bm{x}-\bm{X}_r}{h}\right)\bm{Y}_{\ell r}
=
\frac1n\sum_{r=1}^{n}K_h(\bm{x}-\bm{X}_r)\bm{Y}_{\ell r}.
\end{equation}
The design density is known and equal to one. As in \citet{koltchinskii2007integral}, we use the random-design formulation. A deterministic voxel grid requires a separate analysis.

For each trajectory $i$, a dot denotes differentiation with respect to time. Define
\begin{equation}
\label{eq:population-ode}
\dot{\bm{x}}_i(t)=\bm{v}_{\ell_i}\{\bm{x}_i(t)\},
\end{equation}
with initial condition $\bm x_i(0)=\bm x_{0,i}$. Assume each solution exists on $[0,T]$ and is contained in $G_0$. The $C^2$ field condition ensures local uniqueness. Assume also that some fixed $c_X>0$ satisfies
\begin{equation}\label{eq:interior-margin}
\min_{1\le i\le m}\inf_{0\le t\le T}
\dist\{\bm{x}_i(t),G_0^c\}
\ge c_X,
\end{equation}
where $G_0^c$ is the complement of $G_0$. Its estimated counterpart satisfies
\begin{equation}
\label{eq:fitted-ode}
\dot{\widehat{\bm{x}}}_i(t)=\widehat{\bm{v}}_{\ell_i}\{\widehat{\bm{x}}_i(t)\},
\end{equation}
with initial condition $\widehat{\bm x}_i(0)=\bm x_{0,i}$. The estimated field is a finite sum of compactly supported $C^2$ functions, so this ODE has a unique global solution almost surely.

Let \(\bm{U}_i(t,s)\), \(0\le s\le t\le T\), be the fundamental matrix of the variational equation along \(\bm{x}_i\), also called
the variational propagator, which satisfies
\begin{equation}
\label{eq:variational-ode}
\frac{\partial\bm{U}_i(t,s)}{\partial t}=D\bm{v}_{\ell_i}\{\bm{x}_i(t)\}\bm{U}_i(t,s),
\end{equation}
with initial condition $\bm U_i(s,s)=\bm I_d$, where $\bm I_d$ is the $d\times d$ identity matrix.
Uniqueness for \eqref{eq:variational-ode} with initial value \(\bm{U}_i(s,s)=\bm{I}_d\) gives
\[
\bm{U}_i(t,u)\bm{U}_i(u,s)=\bm{U}_i(t,s),
\qquad 0\le s\le u\le t\le T.
\]
The continuous extension $\bm{U}_i(t,s)=\bm{U}_i(t,0)\bm{U}_i(s,0)^{-1}$ is available for all $s,t\in[0,T]$. All trajectory and score integrals use $s\le t$.
The estimated Green matrix satisfies
\[
\frac{\partial\widehat{\bm{U}}_i(t,s)}{\partial t}=D\widehat{\bm{v}}_{\ell_i}\{\widehat{\bm{x}}_i(t)\}
  \widehat{\bm{U}}_i(t,s),
\]
with $\widehat{\bm{U}}_i(s,s)=\bm{I}_d$ for $0\le s\le t\le T$.
The estimated propagator is evaluated along the fitted trajectory. For the statistical analysis we use the event on which this path remains in $G_0$.

\paragraph{Trajectory regularity and cross-curve overlap.}
Following the single-curve assumption in \citet{koltchinskii2007integral}, assume
that for some \(\gamma>0\),
\begin{equation}\label{eq:lower-chord}
\min_{1\le i\le m}
\inf_{0\le s<t\le T}
\frac{\|\bm{x}_i(t)-\bm{x}_i(s)\|}{t-s}
\ge\gamma.
\end{equation}
Since
\[
\bm{x}_i(t)-\bm{x}_i(s)
=
\int_s^t \bm{v}_{\ell_i}\{\bm{x}_i(u)\}\,du,
\]
this is exactly the trajectory-wise secant condition used to prevent a single
curve from returning to a previously visited location.  Letting \(t\downarrow s\) also gives
$\inf_{i,t}\|\bm{v}_{\ell_i}\{\bm{x}_i(t)\}\|\ge\gamma$.
Condition \eqref{eq:lower-chord} is imposed separately on each \(\bm{x}_i\). It places no direct lower
bound on \(\|\bm{x}_j(u)-\bm{x}_i(s)\|\) when \(i\ne j\).  Hence two different trajectories
may share a common segment while each one satisfies the lower-chord condition.  This allows local branching across distinct fields. The single autonomous
vector-field model in the reference does not permit branching of one ODE solution,
whereas two prespecified fields may agree along one segment and differ away from
it \citep{koltchinskii2007integral}.

For fixed smooth paths, \eqref{eq:lower-chord} is equivalent to injectivity and nonvanishing velocity (see Appendix~\ref{app:trajectory}). It excludes self-intersections, not sharp smooth turns or overlaps between different paths. The lower bound need not hold uniformly over changing fields.

Let $a_n=\sqrt{nh^{d-1}}$ be the trajectory normalization.
The tested seeds \(\bm{x}_{0,1},\ldots,\bm{x}_{0,m}\) and the number of fields \(L\) remain
fixed as \(n\to\infty\).  The bandwidth satisfies
\(h\to0\) and
\begin{equation}
\label{eq:main-derivative-bandwidth}
\frac{\log n}{nh^{d+2}}\to0,
\end{equation}
\begin{equation}
\label{eq:main-bias-bandwidth}
nh^{d+3}\to\kappa\in[0,\infty),
\end{equation}
so that $a_n\to\infty$ and
$a_nh^2=\sqrt{nh^{d+3}}\to\sqrt{\kappa}$.
For the uniform kernel and derivative bounds for \eqref{eq:kernel-estimator} under the stated finite-moment
condition, assume in addition
\begin{equation}\label{eq:main-tail}
n\left(\frac{\log n}{nh^d}\right)^{(4+\nu)/2}\longrightarrow0.
\end{equation}
For \(d=3\) and \(nh^6\to\kappa\in(0,\infty)\), this last condition
follows from \(\nu>0\), since its left-hand side is
\(O\{n^{-\nu/4}(\log n)^{(4+\nu)/2}\}\).  It rules out some more
aggressive undersmoothing sequences when only \(4+\nu\) moments are
available. 
For $h=n^{-\alpha}$, the bandwidth and tail conditions hold whenever
\[
\frac1{d+3}\le\alpha<
\min\left\{\frac1{d+2},\frac{2+\nu}{d(4+\nu)}\right\}.
\]
This interval is nonempty precisely when $d<3+3\nu/2$.
At its lower endpoint $nh^{d+3}=1$. A larger exponent gives
$nh^{d+3}\to0$.

When the leading squared bias and variance constants are nonzero, their respective orders $h^4$ and $(nh^{d-1})^{-1}$ balance at $h\asymp n^{-1/(d+3)}$. Thus the positive-$\kappa$ regime includes the usual trajectory-level bias--variance balance, rather than only undersmoothing. It does not include the pointwise field bandwidth of order $n^{-1/(d+4)}$ in general.

\subsection{Joint Gaussian limit and geometric covariance}
\label{subsec:kernel-overlap}
Let $\bm{\beta}_\ell(\bm{x})=\frac12\int K(\bm{z})D^2\bm{v}_\ell(\bm{x})[\bm{z},\bm{z}]d\bm{z}$ denote the leading smoothing bias coefficient. Its propagation along the trajectory is
\begin{equation}\label{eq:propagated-bias}
\bm{B}_i(t)=h^2\int_0^t\bm{U}_i(t,s)\bm{\beta}_{\ell_i}\{\bm{x}_i(s)\}\,ds.
\end{equation}
For every observation $r$, trajectory $i$ and time $t\in[0,T]$, define the integrated raw score
\begin{equation}\label{eq:uncentered-influence}
\bm{\zeta}_{r,i}(t)=h^{(d-1)/2}\int_0^t\bm{U}_i(t,s)K_h\{\bm{x}_i(s)-\bm{X}_r\}\bm{Y}_{\ell_i r}\,ds
\end{equation}
and write $\bm{C}_{ij,h}(t,u)=\Cov\{\bm{\zeta}_{1,i}(t),\bm{\zeta}_{1,j}(u)\}$ for its cross-covariance with the score for trajectory $j$ at time $u$. For any bounded compactly supported kernel $Q$, define its autocorrelation and line weight, respectively, by
\[
\Psi_Q(\bm{w})=\int Q(\bm{z})Q(\bm{z}+\bm{w})\,d\bm{z},\qquad
\omega_Q(\bm{w})=\int_{\mathbb R}\Psi_Q(r\bm{w})\,dr,\quad \bm{w}\ne0.
\]
In formulas involving $K$ alone write $\Psi=\Psi_K$. Its support is contained in the ball of radius $2c_K$.

\begin{theorem}[Joint trajectory limit and matching-set covariance]\label{thm:general-matching-covariance}
Under the standing conditions of Section~\ref{subsec:standing-assumptions}, for each pair $i,j$ define
\[
A_{ij}=\{s\in[0,T]:\bm{x}_i(s)\in\bm{x}_j([0,T])\}.
\]
No restriction on pairwise intersections is imposed. For $s\in A_{ij}$ the unique matching time $\lambda_{ij}(s)$ satisfies $\bm{x}_j\{\lambda_{ij}(s)\}=\bm{x}_i(s)$ and is continuous on $A_{ij}$ in its relative topology. For $t,u\in[0,T]$, the covariance $\bm C_{ij,h}(t,u)$ converges uniformly to
\begin{align}\label{eq:general-matching-covariance}
\bm{C}_{ij}(t,u)=\int_{\{s\in A_{ij}:s\le t,\,\lambda_{ij}(s)\le u\}}
\bm{U}_i(t,s)\bm{H}_{\ell_i\ell_j}\{\bm{x}_i(s)\}
\bm{U}_j\{u,\lambda_{ij}(s)\}^{\top}\omega_K(\dot{\bm x}_j(\lambda_{ij}(s)))\,ds.
\end{align}
Jointly in $C([0,T];\mathbb R^{md})$,
\[
\big\{a_n(\widehat{\bm{x}}_i-\bm{x}_i)\big\}_{i=1}^m\Rightarrow\{\bm Z_i\}_{i=1}^m,
\]
where $\bm Z=(\bm Z_1,\ldots,\bm Z_m)$ is a jointly Gaussian process with covariance blocks $\bm C_{ij}(t,u)$ and mean functions
\[
\bm\mu_i(t)=\E\bm Z_i(t)=\sqrt\kappa\int_0^t\bm U_i(t,s)\bm\beta_{\ell_i}\{\bm x_i(s)\}\,ds.
\] The covariance kernels are continuous and define positive semidefinite covariance matrices for every finite collection of times and trajectory indices. The diagonal case follows using only the marginal observation law and the individual path condition.
\end{theorem}
\begin{proof}
See Appendix~\ref{app:trajectory}.
\end{proof}
For $i=j$, the matching map is the identity. The diagonal formula reduces to
\begin{equation}\label{eq:diagonal-kernel-line}
\bm C_{ii}(t,u)=\int_0^{t\wedge u}\bm U_i(t,s)\bm H_{\ell_i\ell_i}\{\bm x_i(s)\}\bm U_i(u,s)^\top\omega_K(\dot{\bm x}_i(s))ds.
\end{equation}
A matching set of zero measure contributes no limiting cross-covariance. A set of positive measure can contribute, but the matrix integral may still vanish. No convergence rate over arbitrary matching sets is claimed. For a single field and a single path with constant measurement covariance, \eqref{eq:diagonal-kernel-line} recovers the covariance in \citet{koltchinskii2007integral}.

\begin{figure}[!htbp]
\centering
\includegraphics[width=\linewidth]{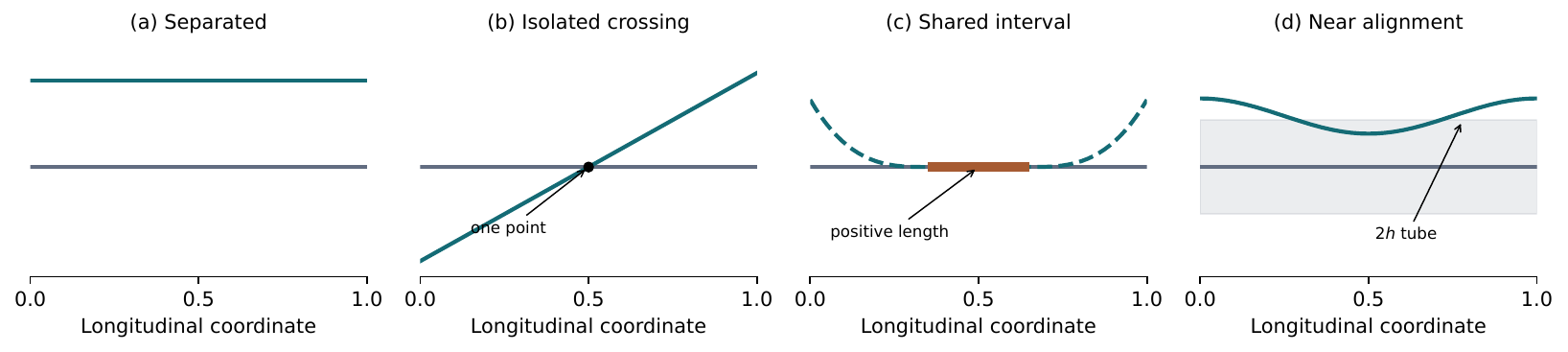}
\caption{Four population configurations illustrating the matching-set representation. Separated paths and isolated crossings have matching sets of zero measure. A common interval can contribute to the limiting covariance. At nonzero bandwidth, disjoint paths inside a $2h$ neighborhood can contribute for a unit-support kernel. The geometric condition alone does not imply nonzero covariance.}\label{fig:matching-schematic}
\end{figure}
The configurations in \cref{fig:matching-schematic} distinguish exact matching from finite-bandwidth proximity. Even when the limiting cross-covariance is zero, the rate at which it vanishes depends on how the paths approach one another.

\begin{corollary}[Finite-bandwidth proximity]
\label{cor:finite-bandwidth-proximity}
Under the standing assumptions, uniformly in $t_1,t_2\in[0,T]$,
\[
\|\bm{C}_{ij,h}(t_1,t_2)\|\le C\operatorname{Leb}\{s\in[0,t_1]:\dist(\bm{x}_i(s),\bm{x}_j([0,t_2]))\le 2c_Kh\}+Ch^{d-1}.
\]
\end{corollary}
\begin{proof}
Compact support and bounded conditional second moments give
\begin{align*}
h^{d-1}\left\|\int_G K_h\{\bm x_i(s)-\bm z\}K_h\{\bm x_j(u)-\bm z\}
\bm H_{\ell_i\ell_j}(\bm z)\,d\bm z\right\|
&\le Ch^{d-1}h^{-2d}h^d\ind\{\|\bm x_i(s)-\bm x_j(u)\|\le2c_Kh\}\\
&=Ch^{-1}\ind\{\|\bm x_i(s)-\bm x_j(u)\|\le2c_Kh\}.
\end{align*}
The kernel means and Green matrices are uniformly bounded. Thus, with
$E_s=\{u\in[0,t_2]:\|\bm x_i(s)-\bm x_j(u)\|\le2c_Kh\}$,
\[
\|\bm C_{ij,h}(t_1,t_2)\|\le Ch^{-1}\int_0^{t_1}\operatorname{Leb}(E_s)\,ds+Ch^{d-1}.
\]
For $u,v\in E_s$, the lower-chord condition gives
\begin{align*}
\gamma|u-v|&\le\|\bm x_j(u)-\bm x_j(v)\|\\
&\le\|\bm x_j(u)-\bm x_i(s)\|+\|\bm x_i(s)-\bm x_j(v)\|\\
&\le4c_Kh.
\end{align*}
Consequently,
\[
\operatorname{Leb}(E_s)\le(4c_Kh/\gamma)\ind\{\dist(\bm x_i(s),\bm x_j([0,t_2]))\le2c_Kh\}.
\]
Substitution proves the bound uniformly in $t_1,t_2\in[0,T]$.
\end{proof}
For two disjoint compact paths, the uncentered kernel product vanishes for sufficiently small $h$, leaving a covariance of order $O(h^{d-1})$. If the paths meet at finitely many transverse intersections and nowhere else, the bound is $O(h)$ (Appendix~\ref{app:trajectory}). For the isolated quadratic tangency example, the upper bound is $O(h^{1/2})$, as illustrated in the same appendix. These are bounds for fixed geometries, not exact rates or uniform bounds over varying intersection angles. They explain why nearby paths with no common interval can still exhibit appreciable sampling dependence at the bandwidths used in reconstruction.
\section{Simultaneous Contact Inference}\label{sec:dependent-fdr-main}
The joint trajectory limit describes displacement along and across each path. At an interior contact with a prescribed point, a change in time absorbs the first-order tangential displacement. We therefore base contact inference on the normal component of the fitted trajectory error.

\subsection{Contact geometry and normal projection}\label{subsec:joint-contact-limit}
For a fixed target $\bm a\in G_0$, let
\begin{equation}\label{eq:contact-distance}
D_i^2(\bm a)=\min_{t\in[0,T]}\|\bm x_i(t)-\bm a\|^2,\qquad
\widehat D_i^2(\bm a)=\min_{t\in[0,T]}\|\widehat{\bm x}_i(t)-\bm a\|^2.
\end{equation}
Both $D_i$ and $\widehat D_i$ denote the nonnegative distances. Let $\widehat\tau_i$ be the smallest fitted minimizing time, and write $\tau_i$ for the population minimizing time when it is unique. We suppress the dependence on $\bm a$ in the minimizing times, residuals, covariances and statistics unless the target changes. Test $H_{0,i}(\bm a):D_i^2(\bm a)=0$ against $H_{1,i}(\bm a):D_i^2(\bm a)>0$. Write $I_0=\{i:D_i^2(\bm a)=0\}$ for the true-null set and $m_0=|I_0|$ for its cardinality. Rejection is evidence against exact contact. Nonrejection does not establish connectivity.
For a true null, \eqref{eq:lower-chord} ensures a unique contact time. The minimizing property gives
\[
\gamma|\widehat\tau_i-\tau_i|\le2\|\widehat{\bm x}_i-\bm x_i\|_\infty=O_{\mathrm p}(a_n^{-1}).
\]
This holds at either endpoint as well as in the interior (Appendix~\ref{app:trajectory}).
The velocity is nonzero by \eqref{eq:lower-chord}. For $t\in[0,T]$, define the orthogonal projector onto its normal space by
\begin{equation}\label{eq:normal-projection}
\bm\Pi_i(t)=\bm I_d-\frac{\dot{\bm x}_i(t)\dot{\bm x}_i(t)^\top}{\|\dot{\bm x}_i(t)\|^2}.
\end{equation}
Each projector has rank $d-1$. When the population minimizing time is unique, abbreviate $\bm\Pi_i(\tau_i)$ as $\bm\Pi_i$. The estimated projector $\widehat{\bm\Pi}_i(t)$ uses $\dot{\widehat{\bm x}}_i(t)=\widehat{\bm v}_{\ell_i}\{\widehat{\bm x}_i(t)\}$ in place of $\dot{\bm x}_i(t)$. Write $\widehat{\bm\Pi}_i=\widehat{\bm\Pi}_i(\widehat\tau_i)$. At a zero estimated velocity use a fixed rank-$(d-1)$ orthogonal projector for auxiliary calculations and the fallback defined below. An orthonormal normal frame is a $d\times(d-1)$ matrix whose columns form an orthonormal basis of the projector's range.

\begin{lemma}[Tangential cancellation]\label{lem:projected-covariance}
Under the standing conditions, for every $i$ and $0\le s\le t\le T$,
\begin{equation}\label{eq:tangential-cancellation}
\bm\Pi_i(t)\bm U_i(t,s)\bm v_{\ell_i}\{\bm x_i(s)\}=\bm 0.
\end{equation}
In particular the identity holds at any unique minimizing time $t=\tau_i$.
\end{lemma}
\begin{proof}
The autonomous trajectory equation gives
\begin{align*}
\frac{d}{dt}\bm v_{\ell_i}\{\bm x_i(t)\}&=D\bm v_{\ell_i}\{\bm x_i(t)\}\bm v_{\ell_i}\{\bm x_i(t)\},\\
\frac{\partial}{\partial t}[\bm U_i(t,s)\bm v_{\ell_i}\{\bm x_i(s)\}]&=D\bm v_{\ell_i}\{\bm x_i(t)\}\bm U_i(t,s)\bm v_{\ell_i}\{\bm x_i(s)\}.
\end{align*}
Both solutions equal $\bm v_{\ell_i}\{\bm x_i(s)\}$ at $t=s$. Uniqueness of the linear initial-value problem yields
\[
\bm U_i(t,s)\bm v_{\ell_i}\{\bm x_i(s)\}=\dot{\bm x}_i(t),\qquad
\bm\Pi_i(t)\dot{\bm x}_i(t)=\bm0.
\]
\end{proof}
In particular the design-signal term $\bm v_{\ell_i}\bm v_{\ell_j}^\top$ in \eqref{eq:general-matching-covariance} vanishes under projection. This identity also permits a direct analysis of bias-corrected contact residuals without computing the entire corrected trajectory covariance.

\subsection{Feasible bias-corrected inference}\label{sec:dependent-fdr}
In addition to the standing conditions, choose a deterministic pilot bandwidth $b=b(n)>0$ with $b\to0$ and
\begin{equation}\label{eq:pilot-bandwidth}
b/h\to c\in(0,\infty].
\end{equation}
Let $J\in C_c^1(\R^d)$ be a nonnegative, continuously differentiable kernel supported in the ball of radius $c_K$ and positive on a neighborhood of zero. For $\bm u=(u_1,\ldots,u_d)^\top$, let $\bm p(\bm u)$ be the column vector collecting the monomials $1,u_j,u_j^2/2$ ($1\le j\le d$) and $u_ju_k$ ($1\le j<k\le d$) in a fixed order. Its length is $1+d+d(d+1)/2$. Define the sample and population Gram matrices
\begin{equation}\label{eq:pilot-gram}
\widehat{\bm M}(\bm x)=\frac1n\sum_{r=1}^n J_b(\bm X_r-\bm x)\bm p\left(\frac{\bm X_r-\bm x}{b}\right)\bm p\left(\frac{\bm X_r-\bm x}{b}\right)^\top,\qquad
\bm M=\int J(\bm u)\bm p(\bm u)\bm p(\bm u)^\top d\bm u.
\end{equation}
The population Gram matrix $\bm M$ is positive definite because $J$ is positive on an open set. When $\widehat{\bm M}(\bm x)$ is invertible, the local quadratic coefficient matrix (one column per response coordinate) is
\begin{equation}\label{eq:pilot-coefficients}
\widehat{\bm\theta}_\ell(\bm x)=\widehat{\bm M}(\bm x)^{-1}\frac1n\sum_r J_b(\bm X_r-\bm x)\bm p\left(\frac{\bm X_r-\bm x}{b}\right)\bm Y_{\ell r}^\top.
\end{equation}
To estimate the bias functional directly, put
\[
\bm q=\int K(\bm z)\{\bm p(\bm z)-\bm p(0)-D\bm p(0)\bm z\}\,d\bm z,
\qquad \widehat{\bm\beta}_\ell(\bm x)=b^{-2}\widehat{\bm\theta}_\ell(\bm x)^\top\bm q.
\]
This is the same Hessian contraction obtained from the quadratic coefficients, but no separate Hessian estimator is needed in the definition. At a fixed center, the bias estimate is linear in the responses, with $\widehat{\bm\beta}_\ell(\bm x)=\sum_r w_r(\bm x)\bm Y_{\ell r}$ and
\begin{equation}\label{eq:pilot-weight}
w_r(\bm x)=\frac{J_b(\bm X_r-\bm x)}{nb^2}\bm q^\top\widehat{\bm M}(\bm x)^{-1}\bm p\left(\frac{\bm X_r-\bm x}{b}\right).
\end{equation}
At singular fitting centers set the coefficient and weights to zero for auxiliary calculations. Uniform invertibility with probability tending to one under the stated pilot condition is proved in \cref{lem:integrated-pilot}. The integrated bias estimate and residual are
\begin{equation}\label{eq:estimated-propagated-bias}
\widehat{\bm B}_i(t)=h^2\int_0^t\widehat{\bm U}_i(t,s)\widehat{\bm\beta}_{\ell_i}\{\widehat{\bm x}_i(s)\}\,ds,
\end{equation}
\begin{equation}\label{eq:feasible-residual}
\widehat{\bm R}_i=a_n\widehat{\bm\Pi}_i\{\widehat{\bm x}_i(\widehat\tau_i)-\bm a-\widehat{\bm B}_i(\widehat\tau_i)\}.
\end{equation}
Estimate the covariance using the adjusted score
\begin{align}\label{eq:fitted-adjusted-score}
\widehat{\bm\psi}_{r,i}(t)=h^{(d-1)/2}\int_0^t\widehat{\bm U}_i(t,s)\big[K_h\{\widehat{\bm x}_i(s)-\bm X_r\}
-nh^2w_r\{\widehat{\bm x}_i(s)\}\big]\bm Y_{\ell_i r}\,ds.
\end{align}
The raw score omits the $w_r$ term. For available integrals let $\widehat{\bm\psi}_{r,i}=\widehat{\bm\psi}_{r,i}(\widehat\tau_i)$ and $\overline{\bm\psi}_i=n^{-1}\sum_r\widehat{\bm\psi}_{r,i}$. If an integral is unavailable set all scores for that trajectory to zero. The estimated covariance blocks are
\begin{equation}\label{eq:adjusted-covariance}
\widehat{\bm C}_{ij}=\frac1n\sum_r(\widehat{\bm\psi}_{r,i}-\overline{\bm\psi}_i)(\widehat{\bm\psi}_{r,j}-\overline{\bm\psi}_j)^\top,
\end{equation}
\begin{equation}\label{eq:fitted-projected-covariance}
\widehat{\bm\Gamma}_{ij}=\widehat{\bm\Pi}_i\widehat{\bm C}_{ij}\widehat{\bm\Pi}_j,\qquad \widehat{\bm V}_i=\widehat{\bm\Gamma}_{ii}.
\end{equation}
Only diagonal blocks are needed for BY testing. Joint inference uses the full block matrix, which is computable without estimating matching sets or separate noise cross-blocks. On valid calculations set
\begin{equation}\label{eq:projected-statistic}
\widehat T_i=\widehat{\bm R}_i^\top\widehat{\bm V}_i^+\widehat{\bm R}_i,
\qquad \widehat P_i=\overline F_{\chi^2_{d-1}}(\widehat T_i).
\end{equation}
For a matrix, the superscript $+$ denotes its Moore--Penrose inverse. For a given distribution, $F$ denotes the cumulative distribution function and $\overline F=1-F$ its survival function. Set $\widehat T_i=0$ and $\widehat P_i=1$ if the fitted trajectory leaves $G_0$, a required pilot fit is singular, the estimated contact velocity is zero, the minimum is at an endpoint or the normal covariance has rank less than $d-1$. Apply this rule separately to each trajectory. With a deterministic tolerance $\epsilon_n\downarrow0$, the Gram matrix or normal-coordinate covariance can also be declared invalid when its smallest eigenvalue is at most $\epsilon_n\max(1,\lambda_{\max})$, where $\lambda_{\max}$ is that matrix's largest eigenvalue. Similarly declare the velocity invalid if its norm is at most $\epsilon_n$. The endpoint and covariance-rank guards affect only the statistic and $p$-value. The residual and covariance remain defined by their formulas even at an endpoint or with a singular normal covariance. Auxiliary quantities that cannot be calculated because of unavailable fits or integrals may be extended measurably on those events.

Let $K_{\mathrm p}(\bm u)=J(\bm u)\bm q^\top\bm M^{-1}\bm p(\bm u)$ be the pilot equivalent kernel. Define
\begin{equation}\label{eq:comparable-effective-kernel}
K_c(\bm z)=K(\bm z)-c^{-d-2}K_{\mathrm p}(-\bm z/c),\qquad 0<c<\infty,
\qquad K_\infty=K.
\end{equation}
The finite-$c$ kernel has integral one and vanishing first and second moments. The convention at infinity concerns the covariance limit, not a uniform compact-support assertion about the finite-$n$ effective kernels. For any pair of trajectories with unique population minimizing times, define the projected covariance blocks by
\begin{align}\label{eq:general-projected-covariance}
\bm\Gamma_{ij}=\int_{\{s\in A_{ij}:s\le\tau_i,\,\lambda_{ij}(s)\le\tau_j\}}
\bm\Pi_i\bm U_i(\tau_i,s)\bm\Omega_{\ell_i\ell_j}\{\bm x_i(s)\}
\bm U_j\{\tau_j,\lambda_{ij}(s)\}^\top\bm\Pi_j\,\omega_{K_c}(\dot{\bm x}_j(\lambda_{ij}(s)))\,ds.
\end{align}
Write $\bm V_i=\bm\Gamma_{ii}$ for the marginal normal covariance and let $\bm\Gamma$ be the corresponding block matrix when a family of indices is specified. The dependence on the bandwidth ratio limit $c$ is understood. In the diagonal case the integral is over $[0,\tau_i]$ and requires no cross-curve covariance result. The same formula applies at any fixed positive times by replacing the minimizing times and evaluating the projectors at those times.
\begin{assumption}[Nondegenerate normal covariance]\label{ass:studentization}
For each $i\in I_0$ with $\tau_i>0$, the marginal normal covariance $\bm V_i$ in \eqref{eq:general-projected-covariance}, evaluated with $c=\infty$ (that is, with the original kernel $K$), is positive definite on $\operatorname{range}(\bm\Pi_i)$. This means that its quadratic form is strictly positive on all nonzero vectors in that space. No condition is needed at an initial contact or on the rank of the joint covariance.
\end{assumption}
For every fixed $c\in(0,\infty]$, the covariance defined using $K_c$ has the same null space as the covariance defined using $K$. Thus the assumption is equivalent to normal-space positivity in either bandwidth regime, and remains well-defined even if $b/h$ has no limit. The equivalence follows from the strict positivity of the line weights (Appendix~\ref{app:contact}). A sufficient condition is positive definite measurement covariance along a pre-contact interval of positive length.

\begin{theorem}[Feasible contact inference]\label{thm:feasible-contact}
Assume the standing conditions of Section~\ref{subsec:standing-assumptions} and the pilot conditions of Section~\ref{sec:dependent-fdr}, including \eqref{eq:pilot-bandwidth}. For the interior true-null subfamily $I=\{i\in I_0:0<\tau_i<T\}$,
\[
(\widehat{\bm R}_i)_{i\in I}\Rightarrow (\bm W_i)_{i\in I}\sim\mathrm N(0,\bm\Gamma),\qquad
\widehat{\bm\Gamma}_{ij}\xrightarrow{\mathrm p}\bm\Gamma_{ij},\quad i,j\in I,
\]
where $\bm\Gamma$ denotes the block matrix restricted to $I$. These limits do not require normal nondegeneracy. If, in addition, \cref{ass:studentization} holds, then $\operatorname{rank}(\bm V_i)=d-1$ for every $i\in I$, the estimated marginal ranks equal $d-1$ with probability tending to one, $\widehat{\bm V}_i^+\to\bm V_i^+$ in probability, and jointly on $I$,
\[
(\widehat T_i)_{i\in I}\Rightarrow(T_i)_{i\in I},\qquad T_i=\bm W_i^\top\bm V_i^+\bm W_i.
\]
In particular $\widehat T_i\Rightarrow\chi^2_{d-1}$ and $\widehat P_i\Rightarrow\operatorname{Unif}(0,1)$ for every interior true null. The marginal conclusions use only the individual path and marginal observation law. For the marginal chi-square and $p$-value limits it suffices that $b\to0$ and $\liminf b/h>0$, without assuming convergence of the ratio. A fixed covariance limit is not asserted without ratio convergence.
\end{theorem}
\begin{proof}
The integrated pilot expansion and covariance argument in Appendix~\ref{app:contact} give the result directly on the normal space.
\end{proof}
For $b/h\to\infty$, the integrated pilot variability vanishes without requiring pointwise Hessian consistency. At a finite ratio, the corrected trajectory has different kernels for the design and measurement contributions. Only the latter contributes to the limiting projected covariance, so the adjusted scores estimate the appropriate normal covariance. They need not estimate the full unprojected covariance of the corrected trajectory.

For example, with the radial kernel in Section~\ref{sec:numerical}, $J=K$ and $b=h$ in three dimensions, the moment calculation in Appendix~\ref{app:contact} gives
\begin{equation}\label{eq:comparable-line-ratio}
\frac{\omega_{K_1}(\bm e)}{\omega_K(\bm e)}=\frac{2873}{968},\qquad \|\bm e\|=1.
\end{equation}
For a straight trajectory with isotropic positive measurement covariance, using the raw covariance with the corrected residual gives a limit $(2873/968)\chi^2_2$. Accounting for the pilot variability is therefore essential in some models. For radial main and pilot kernels all projected covariance blocks change by the same scalar factor, so standardized limiting dependence is unchanged. This does not imply that the bias-corrected estimator is uniformly more efficient than an uncorrected or undersmoothed estimator. Under the standing conditions, at an interior true contact the projected raw-score covariance is consistent for $\bm\Pi_i\bm C_{ii}(\tau_i,\tau_i)\bm\Pi_i$. Under normal nondegeneracy, the uncorrected statistic has a noncentral chi-square limit with noncentrality $\bm\mu_i(\tau_i)^\top\{\bm\Pi_i\bm C_{ii}(\tau_i,\tau_i)\bm\Pi_i\}^+\bm\mu_i(\tau_i)$, by the trajectory limit and the normal projection argument. When $nh^{d+3}\to0$, the bias vanishes at the inference scale and the raw-covariance test is valid without a pilot or pilot-fit guard.

\subsection{Simultaneous testing and statistical resolution}
For a nominal false discovery rate $q_0\in(0,1)$, let $H_m=\sum_{k=1}^m k^{-1}$ be the harmonic sum and $c_k=kq_0/(mH_m)$, $k=0,\ldots,m$, the BY critical values. Order the feasible $p$-values as $\widehat P_{(1)}\le\cdots\le \widehat P_{(m)}$. Let $k^\star=\max(\{1\le k\le m:\widehat P_{(k)}\le c_k\}\cup\{0\})$ and reject the hypotheses with $\widehat P_i\le c_{k^\star}$ if $k^\star>0$. Write $\mathcal R_n$ for the rejection set (empty if $k^\star=0$) and $|A|$ for the cardinality of a finite set $A$. The false discovery proportion (FDP) and its expectation, the FDR, are
\[
\operatorname{FDP}_n=\frac{|\mathcal R_n\cap I_0|}{\max(|\mathcal R_n|,1)},\qquad
\operatorname{FDR}_n=\E\operatorname{FDP}_n.
\]

\begin{corollary}[Asymptotic BY control]
\label{cor:by-contact}
For any collection of $m$ $p$-values in $[0,1]$, let $F_{n,i}(t)=\Prob(\widehat P_i\le t)$ and write $u_+=\max(u,0)$ for a scalar $u$. The BY procedure defined above satisfies, at every sample size,
\begin{equation}\label{eq:calibration-bound}
\operatorname{FDR}_n\le \frac{m_0q_0}{m}+\sum_{i\in I_0}\left\{\sum_{k=1}^{m-1}\frac{\{F_{n,i}(c_k)-c_k\}_+}{k(k+1)}+\frac{\{F_{n,i}(c_m)-c_m\}_+}m\right\}.
\end{equation}
Under the standing conditions, the pilot kernel and basis conditions of Section~\ref{sec:dependent-fdr}, $b\to0$, $\liminf b/h>0$ and \cref{ass:studentization}, every true null, including endpoint contacts, satisfies
\[\limsup_{n\to\infty} F_{n,i}(t)\le t,\qquad 0<t<1.\]
The BY procedure therefore satisfies
\begin{equation}\label{eq:fdr-limit}
\limsup_{n\to\infty}\operatorname{FDR}_n\le\frac{m_0}{m}q_0\le q_0.
\end{equation}
No additional restriction on cross-trajectory dependence or pairwise geometry is required beyond the standing conditions.
\end{corollary}

\begin{proof}
Write $R_n=|\mathcal R_n|$, where $\mathcal R_n$ is the BY rejection set. For $i\in I_0$ and $2\le k\le m$,
\[
\{i\in\mathcal R_n,\ c_{k-1}<\widehat P_i\le c_k\}\subseteq\{R_n\ge k\}.
\]
Hence
\begin{align*}
\E\frac{\ind\{i\in\mathcal R_n\}}{R_n\vee1}
&\le F_{n,i}(c_1)+\sum_{k=2}^m\frac{F_{n,i}(c_k)-F_{n,i}(c_{k-1})}{k}\\
&=\sum_{k=1}^{m-1}\frac{F_{n,i}(c_k)}{k(k+1)}+\frac{F_{n,i}(c_m)}m.
\end{align*}
Since
\[
\sum_{k=1}^{m-1}\frac{c_k}{k(k+1)}+\frac{c_m}m
=\frac{q_0}{mH_m}\left(\sum_{k=1}^{m-1}\frac1{k+1}+1\right)=\frac{q_0}m,
\]
substitution of $F_{n,i}(c_k)\le c_k+\{F_{n,i}(c_k)-c_k\}_+$ and summation over $I_0$ give \eqref{eq:calibration-bound}, following the BY argument of \citet{benjamini2001control}.
For an interior null, \cref{thm:feasible-contact} gives $F_{n,i}(t)\to t$ for $0<t<1$. At an initial contact,
\[
\widehat{\bm x}_i(0)=\bm a\ \Longrightarrow\ \widehat\tau_i=0\ \Longrightarrow\ \widehat P_i=1.
\]
At a terminal contact, let $P_i^\circ$ be the auxiliary value omitting only the endpoint guard. The one-sided proof in Appendix~\ref{app:contact} gives
\[
P_i^\circ\Rightarrow\operatorname{Unif}(0,1),\qquad
\widehat P_i\in\{P_i^\circ,1\}\ \Longrightarrow\ F_{n,i}(t)\le\Prob(P_i^\circ\le t).
\]
Thus $\limsup_n F_{n,i}(t)\le t$ for every true null and $0<t<1$. Since $m$ is fixed, each calibration excess in \eqref{eq:calibration-bound} tends to zero, giving \eqref{eq:fdr-limit}.
\end{proof}
Marginal calibration suffices for the FDR bound. The off-diagonal blocks instead describe dependence between contact statistics. For fixed fields, paths and bandwidth sequences, each block in \eqref{eq:general-projected-covariance} is linear in the corresponding measurement covariance. A matching set of zero measure or an identically zero measurement cross-block gives zero limiting projected cross-covariance, but neither condition guarantees finite-sample independence. Moreover, changing the cross-channel association while preserving each conditional marginal observation law leaves the finite-sample marginal law of a statistic computed solely from its own channel unchanged. The joint law may nevertheless change.

The correlation bound in \cref{cor:projected-studentized-dependence} makes the joint role of matching duration and measurement cross-covariance explicit. These off-diagonal blocks determine limiting rejection behavior together with the marginal laws under specified null labels and consistent fixed alternatives (\cref{cor:global-null-fdr}). The Gaussian reference does not set the BY thresholds or certify finite-sample FDR.

\begin{proposition}[Local power and resolution]\label{prop:local-projected-power}
Assume the standing conditions, the pilot conditions including \eqref{eq:pilot-bandwidth}, and \cref{ass:studentization}. Let $i\in I$ and fix a displacement vector $\bm\delta\in\R^d$. Consider the sequence of deterministic targets $\bm a'=\bm a+\bm\delta/a_n$. Recompute the minimizing time, bias and covariance at that target. Then $|\widehat\tau_i(\bm a')-\tau_i|=O_{\mathrm p}(a_n^{-1})$, $a_nD_i(\bm a')\to\|\bm\Pi_i\bm\delta\|$ and
\begin{equation}\label{eq:local-contact-law}
\widehat T_i(\bm a')\Rightarrow\chi^2_{d-1}(\lambda),\qquad \lambda=\bm\delta^\top\bm V_i^+\bm\delta.
\end{equation}
Here $\chi^2_{d-1}(\lambda)$ is the noncentral chi-square distribution with $d-1$ degrees of freedom and noncentrality parameter $\lambda$. The limiting marginal rejection probability at level $\alpha\in(0,1)$ is
\begin{equation}\label{eq:local-contact-power}
\overline F_{\chi^2_{d-1}(\lambda)}\{F_{\chi^2_{d-1}}^{-1}(1-\alpha)\}.
\end{equation}
If $nh^{d+3}\to\kappa>0$ and $h_U$ is a deterministic bandwidth satisfying the main conditions with $nh_U^{d+3}\to0$ (strict undersmoothing), the uncorrected raw-covariance test based on $h_U$ has limiting marginal power $\alpha$ at this same target. The bias-corrected test has strictly larger limiting power whenever $\bm\Pi_i\bm\delta\ne0$.
\end{proposition}
\begin{proof}
The minimizing property and lower-chord condition give
\begin{align*}
\gamma|\widehat\tau_i(\bm a')-\tau_i|
&\le\|\bm x_i(\widehat\tau_i(\bm a'))-\bm a\|\\
&\le\|\widehat{\bm x}_i-\bm x_i\|_\infty+\|\widehat{\bm x}_i(\tau_i)-\bm a'\|+\|\bm a'-\bm a\|\\
&\le2\|\widehat{\bm x}_i-\bm x_i\|_\infty+2\|\bm\delta\|/a_n=O_{\mathrm p}(a_n^{-1}).
\end{align*}
The projected expansion in Appendix~\ref{app:contact} and the adjusted score approximation therefore yield
\[
\widehat{\bm R}_i(\bm a')=\widehat{\bm R}_i(\bm a)-\bm\Pi_i\bm\delta+o_{\mathrm p}(1)\Rightarrow\bm W_i-\bm\Pi_i\bm\delta,
\]
\[
\widehat{\bm V}_i(\bm a')^+\xrightarrow{\mathrm p}\bm V_i^+.
\]
For an orthonormal normal frame $\bm N_i$, set $\bm S=\bm N_i^\top\bm V_i\bm N_i$ within this proof. Then
\[
\bm S^{-1/2}\bm N_i^\top(\bm W_i-\bm\Pi_i\bm\delta)\sim N(-\bm S^{-1/2}\bm N_i^\top\bm\delta,\bm I_{d-1}),\qquad
\bm V_i^+=\bm N_i\bm S^{-1}\bm N_i^\top.
\]
The squared norm has law $\chi^2_{d-1}(\bm\delta^\top\bm V_i^+\bm\delta)$, giving \eqref{eq:local-contact-law} and \eqref{eq:local-contact-power}.
For any population minimizer $t_n$ at $\bm a'$, the same localization gives $|t_n-\tau_i|=O(a_n^{-1})$. Taylor expansion implies
\[
a_n\{\bm x_i(t_n)-\bm a'\}=a_n(t_n-\tau_i)\dot{\bm x}_i(\tau_i)-\bm\delta+O(a_n^{-1}).
\]
Projecting gives $a_nD_i(\bm a')\ge\|\bm\Pi_i\bm\delta\|-O(a_n^{-1})$. Evaluating instead at the interior time $\tau_i+\dot{\bm x}_i(\tau_i)^\top\bm\delta/\{a_n\|\dot{\bm x}_i(\tau_i)\|^2\}$ gives the reverse upper bound $a_nD_i(\bm a')\le\|\bm\Pi_i\bm\delta\|+O(a_n^{-1})$.
For strict undersmoothing,
\[
(h_U/h)^{d+3}=\frac{nh_U^{d+3}}{nh^{d+3}}\to0,\qquad
\sqrt{nh_U^{d-1}}(\bm a'-\bm a)=(h_U/h)^{(d-1)/2}\bm\delta\to\bm0.
\]
Also $\sqrt{nh_U^{d-1}}h_U^2\to0$. The raw part of the covariance argument in Appendix~\ref{app:contact} and the same projected expansion give the central chi-square limit for the undersmoothed test. If $\bm\Pi_i\bm\delta\ne0$, then $\lambda>0$ by \cref{ass:studentization}. The noncentral chi-square law has strictly larger upper-tail probability at every positive central critical value, proving the strict power comparison.
\end{proof}
A tangential perturbation has nominal first-order power, even if the new target is a noncontact at a smaller scale. Two equal-length normal displacements can have very different noncentrality parameters if their directions have different covariance eigenvalues. For fixed geometry and kernels, a pointwise positive semidefinite increase in the measurement covariance induces a positive semidefinite increase in the joint projected covariance. Indeed, the difference is itself the limiting covariance of integrated scores with the difference of the two measurement covariance functions as their conditional covariance. The same argument applies to a single diagonal block. If both marginal normal covariances are positive definite on the common normal space, inverse ordering on that space implies that the noncentrality parameter cannot increase under this noise increase. This comparison concerns limiting marginal power, not a uniform finite-sample power ordering or a power formula for the BY rule.

\begin{figure}[!htbp]
\centering
\includegraphics[width=0.92\linewidth]{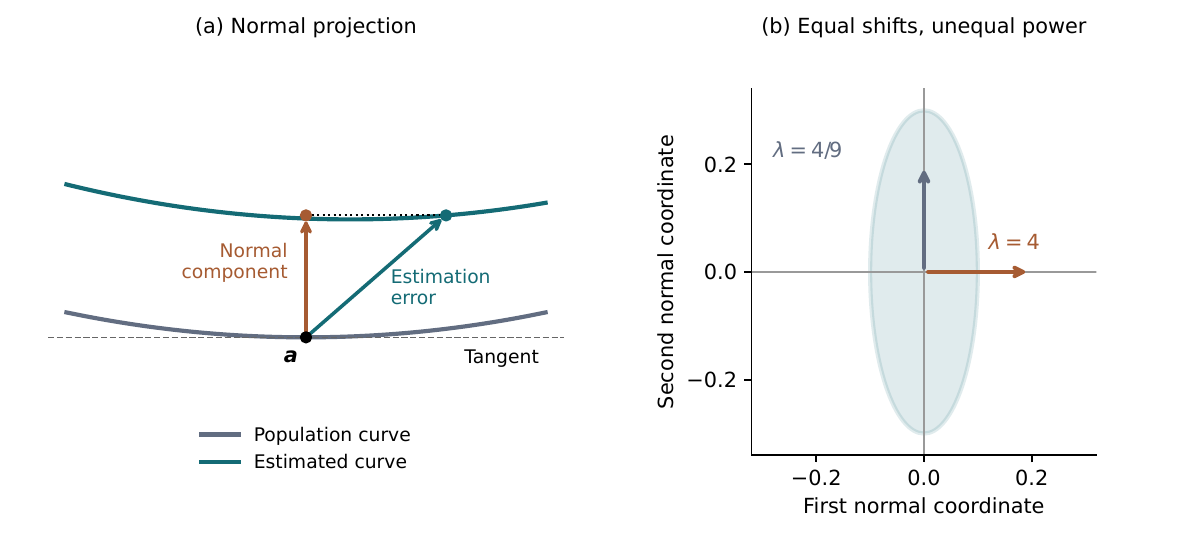}
\caption{Normal projection and directional resolution. (a) The estimation error at the population contact time is $\widehat{\bm x}_i(\tau_i)-\bm x_i(\tau_i)$. Its normal component is obtained by applying $\bm\Pi_i$; the tangential component is removed. The diagram is local and does not depict the numerical closest-time algorithm. (b) A one-standard-deviation ellipse for the illustrative normal covariance $\operatorname{diag}(0.01,0.09)$, with two displacements of length $0.2$. Their noncentrality parameters are $4$ and $4/9$. These are analytical illustrations, not simulated data.}\label{fig:contact-schematic}
\end{figure}

For a fixed noncontact with a unique interior closest time and positive normal covariance at that time, $\widehat P_i\to0$ in probability (Appendix~\ref{app:contact}). Endpoint noncontacts are different. For a straight path $\bm x_i(t)=\bm x_{0,i}+t\bm e_1$ and target $\bm a=\bm x_{0,i}-s\bm e_1$, where $s>0$ and $\bm e_1$ is the first coordinate unit vector, uniform field and path consistency imply $\Prob(\widehat\tau_i=0)\to1$, since the squared-distance derivative is uniformly positive. The test then returns one with probability tending to one. These conditions concern power, not eligibility for FDR control.

\section{Numerical Studies}\label{sec:numerical}
We examine geometric dependence at practical bandwidths, calibration after bias correction, directional resolution and the limitations of simultaneous inference. We use known smooth vector fields and prespecified targets motivated by tractography geometries \citep{MaierHein2017Challenge,schilling2022prevalence}. No diffusion images are used.

Unless specified otherwise, $d=3$, $n=24{,}000$, $q_0=0.05$, and the main and local quadratic pilot use the same radial kernel
\[
K(\bm z)=\frac{3465}{512\pi}(1-\|\bm z\|^2)_+^4,\qquad
h=0.135(24000/n)^{1/6}.
\]
The primary full-refit studies use a fourth-order Runge--Kutta solver with step 0.01, trapezoidal integration of the bias and scores, and covariance normalization $1/n$. Failed tests return one and are retained in the denominators. We use 200 datasets per principal configuration and report smaller diagnostic cohorts separately. Monte Carlo standard errors (MCSEs) are computed across datasets, not across curves or targets \citep{MorrisWhiteCrowther2019Simulation}. Field definitions and numerical details are given in Appendices~\ref{sec:numerical-appendix}--\ref{app:p2r-history}. The companion archive contains code and replication records.

\subsection{Geometric dependence and finite-bandwidth covariance}\label{subsec:straight-branching}
An exact two-curve benchmark isolates the matching contribution in \cref{thm:general-matching-covariance}. The paths share a time interval of length 0.18, of which 0.10 precedes their common contact time $\tau=0.28$. For isotropic measurement covariance $\sigma^2\bm I_3$ and cross-block $\rho\sigma^2\bm I_3$, \cref{prop:analytic-synthetic-covariance} gives, for the original kernel,
\[
\bm\Gamma_{12}=0.10\rho\sigma^2\omega_K(\bm e)\bm\Pi_1,
\qquad \operatorname{Corr}(T_1,T_2)\simeq0.124066\rho^2,
\]
where $\bm e=(0,1,0)^\top$ and $\omega_K(\bm e)\simeq0.9628874$. Thus the normal cross-block vanishes when $\rho=0$, even though the unprojected trajectory covariance contains a shared-design term. The population geometry is shown in \cref{fig:straight-branching-geometry};
the field specification and derivation are
in Appendix~\ref{app:benchmark}.

\begin{figure}[!htbp]
\centering
\includegraphics[width=0.95\linewidth]{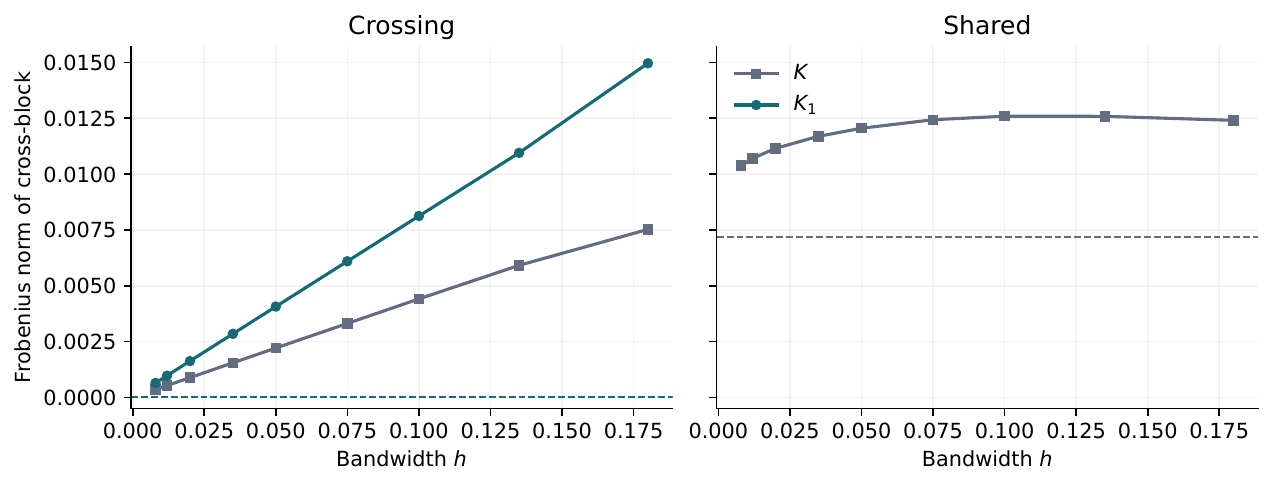}
\caption{Fixed-path normal-coordinate cross-covariance for the outer two curves of the correlated smooth models. Solid lines connect deterministic quadrature values and dashed lines mark the matching-set limits. The $K_1$ curves use the effective measurement-error kernel for $b=h$. Neither curve represents the entire fitted-residual covariance.}\label{fig:p2-finite-geometry}
\end{figure}

\label{subsec:geometry-noise-update}
To examine departures from this limiting representation, we compare smooth curves that meet only at the target with curves sharing a pre-contact interval of length 0.32. Gaussian errors have coordinate SD 0.16 and channel correlation 0.65. For the outer two null curves, \cref{fig:p2-finite-geometry} compares the noise-only fixed-path covariance in \eqref{eq:finite-bandwidth-noise} with its matching-set limit, using both $K$ and the effective kernel $K_1$ from \eqref{eq:comparable-effective-kernel}. The crossing block tends to zero, whereas the shared-segment block retains a nonzero limit. The differences at positive bandwidths reflect neighborhood overlap outside exact matching. The effective-kernel factor increases the limiting covariance scale but cancels from standardized dependence for radial kernels.

\begin{figure}[!htbp]
\centering
\includegraphics[width=\linewidth]{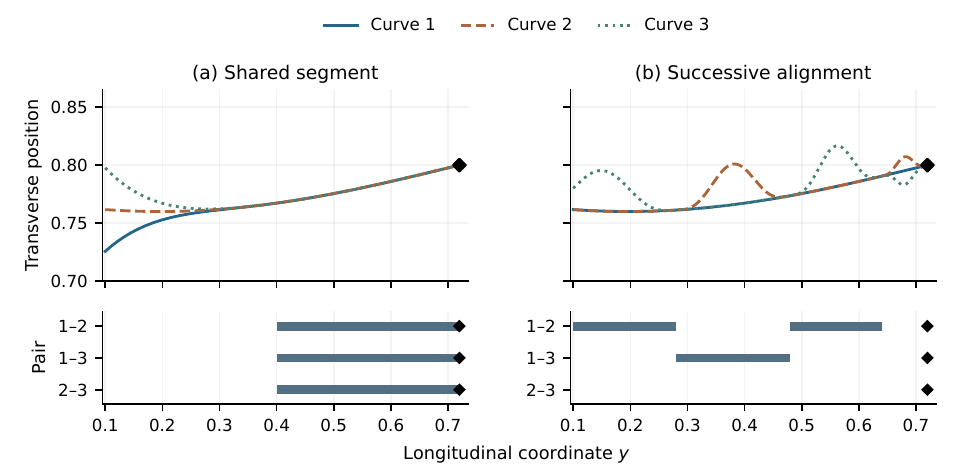}
\caption{Actual population paths up to the common target at longitudinal coordinate $y=0.72$. Lower panels mark positive-length matching intervals for each pair. In the successive design the first pair matches on two disjoint intervals and the first and third paths match in between. Diamonds mark the common target, including for the pair with only isolated pre-contact matches. The horizontal coordinate is $y=0.10+t$.}\label{fig:successive-matching}
\end{figure}

A second comparison tests disconnected matching intervals and changes in the membership of aligned groups. The three curves in \cref{fig:successive-matching} have the same target and contact tangent, but only two pairs share positive-length pre-contact intervals in the successive design. We cross these two geometries with constant anisotropic noise and spatially varying, channel-specific covariance. The noise specifications have the same marginal eigenvalues at each location, but the latter is nonseparable across channels and coordinates. The explicit profiles and covariance construction are in Appendix~\ref{app:simulation-models}. This factorial design preserves the estimator and bandwidth ($b=h$) across configurations.

For these configurations, the fixed-path full response-score covariance is the sum of a measurement-noise covariance and a design-signal covariance (Appendix~\ref{app:contact}). By \eqref{eq:design-covariance-order}, the design component is $O(h^2)$ for fixed fields and kernels. Its magnitude can nevertheless be considerable at practical bandwidths. At $n=24{,}000$, the design contribution for $K_1$ is less than $0.3\%$ of the noise covariance norm in the shared design and $34$--$35\%$ in the successive design. Including it reduces the discrepancy between the mean fitted and population fixed-path covariances from $64$--$70\%$ to $29$--$33\%$ in the successive design (\cref{tab:successive-covariance}). Crossed replacements of the fitted path and Green propagator also produce an interaction of $31$--$33\%$ of the oracle covariance norm, versus about $1\%$ in the shared design. Hence neither noise covariance alone nor an isolated path error explains the full discrepancy. These calculations concern the response-linear scores, not the exact covariance of the nonlinear bias-corrected residual. Appendix~\ref{app:successive-diagnostics} separates these references and gives the diagnostic details.

\subsection{Bias correction and studentization}\label{subsec:p2-studentization}
The effective-kernel variance in \eqref{eq:comparable-line-ratio} predicts that subtracting a pilot bias estimate without accounting for its variability can produce substantial size distortion. We test this prediction using three true contact curves and one noncontact in the smooth models. The latter has lateral offset 0.022. For the principal comparisons we use three global-null tests or a mixed family of two nulls and one alternative. The three configurations at $n=24{,}000$ use correlated shared paths, correlated crossings and independent measurement channels with shared paths. Each has 200 datasets. A correlated shared-path continuation uses 100 datasets at $n=96{,}000$.

The four procedures are undersmoothing without bias correction ($h_U=0.108(24000/n)^{0.18}$), an uncorrected main-bandwidth fit, and bias-corrected residuals with either the raw or adjusted covariance. For the last two we compare $b/h=1$ and $0.20/0.135$ (reported as 1.48). The raw and adjusted procedures at a given ratio have identical residuals. The undersmoothed sequence satisfies $nh_U^6\to0$ and $\log n/(nh_U^5)\to0$. The uncorrected main fit has no general centering guarantee at the principal bandwidth.

\begin{figure}[!htbp]
\centering
\includegraphics[width=0.86\linewidth]{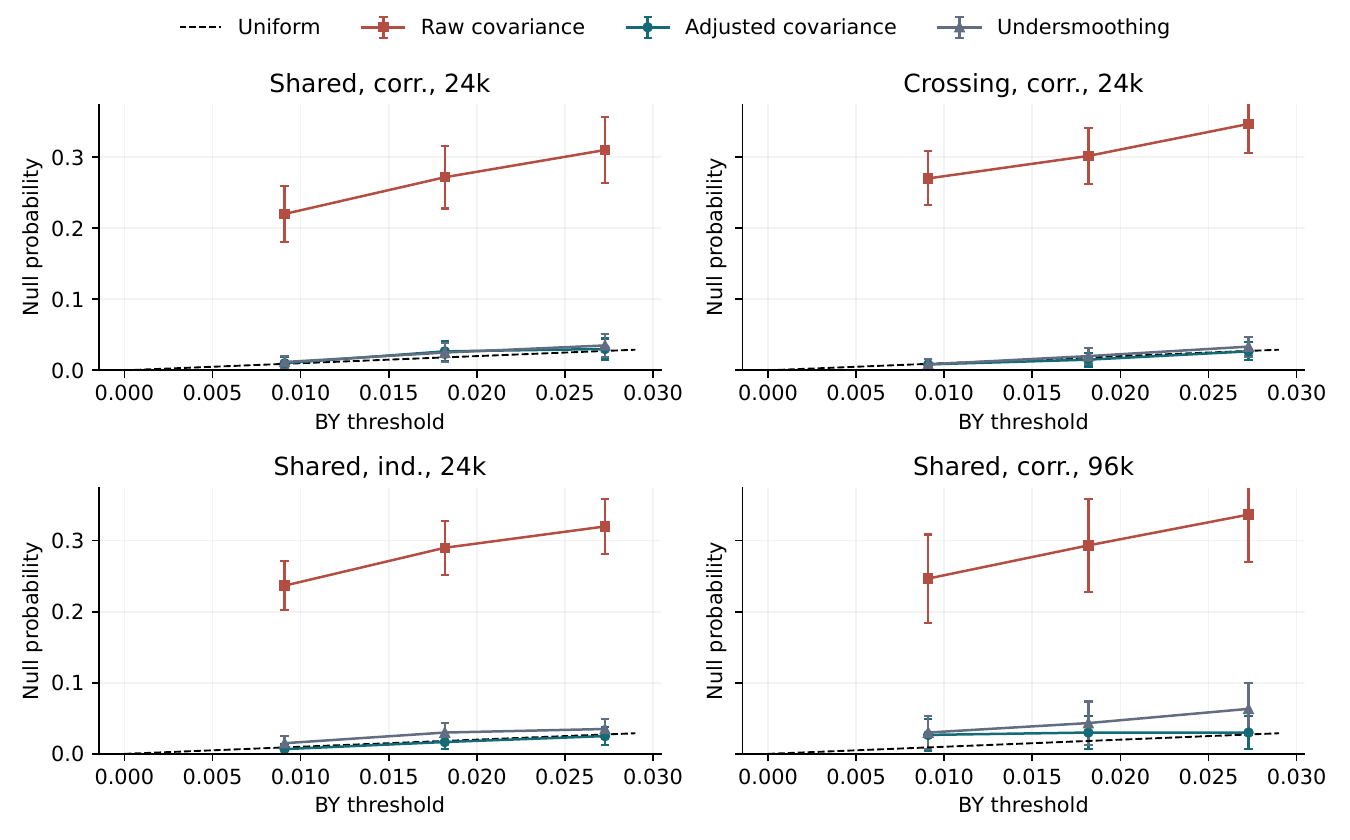}
\caption{Marginal null rejection frequencies at the three global-null BY cutoffs for the smooth-model refits. Error bars are $1.96$ dataset-level MCSEs, not simultaneous confidence intervals. The diagonal denotes uniform marginal probabilities. Raw and adjusted covariance use $b=h$.}\label{fig:p2-marginal-tails}
\end{figure}

With $b=h$, raw covariance gives marginal null rejection frequencies of $37.5$--$41.3\%$ at nominal level $5\%$, whereas adjustment gives $5.7$--$6.0\%$. Global-null FDR falls from $45$--$60\%$ to $2$--$3\%$. The same improvement is visible at the BY cutoffs (\cref{fig:p2-marginal-tails}). The paired dataset-bootstrap interval for the adjusted-minus-raw FDR difference in the correlated shared model is $[-49,-35]$ percentage points (4,000 resamples). The full comparison, including fallbacks, is in \cref{tab:p2-refits}.

Adjustment has a variance cost. With $h_U/h=0.8$ at $n=24{,}000$, the leading variance ratio relative to undersmoothing is
\[
\frac{\omega_{K_c}(\bm e)}{\omega_K(\bm e)}(h_U/h)^{d-1}
\simeq \begin{cases}1.90,&c=1,\\1.01,&c=0.20/0.135.\end{cases}
\]
In the correlated shared model the mixed-null power is $34.0\%$ at $b=h$, $60.5\%$ at $b/h=1.48$, and $61.0\%$ under undersmoothing. The median supremum path errors are 0.041 and 0.054 for the main and undersmoothed fits, respectively. A held-out known-null calibration diagnostic gives similar power ordering (\cref{tab:p2-matched}). The larger pilot ratio recovers much of the power without changing the main trajectory fit. Neither ratio is chosen from the data. Split-dataset covariance comparisons show that adjustment mainly improves covariance magnitude, rather than standardized dependence, in the correlated shared model (\cref{tab:p2-covariance}).

\subsection{Measurement uncertainty and directional resolution}\label{subsec:p2-branching}\label{subsec:p2-local-power}
\begin{figure}[!htbp]
\centering
\includegraphics[width=0.74\linewidth]{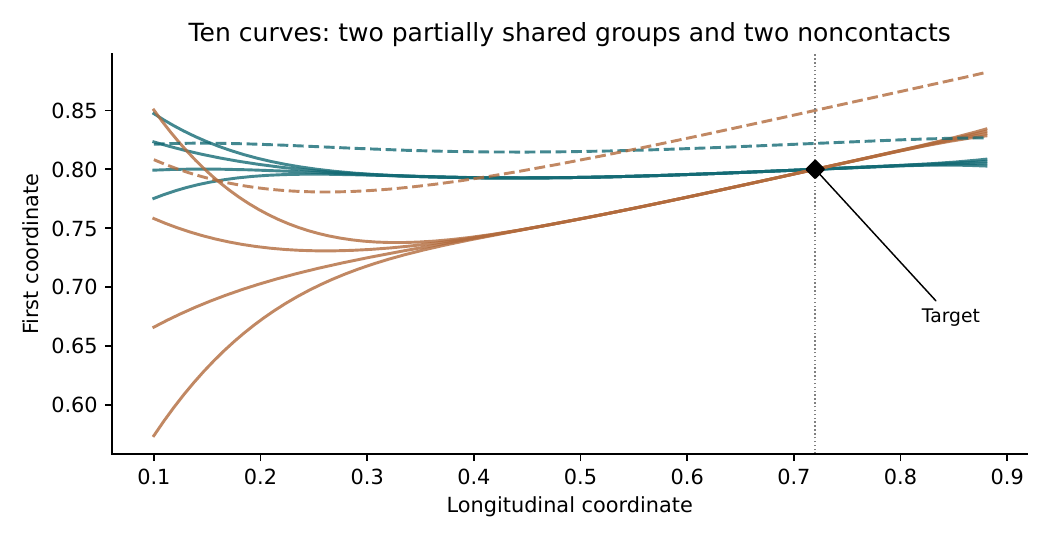}
\caption{Population ten-curve geometry. Solid paths represent contact nulls and dashed paths represent noncontacts. Colors distinguish matching groups. The diamond denotes the target. Shared portions may be superimposed.}\label{fig:p2-branch-geometry}
\end{figure}

To examine \cref{prop:local-projected-power}, we hold geometry and noise eigenvalues fixed and change their relative orientation. The ten-curve model in \cref{fig:p2-branch-geometry} has two matching groups with pre-contact durations 0.32 and 0.20 and different target tangents. Eight curves meet the target; two have lateral offsets 0.022 and 0.05. The Gaussian covariance is $\bm Q\otimes\bm D$, where $\bm Q=0.35\bm I_{10}+0.65\bm 1_{10}\bm 1_{10}^\top$ and
\[
\bm D=\operatorname{diag}(0.08^2,0.16^2,0.24^2)
\quad\text{or}\quad
\operatorname{diag}(0.24^2,0.16^2,0.08^2).
\]
We call these configurations smaller $x$-noise and smaller $z$-noise. Each uses 200 seed blocks, paired through the design and base Gaussian draws. We use $b=h$ for the two bias-corrected procedures.

\begin{figure}[!htbp]
\centering
\includegraphics[width=\linewidth]{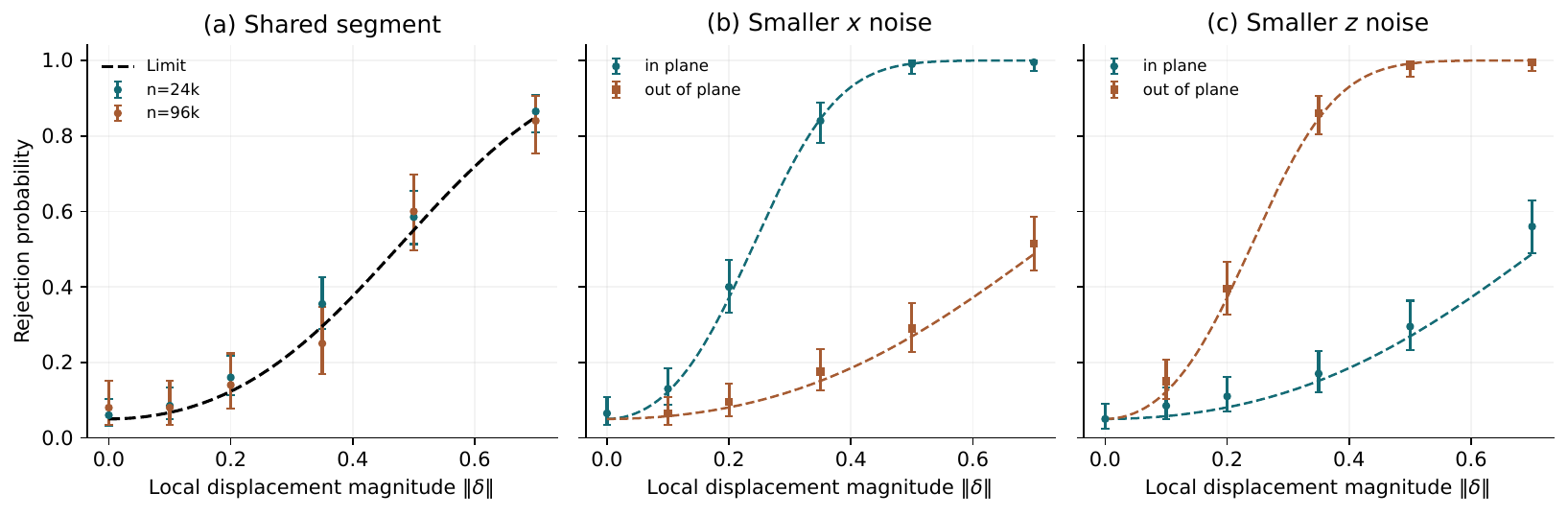}
\caption{Local power for adjusted covariance with $b=h$. Dashed curves use the population noncentral chi-square law in \eqref{eq:local-contact-power}; points show fitted rejection frequencies with pointwise exact 95\% binomial intervals. Panel (a) compares two sample sizes in the correlated shared model. Panels (b) and (c) compare the two normal directions of curve 2 in the ten-curve model at $n=24{,}000$. The zero shift is shared within each directional panel.}\label{fig:p2-local-power}
\end{figure}

We displace the target by $\bm\delta/a_n$ and recompute the minimizing time, bias and covariance. The local comparisons use marginal level $0.05$, not BY across the displaced targets. The noncentrality parameter $\bm\delta^\top\bm V_i^+\bm\delta$ predicts the reversal of directional power seen in \cref{fig:p2-local-power}. At $\|\bm\delta\|=0.35$, the predicted powers for the low- and high-variance directions are about $84.5\%$ and $15.1\%$. The fitted powers are $84.0\%$ and $17.5\%$ under smaller $x$-noise, and $86.0\%$ and $17.0\%$ under smaller $z$-noise, respectively. In the correlated smooth shared model, the predicted power at magnitude 0.5 is $55.1\%$, compared with $58.5\%$ and $60.0\%$ at the two sample sizes. These results illustrate normal-space resolution rather than a dependence of power on Euclidean distance alone.

A separate 32-dataset matched diagnostic isolates noise scale and cross-channel association (\cref{tab:noise-sensitivity}). Halving or doubling the noise SD gives fitted out-of-plane variance ratios close to $0.25$ and 4. Changing channel correlation with fixed marginal covariance leaves this variance nearly unchanged but increases the cross-path out-of-plane correlation from approximately zero to 0.60--0.64. Coordinate correlation with unchanged variances instead changes the within-path normal cross-covariance. These comparisons agree with the distinct roles of measurement scale, orientation and association in \eqref{eq:general-projected-covariance}. A single-realization spatial illustration in Appendix~\ref{app:p2r-history} shows how the region of contact-compatible targets changes with noise scale. It does not establish spatially pooled FDR control.

\subsection{Simultaneous inference and finite-sample limitations}\label{subsec:simulation-limitations}
The geometry/noise factorial in \cref{fig:successive-matching} evaluates the procedure beyond a single common trunk. Global-null families contain three contacts; mixed families contain two contacts and two noncontacts with lateral offsets 0.022 and 0.065. At $n=24{,}000$ and $b=h$, the adjusted covariance substantially reduces empirical FDR relative to raw covariance (\cref{tab:successive-performance}). Nevertheless, in the successive design the near-alternative power is only $5$--$6\%$, and the larger-offset power is $66$--$72\%$. In all four mixed configurations, the adjusted marginal rejection frequency exceeds $5\%$. Low BY FDR is not sufficient evidence of marginal calibration or good resolution. The global-null sample-size continuation and covariance comparisons in Appendix~\ref{app:successive-diagnostics} indicate a smaller finite-bandwidth design contribution at $n=96{,}000$, but the path--Green interaction remains substantial. We do not infer convergence from the two sample sizes.
\input{tables/successive_performance.tex}

In the ten-curve directional design, the eight-null FDR under smaller $x$-noise is $14\%$ for the uncorrected main fit and $57\%$ for raw covariance, compared with $3\%$ after adjustment. The corresponding adjusted mixed-family near-alternative powers are $86\%$ under smaller $x$-noise and $5.5\%$ under smaller $z$-noise, despite equal noise traces. The larger-offset power under smaller $z$-noise is only $54\%$ (\cref{tab:p2-branching}). These results illustrate the joint consequences of calibration and directional power. The complete ten-curve mixed family has asymptotic FDR bound $4\%$. Additional nested-family comparisons include nondiagonal covariance and variance-preserving $t_8$ errors (Appendix~\ref{app:p2r-history}).

\begin{figure}[!htbp]
\centering\includegraphics[width=0.88\linewidth]{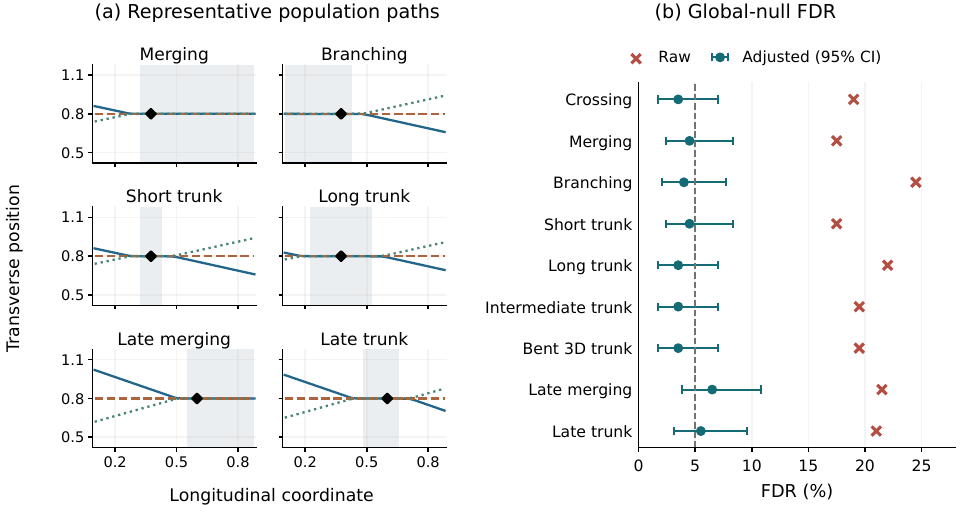}
\caption{Representative population paths (a) and global-null BY FDR for nine geometries (b). Shading denotes common intervals, diamonds mark the prespecified targets and colors distinguish fields. Adjusted estimates have pointwise 95\% Wilson intervals; crosses denote raw covariance for the same corrected residual. The dashed line marks 5\%. The three additional historical transition stress settings and all nine displayed settings are reported in \cref{tab:p2r-tails}.}\label{fig:p2r-precision}
\end{figure}
Finally, we examine crossing, merging, branching, trunk and late-alignment geometries with independent isotropic Gaussian channels. This study uses $n=24{,}000$, $h=0.135$, $b=0.20$, time step 0.005 and 200 refits per geometry (64 original and 136 additional seed blocks). Across the nine settings displayed in \cref{fig:p2r-precision}, adjusted global-null FDR ranges from 3.5 to 6.5 percent. Three additional historical transition stress settings yield higher FDR. All twelve prespecified settings and their marginal lower tails are retained in \cref{tab:p2r-tails}. The results describe calibration at these bandwidths, not uniform validity across fields.
\FloatBarrier

\section{Discussion}\label{sec:discussion}

The joint trajectory limit developed in this paper provides a geometric characterization of sampling dependence among integral curves estimated from shared observations. Isolated intersections give no limiting covariance, whereas shared portions may contribute through the propagated response second moments. At finite bandwidth, nearby but nonmatching portions can also contribute appreciably. The distinction between exact matching and finite-bandwidth proximity provides a basis for studying
dependence among more general collections of estimated trajectories.

Contact inference differs from inference on the entire fitted trajectory.
Normal projection removes both first-order time displacement and the leading random-design contribution, allowing the covariance of the
bias-corrected contact statistic to be estimated through adjusted response-linear scores. Comparable bandwidths accommodate the
trajectory-level bias--variance balance without requiring pointwise Hessian consistency. With radial kernels, the pilot adjustment changes
the projected covariance scale but preserves the standardized limiting dependence. Although marginal validity suffices for the fixed-family
BY guarantee, the joint law provides additional information about simultaneous rejection behavior and may serve as a basis for developing
procedures that exploit geometric dependence.

The local power result characterizes directional resolution through the propagated normal covariance. At the trajectory bias--variance balance, the method detects shifts on a smaller asymptotic scale than strict undersmoothing, although estimating bias incurs a finite-sample variance cost. The numerical studies demonstrate the importance of accounting for pilot variability in studentization and suggest that a larger pilot bandwidth can recover part of the power lost through bias correction while retaining the accuracy of the main trajectory estimate. These findings motivate bandwidth selection criteria that account for both trajectory estimation and inferential calibration, rather than optimizing either objective in isolation.

The finite-bandwidth covariance calculations further suggest how the approximation may be refined. In the successive-alignment models,
off-path design variation remains appreciable at practical bandwidths despite its asymptotically negligible contribution. The interaction
between path estimation and Green matrix estimation also indicates that these components should be studied jointly. A quantitative analysis of the corresponding remainder terms could lead to more informative calibration diagnostics and provide conditions under which the asymptotic approximation is reliable across different geometries.

The present numerical studies use synthetic oriented vector fields, and the processing of diffusion imaging data for an empirical application is ongoing. Such an application requires reliable channel identification and orientation, together with an observation model that reflects acquisition and preprocessing
\citep{Schilling2019Challenges,Descoteaux2025Pathways,
Schilling2026Preprocessing}.
Extending the framework to spatially dependent observations and deterministic voxel grids is therefore a natural direction for further research. The current formulation concerns exact contact at prespecified points, with nonrejection indicating insufficient evidence of noncontact rather than establishing connectivity.
Extending inference to neighborhoods and adaptively selected targets would broaden its applicability to spatial connectivity analysis.
These developments would connect the geometric characterization of trajectory uncertainty established here with simultaneous inference in more realistic imaging settings.
\FloatBarrier
{\setlength{\bibsep}{3pt}
\bibliographystyle{plainnat-doi}
\bibliography{references}
}
\clearpage
\appendix
\section{Supporting proofs for trajectory asymptotics}\label{app:trajectory}
For a fixed $C^1$ trajectory on the compact interval $[0,T]$, the
lower-chord condition is equivalent to injectivity of the path and
nonvanishing velocity.  Indeed, for $s\ne t$ the secant satisfies
\[
\frac{\bm{x}_i(t)-\bm{x}_i(s)}{t-s}=\int_0^1\dot{\bm{x}}_i\{s+\theta(t-s)\}\,d\theta.
\]
The right-hand side extends continuously to the diagonal, where it equals $\dot{\bm{x}}_i(t)$. Injectivity and nonvanishing velocity give a nonzero vector everywhere on the compact time square. Its norm therefore has a positive minimum.
Conversely, the lower-chord bound immediately implies injectivity
and nonvanishing velocity.  Thus, for fixed smooth paths, this
assumption does not impose an upper bound on curvature or exclude sharp
smooth turns. It excludes self-intersections and zero-speed points.
The constant need not be uniform over changing population fields.

In this appendix, the standing conditions refer to Section~\ref{subsec:standing-assumptions}. Let $\bm{v}_{\ell,h}(\bm x)=\E\{K_h(\bm x-\bm X)\bm Y_\ell\}$. Define the centered scores and process by
\[\bm\xi_{r,i}(t)=\bm\zeta_{r,i}(t)-\E\bm\zeta_{r,i}(t),\qquad \bm z_i(t)=n^{-1/2}\sum_r\bm\xi_{r,i}(t).\]
Write $\bm y_i=\widehat{\bm x}_i-\bm x_i$ and
\[
\Delta_n=\max_i\|\bm y_i\|_\infty,\quad
\eta_n=\max_i\sup_{s\le t}\|\widehat{\bm U}_i(t,s)-\bm U_i(t,s)\|.
\]
For a nonnegative spatial scale $\rho$, define the modulus of continuity of the second derivatives by
\[
\omega_2(\rho)=\max_{\ell\le L}\sup_{\substack{\bm{x}\in G_0,\ \bm{y}\in G_0^\delta\\\|\bm{y}-\bm{x}\|\le c_K\rho}}\|D^2\bm{v}_\ell(\bm{y})-D^2\bm{v}_\ell(\bm{x})\|.
\]
Uniform continuity gives $\omega_2(\rho)\to0$ as $\rho\downarrow0$. 
\begin{lemma}[Uniform multi-field kernel expansion]
\label{lem:multifield-kernel-expansion}
Under the standing conditions of Section~\ref{subsec:standing-assumptions}, uniformly over $\ell=1,\ldots,L$ and $\bm x\in G_0$,
\[
\widehat{\bm{v}}_\ell(\bm{x})-\bm{v}_\ell(\bm{x})
=
 h^2\bm{\beta}_\ell(\bm{x})
 +\frac1n\sum_{r=1}^n\{K_h(\bm{x}-\bm{X}_r)\bm{Y}_{\ell r}-\bm{v}_{\ell,h}(\bm{x})\}
 +o(h^2),
\]
where the remainder is deterministic and uniform.  \[
\max_{\ell\le L}\|\widehat{\bm{v}}_\ell-\bm{v}_\ell\|_{\infty,G_0}=O_{\mathrm p}\!\left(h^2+\sqrt{\frac{\log n}{nh^d}}\right),
\]
\[
\max_{\ell\le L}\|D\widehat{\bm{v}}_\ell-D\bm{v}_\ell\|_{\infty,G_0}=O_{\mathrm p}\!\left(h+\sqrt{\frac{\log n}{nh^{d+2}}}\right)
=o_{\mathrm p}(1).
\]
\end{lemma}

\begin{proof}
For \(\bm{x}\in G_0\) and sufficiently small \(h\), the compact support of
\(K\) stays in \(G_1\).  The uniform design and conditional mean restriction
give
\begin{align*}
\bm{v}_{\ell,h}(\bm{x})
&=\int_G K_h(\bm{x}-\bm{y})\bm{v}_\ell(\bm{y})\,d\bm{y}\\
&=\int K(\bm{z})\bm{v}_\ell(\bm{x}-h\bm{z})\,d\bm{z}.
\end{align*}
The integral Taylor remainder satisfies
\[
\bm{v}_\ell(\bm{x}-h\bm{z})
=\bm{v}_\ell(\bm{x})-hD\bm{v}_\ell(\bm{x})\bm{z}
  +h^2\int_0^1(1-\theta)
     D^2\bm{v}_\ell(\bm{x}-\theta h\bm{z})[\bm{z},\bm{z}]\,d\theta
\]
\[
\bm{v}_\ell(\bm{x}-h\bm{z})-\bm{v}_\ell(\bm{x})+hD\bm{v}_\ell(\bm{x})\bm{z}
 -\frac{h^2}{2}D^2\bm{v}_\ell(\bm{x})[\bm{z},\bm{z}]
=h^2\int_0^1(1-\theta)
 \{D^2\bm{v}_\ell(\bm{x}-\theta h\bm{z})-D^2\bm{v}_\ell(\bm{x})\}[\bm{z},\bm{z}]\,d\theta.
\]
Integrating the Taylor remainder against $K$ gives
\begin{align*}
\max_{\ell\le L}\|\bm{v}_{\ell,h}-\bm{v}_\ell-h^2\bm{\beta}_\ell\|_{\infty,G_0}
&\le\frac{h^2}{2}\left(\int|K(\bm{z})|\|\bm{z}\|^2\,d\bm{z}\right)\omega_2(h)\\
&=o(h^2).
\end{align*}
Since
\[
\widehat{\bm{v}}_\ell(\bm{x})-\bm{v}_{\ell,h}(\bm{x})=\frac1n\sum_{r=1}^n\{K_h(\bm{x}-\bm{X}_r)\bm{Y}_{\ell r}-\bm{v}_{\ell,h}(\bm{x})\},
\]
the first assertion follows.  Differentiating the convolution and using
\(\bm{v}_\ell\in C^2\) gives
\[
D\bm{v}_{\ell,h}(\bm{x})=\int K(\bm{z})D\bm{v}_\ell(\bm{x}-h\bm{z})\,d\bm{z},
\]
\[
\max_{\ell\le L}\|D\bm{v}_{\ell,h}-D\bm{v}_\ell\|_{\infty,G_0}\le h\left(\int |K(\bm{z})|\|\bm{z}\|\,d\bm{z}\right)
  \max_{\ell\le L}\|D^2\bm{v}_\ell\|_{\infty,G_0^\delta}
=O(h).
\]

For the stochastic bounds, let $B_n=(nh^d/\log n)^{1/2}$ and truncate the response norm at $B_n$. Only observations in $G_1$ can contribute to kernels centered in $G_0$ for small $h$. By the conditional moment assumption,
\[
\Prob\{\max_{r\le n:\,\bm{X}_r\in G_1}\|\bm{Y}_r\|>B_n\}\le CnB_n^{-(4+\nu)}=o(1).
\]
For $j=0,1$, each scalar coordinate of $D^j K_h(\bm{x}-\bm{X}_r)\bm{Y}_{\ell r}\ind\{\|\bm{Y}_r\|\le B_n\}$ has variance at most $Ch^{-d-2j}$ and absolute value at most $Ch^{-d-j}B_n$. Bernstein's inequality for the centered average at a fixed $\bm{x}$, with $t=A\sqrt{\log n/(nh^{d+2j})}$, gives
\[
\Prob\{\text{absolute centered average}>t\}\le 2\exp\left\{-\frac{nt^2}{C_1h^{-d-2j}+C_2h^{-d-j}B_nt}\right\}=2n^{-A^2/(C_1+C_2A)}.
\]
Here $C_1,C_2$ are fixed positive constants, and the exponent can be made arbitrarily large by increasing $A$. The truncation-expectation difference is at most $Ch^{-j}B_n^{-(3+\nu)}$, using conditional Markov's inequality and integration over a kernel support of volume $O(h^d)$. This is $o(\sqrt{\log n/(nh^{d+2j})})$.

Cover $G_0$ by a deterministic net of mesh $n^{-3}h^{d+2}$, with centers in $G_0$. Condition \eqref{eq:main-derivative-bandwidth} implies $\log(1/h)=O(\log n)$, so the cardinality is polynomial in $n$. Global boundedness of $D^{j+1}K$ gives, for $\bm{x},\bm{y}\in G_0$,
\[
\|D^j\widehat{\bm{v}}_\ell(\bm{x})-D^j\widehat{\bm{v}}_\ell(\bm{y})\|\le Ch^{-d-j-1}\|\bm{x}-\bm{y}\|\frac1n\sum_{r=1}^n\|\bm{Y}_{\ell r}\|\ind\{\bm{X}_r\in G_1\}.
\]
The indicator is valid because both endpoint kernel evaluations vanish for $\bm{X}_r\notin G_1$. The empirical average is $O_{\mathrm p}(1)$, and the mean obeys the same deterministic Lipschitz bound. The interpolation error is $O_{\mathrm p}(n^{-3}h^{1-j})$, negligible at either stochastic rate. A union bound over the net, all coordinates and fixed $L$, choosing $A$ sufficiently large, now gives
\[
\max_{\ell\le L}\|D^j\widehat{\bm{v}}_\ell-D^j\bm{v}_{\ell,h}\|_{\infty,G_0}=O_{\mathrm p}\left(\sqrt{\frac{\log n}{nh^{d+2j}}}\right),\qquad j=0,1.
\]
Combining these inequalities with the deterministic bounds completes
the proof.  The use of localization, truncation, and kernel maximal
inequalities follows the approach of
\citet{Gine2002Rates,EinmahlMason2005}. The finite-moment truncation
and spatial-net bounds are verified here for the present unnormalized
vector-field estimator.
\end{proof}

\begin{lemma}[Tube-time bound]
\label{lem:tube-time}
Assume \eqref{eq:lower-chord}. For every $h>0$,
\[
\sup_{1\le i\le m}
\sup_{\bm y\in\mathbb R^d}
\operatorname{Leb}
\left\{
t\in[0,T]:\|\bm{x}_i(t)-\bm{y}\|\le h
\right\}
\le
\frac{2h}{\gamma}.
\]
\end{lemma}

\begin{proof}
Fix \(i\) and \(\bm{y}\), and let $A=\{t\in[0,T]:\|\bm{x}_i(t)-\bm{y}\|\le h\}$.
If \(A\) is empty there is nothing to prove.  Otherwise, for arbitrary
\(s,t\in A\), the triangle inequality gives
\[
\|\bm{x}_i(t)-\bm{x}_i(s)\|
\le
\|\bm{x}_i(t)-\bm{y}\|+\|\bm{x}_i(s)-\bm{y}\|
\le2h.
\]
The trajectory-wise lower-chord condition therefore implies
\[
\gamma|t-s|
\le
\|\bm{x}_i(t)-\bm{x}_i(s)\|
\le2h,
\]
and hence $|t-s|\le2h/\gamma$ for every $s,t\in A$.
Thus the diameter of \(A\) is at most \(2h/\gamma\).  Since a measurable
subset of the real line has Lebesgue measure bounded by the length of its
convex hull, $\operatorname{Leb}(A)
\le\frac{2h}{\gamma}.$
The bound is uniform in \(i\) and \(\bm{y}\).
\end{proof}

\begin{lemma}[Oracle influence moments]
\label{lem:psi-fourth-moment}
Under the standing conditions, for $0\le s<t\le T$ and uniformly in $i\le m$,
\[
\E\|\bm{\xi}_{1,i}(t)\|^4\le Ch^{-(d-1)},\quad
\E\|\bm{\xi}_{1,i}(t)-\bm{\xi}_{1,i}(s)\|^2\le C(t-s),
\]
and
\[
\E\|\bm{\xi}_{1,i}(t)-\bm{\xi}_{1,i}(s)\|^4\le C(t-s)^2h^{-d}.
\]
\end{lemma}

\begin{proof}
Write $\delta=t-s$ and $Q(\bm{x})=\int_s^t|K_h(\bm{x}_i(u)-\bm{x})|\,du$ within this proof. The tube-time bound and Fubini give
\[\|Q\|_\infty\le Ch^{-d}\min(\delta,h),\quad \int Q(\bm{x})\,d\bm{x}=\delta\|K\|_1.\]
For $p=2,4$, multiply the second relation by $\|Q\|_\infty^{p-1}$ to obtain
\[
\int Q(\bm{x})^p\,d\bm{x}\le Ch^{-d(p-1)}\min(\delta,h)^{p-1}\delta.
\]
The conditional fourth moments on the kernel tubes and the propagators are bounded. After scaling the integrated response on $[s,t]$ by $h^{(d-1)/2}$, we obtain
\[
h^{d-1}\E\left\|\int_s^t\bm{U}_i(t,u)K_h(\bm{x}_i(u)-\bm{X}_1)\bm{Y}_{\ell_i1}\,du\right\|^2\le Ch^{-1}\min(\delta,h)\delta\le C\delta.
\]
\[
h^{2(d-1)}\E\left\|\int_s^t\bm{U}_i(t,u)K_h(\bm{x}_i(u)-\bm{X}_1)\bm{Y}_{\ell_i1}\,du\right\|^4\le Ch^{-d-2}\min(\delta,h)^3\delta.
\]
When $\delta\le h$, the last expression is at most $Ch^{-d-2}\delta^4\le Ch^{-d}\delta^2$. When $\delta>h$, it is at most $Ch^{-(d-1)}\delta\le Ch^{-d}\delta^2$. With $s=0$ and $t\le T$ it is at most $Ch^{-(d-1)}$. Centering changes each moment bound by at most a constant factor, by Jensen's inequality.

The Green semigroup identity gives
\[
\bm{\xi}_{1,i}(t)-\bm{\xi}_{1,i}(s)=h^{(d-1)/2}\int_s^t\bm{U}_i(t,u)\{K_h(\bm{x}_i(u)-\bm{X}_1)\bm{Y}_{\ell_i1}-\bm{v}_{\ell_i,h}(\bm{x}_i(u))\}\,du+\{\bm{U}_i(t,s)-\bm{I}_d\}\bm{\xi}_{1,i}(s).
\]
The last term has second moment at most $C\delta^2$ and fourth moment at most $C\delta^4h^{-(d-1)}$, because $\|\bm{U}_i(t,s)-\bm{I}_d\|\le C\delta$ and the full-prefix moment bounds were just established. The inequalities $(a+b)^2\le2(a^2+b^2)$ and $(a+b)^4\le8(a^4+b^4)$ now give the two increment bounds on the bounded time interval. All constants are uniform over the fixed family.
\end{proof}

\begin{lemma}[Oracle influence-process tightness]
\label{lem:oracle-tightness}
Under the standing conditions, the processes
\[
(\bm{z}_1,\ldots,\bm{z}_m)
=\frac1{\sqrt n}\sum_{r=1}^n
(\bm{\xi}_{r,1},\ldots,\bm{\xi}_{r,m})
\]
are tight in \(C([0,T];\mathbb R^{md})\). In particular,
\[
\max_{i\le m}\|\bm{z}_i\|_\infty=O_{\mathrm p}(1).
\]
\end{lemma}

\begin{proof}
The vectors \((\bm{\xi}_{r,1},\ldots,\bm{\xi}_{r,m})\) are i.i.d. over
\(r\), mean zero, and may have arbitrary within-observation
cross-field dependence.  For \(0\le s<t\le T\), independence over \(r\)
and the fourth-moment expansion give
\begin{align*}
\E\left\|
\frac1{\sqrt n}\sum_{r=1}^n
\{\bm{\xi}_{r,i}(t)-\bm{\xi}_{r,i}(s)\}
\right\|^4
&\le C
\left[\E\|\bm{\xi}_{1,i}(t)-\bm{\xi}_{1,i}(s)\|^2\right]^2
+\frac Cn \E\|\bm{\xi}_{1,i}(t)-\bm{\xi}_{1,i}(s)\|^4\\
&\le C(t-s)^2
\left(1+\frac1{nh^d}\right)\\
&\le C'(t-s)^2,
\end{align*}
where \(nh^d\to\infty\) follows from the standing bandwidth
conditions.  Each process has continuous sample paths and is zero
at \(t=0\).  The fourth-moment Kolmogorov tightness criterion
therefore yields tightness in \(C([0,T];\mathbb R^d)\). See
\citet{vanderVaartWellner1996}.  A finite product of tight families
is tight, which proves the stacked assertion without imposing independence across trajectories.

The moment and tightness bounds in the last two lemmas require only bounded kernels with uniformly compact support in rescaled coordinates, uniformly bounded conditional response moments, and, for tightness, a bandwidth $\rho$ satisfying $\rho\to0$ and $n\rho^d\to\infty$. Neither kernel normalization nor derivative consistency enters these two arguments. This is why the same bounds apply below to signed pilot and effective kernels and to measurement errors in place of responses.
\end{proof}

\begin{lemma}[Kernel-product covariance expansion]
\label{lem:master-cross-covariance}
Under the standing conditions, for every fixed pair $i,j\le m$,
\begin{align*}
&\sup_{0\le t_1,t_2\le T}\Bigg\|\bm{C}_{ij,h}(t_1,t_2)
-\frac1{h}\int_0^{t_1}\int_0^{t_2}\bm{U}_i(t_1,s)\bm{H}_{\ell_i\ell_j}\{\bm{x}_i(s)\}\Psi\!\left(\frac{\bm{x}_j(u)-\bm{x}_i(s)}{h}\right)\bm{U}_j(t_2,u)^\top\,du\,ds\Bigg\|\\
&\qquad\qquad\le Ch^{d-1}+C\sup_{\substack{\bm{x}\in G_0,\ \bm{y}\in G_0^\delta\\\|\bm{x}-\bm{y}\|\le c_Kh}}\|\bm{H}_{\ell_i\ell_j}(\bm{x})-\bm{H}_{\ell_i\ell_j}(\bm{y})\|\\
&\qquad\qquad=o(1).
\end{align*}
\end{lemma}

\begin{proof}
From the definition of $\bm{\xi}_{r,i}$, independence across observation
indices, and Fubini's theorem,
\begin{align*}
\bm{C}_{ij,h}(t_1,t_2)
&=\E\{\bm{\xi}_{1,i}(t_1)\bm{\xi}_{1,j}(t_2)^\top\}\\
&=h^{d-1}\int_0^{t_1}\int_0^{t_2}
\bm{U}_i(t_1,s)\bm F_h(s,u)\bm{U}_j(t_2,u)^\top\,du\,ds,
\end{align*}
where
\[
\bm F_h(s,u)=\E\!\left[K_{h}\{\bm{x}_i(s)-\bm{X}\}
K_{h}\{\bm{x}_j(u)-\bm{X}\}\bm{Y}_{\ell_i}\bm{Y}_{\ell_j}^\top\right]-\bm{v}_{\ell_i,h}\{\bm{x}_i(s)\}
\bm{v}_{\ell_j,h}\{\bm{x}_j(u)\}^\top.
\]
Conditioning on $\bm{X}=\bm{x}$ and substituting $\bm{x}=\bm{x}_i(s)-h\bm{z}$, with $d\bm{x}=h^d d\bm{z}$, yields
\begin{align*}
\E\!\left[K_{h}\{\bm{x}_i(s)-\bm{X}\}
K_{h}\{\bm{x}_j(u)-\bm{X}\}\bm{Y}_{\ell_i}\bm{Y}_{\ell_j}^\top\right]
=h^{-d}\int K(\bm{z})
K\!\left(\bm{z}+\frac{\bm{x}_j(u)-\bm{x}_i(s)}{h}\right) \bm{H}_{\ell_i\ell_j}\{\bm{x}_i(s)-h\bm{z}\}\,d\bm{z}.
\end{align*}
Consequently, the conditional second-moment and centering contributions
in the covariance integrand satisfy
\begin{align*}
h^{d-1}\bm F_h(s,u)
={}\frac1{h}\int K(\bm{z})
K\!\left(\bm{z}+\frac{\bm{x}_j(u)-\bm{x}_i(s)}{h}\right)
\bm{H}_{\ell_i\ell_j}\{\bm{x}_i(s)-h\bm{z}\}\,d\bm{z}
-h^{d-1}\bm{v}_{\ell_i,h}\{\bm{x}_i(s)\}
\bm{v}_{\ell_j,h}\{\bm{x}_j(u)\}^\top.
\end{align*}
Uniform boundedness of the variational matrices and conditional means
shows that the contribution of the second term to $\bm{C}_{ij,h}$
is $O(h^{d-1})$.  For the first term, compact kernel
support implies
\[
K(\bm{z})K\!\left(\bm{z}+\frac{\bm{x}_j(u)-\bm{x}_i(s)}{h}\right)\ne0
\ \Longrightarrow\ 
\|\bm{x}_j(u)-\bm{x}_i(s)\|\le2c_Kh.
\]
The approximation of $\bm{H}_{\ell_i\ell_j}\{\bm{x}_i(s)-h\bm{z}\}$ by
$\bm{H}_{\ell_i\ell_j}\{\bm{x}_i(s)\}$ has norm at most
\[
\|K\|_\infty\|K\|_1
\sup_{\substack{\bm{x}\in G_0,\ \bm{y}\in G_0^\delta\\\|\bm{x}-\bm{y}\|\le c_Kh}}
\|\bm{H}_{\ell_i\ell_j}(\bm{x})-\bm{H}_{\ell_i\ell_j}(\bm{y})\|
\ind\{\|\bm{x}_j(u)-\bm{x}_i(s)\|\le2c_Kh\}.
\]
By \cref{lem:tube-time}, uniformly in $s,t_2$,
\[
\operatorname{Leb}\{u\in[0,t_2]:
\|\bm{x}_j(u)-\bm{x}_i(s)\|\le2c_Kh\}\le\frac{4c_Kh}{\gamma}.
\]
Multiplication by $h^{-1}$ and integration over $s\in[0,t_1]$
therefore give the stated uniform bound.  Uniform continuity of
$\bm{H}_{\ell_i\ell_j}$ and $d\ge2$ complete the proof.
\end{proof}
\begin{lemma}[Trajectory linearization]
\label{lem:trajectory-linearization}
Under the standing conditions in \cref{subsec:standing-assumptions}, uniformly over $i=1,\ldots,m$,
\[
\sup_{0\le t\le T}
\left\|
a_n\{\widehat{\bm{x}}_i(t)-\bm{x}_i(t)\}
-
a_n\bm{B}_i(t)
-
\bm{z}_i(t)
\right\|
\xrightarrow{\mathrm p}0.
\]
In addition,
\[
\Delta_n=O_{\mathrm p}(a_n^{-1}),\quad
\eta_n=O_{\mathrm p}\!\left(h+\sqrt{\frac{\log n}{nh^{d+2}}}+\Delta_n\right)=o_{\mathrm p}(1).
\]
\end{lemma}

\begin{proof}
Uniform consistency of the field estimator gives
\[
\max_{\ell\le L}
\sup_{\bm{x}\in G_0}
\|\widehat{\bm{v}}_\ell(\bm{x})-\bm{v}_\ell(\bm{x})\|
=o_{\mathrm p}(1).
\]
Using \eqref{eq:interior-margin}, stop the estimated trajectory when $\|\bm{y}_i(t)\|$ first reaches $c_X/2$. Before this time, the line segment between $\bm{x}_i(t)$ and $\widehat{\bm{x}}_i(t)$ is contained in $G_0$. Let $e_{0,n}=\max_{\ell\le L}\|\widehat{\bm{v}}_\ell-\bm{v}_\ell\|_{\infty,G_0}$. The integral form of the first-order Taylor formula and boundedness of the population Jacobian imply
\[
\|\bm{y}_i(t)\|\le Te_{0,n}+C\int_0^t\|\bm{y}_i(s)\|ds.
\]
Gronwall's inequality gives $\sup_{s\le t}\|\bm{y}_i(s)\|\le Te^{CT}e_{0,n}$. Since $e_{0,n}=o_{\mathrm p}(1)$, the stopping boundary is not reached on an event of probability tending to one. Therefore $\Delta_n=o_{\mathrm p}(1)$, and all subsequent Taylor expansions are taken on this event.

By \eqref{eq:propagated-bias} and \eqref{eq:main-bias-bandwidth},
\[
a_n\max_{i\le m}\|\bm{B}_i\|_\infty=O(1).
\]
By \cref{lem:oracle-tightness}, which requires neither trajectory
linearization nor covariance-limit identification,
\[
\max_{i\le m}\|\bm{z}_i\|_\infty=O_{\mathrm p}(1).
\]
Consequently,
\[
a_n\max_{i\le m}
\|\bm{B}_i+\bm{z}_i/a_n\|_\infty
=O_{\mathrm p}(1).
\]

By variation of constants on the localized event, $\bm{y}_i(t)-\bm{B}_i(t)-\bm{z}_i(t)/a_n$ equals the integral against $\bm{U}_i(t,s)$ of the nonlinear increment
\[
\widehat{\bm{v}}_{\ell_i}(\bm{x}_i(s)+\bm{y}_i(s))-\widehat{\bm{v}}_{\ell_i}(\bm{x}_i(s))-D\bm{v}_{\ell_i}(\bm{x}_i(s))\bm{y}_i(s)
\]
and the deterministic smoothing remainder
\[
\bm{v}_{\ell_i,h}(\bm{x}_i(s))-\bm{v}_{\ell_i}(\bm{x}_i(s))-h^2\bm{\beta}_{\ell_i}(\bm{x}_i(s)).
\]
Let $e_{1,n}=\max_{\ell\le L}\|D\widehat{\bm{v}}_\ell-D\bm{v}_\ell\|_{\infty,G_0}$. The Taylor remainder in the kernel mean is bounded by $Ch^2\omega_2(h)$. The integral Taylor formula for the vector field in the localized neighborhood bounds the nonlinear integrand by $e_{1,n}\|\bm{y}_i(s)\|+C\|\bm{y}_i(s)\|^2$. Hence
\begin{equation}
\label{eq:trajectory-remainder}
\max_i\|\bm{y}_i-\bm{B}_i-\bm{z}_i/a_n\|_\infty\le C\{h^2\omega_2(h)+e_{1,n}\Delta_n+\Delta_n^2\}.
\end{equation}
Set $\alpha_n=e_{1,n}+\Delta_n=o_{\mathrm p}(1)$. Since $a_n h^2=O(1)$, the deterministic smoothing remainder is $o(a_n^{-1})$.
Using \eqref{eq:trajectory-remainder}, since $\bm{y}_i=(\bm{B}_i+\bm{z}_i/a_n)+(\bm{y}_i-\bm{B}_i-\bm{z}_i/a_n)$,
\[
\max_{i\le m}\|\bm{y}_i\|_\infty
\le{}\max_{i\le m}\|\bm{B}_i+\bm{z}_i/a_n\|_\infty +
C\alpha_n
\max_{i\le m}\|\bm{y}_i\|_\infty
+o_{\mathrm p}(a_n^{-1}).
\]
On the event $C\alpha_n\le1/2$, which has probability tending to one,
the last display can be absorbed to give
\[
a_n\max_{i\le m}\|\bm{y}_i\|_\infty=O_{\mathrm p}(1).
\]
Substitution into the remainder inequality yields
\[
a_n\max_{i\le m}\|\bm{y}_i-\bm{B}_i-\bm{z}_i/a_n\|_\infty=o_{\mathrm p}(1),
\]
which is the asserted linearization. Equation \eqref{eq:trajectory-remainder} and the uniform derivative bound in \cref{lem:multifield-kernel-expansion} also yield
\[
a_n\max_i\|\bm{y}_i-\bm{B}_i-\bm{z}_i/a_n\|_\infty=O_{\mathrm p}\left(h+\sqrt{\frac{\log n}{nh^{d+2}}}+a_n^{-1}\right)+O(a_nh^2\omega_2(h)).
\]
The constants may depend on the fixed fields and paths. This is not a
uniform bound over changing geometries.
For the propagator, the uniform derivative estimate from \cref{lem:multifield-kernel-expansion} and the trajectory consistency just established give
\begin{align*}
\max_i\sup_{0\le t\le T}
\left\|D\widehat{\bm{v}}_{\ell_i}\{\widehat{\bm{x}}_i(t)\}
-D\bm{v}_{\ell_i}\{\bm{x}_i(t)\}\right\|
&\le \max_{\ell\le L}\|D\widehat{\bm{v}}_\ell-D\bm{v}_\ell\|_{\infty,G_0}+\max_{\ell\le L}\|D^2\bm{v}_\ell\|_{\infty,G_0^\delta}
\max_i\|\widehat{\bm{x}}_i-\bm{x}_i\|_\infty\\
&=o_{\mathrm p}(1).
\end{align*}
The coefficients in the estimated Green equation are uniformly
bounded in probability.  More precisely, the integral equation and
Gronwall's inequality give
\begin{align*}
\|\widehat{\bm{U}}_i(t,s)\|
&\le\exp\left\{
\int_s^t
\left\|D\widehat{\bm{v}}_{\ell_i}\{\widehat{\bm{x}}_i(u)\}\right\|du
\right\}\\
&\le\exp\left\{T\left[
\max_{\ell\le L}\|D\bm{v}_\ell\|_{\infty,G_0^\delta}
+o_{\mathrm p}(1)\right]\right\}=O_{\mathrm p}(1).
\end{align*}
Differentiate the product $\bm{U}_i(t,u)\widehat{\bm{U}}_i(u,s)$ with respect to $u$. The two variational equations give
\begin{align*}
\frac{\partial}{\partial u}\{\bm{U}_i(t,u)\widehat{\bm{U}}_i(u,s)\}=\bm{U}_i(t,u)\big[D\widehat{\bm{v}}_{\ell_i}\{\widehat{\bm{x}}_i(u)\}-D\bm{v}_{\ell_i}\{\bm{x}_i(u)\}\big]\widehat{\bm{U}}_i(u,s).
\end{align*}
Integration from $s$ to $t$ gives
\[
\widehat{\bm{U}}_i(t,s)-\bm{U}_i(t,s)
={}\int_s^t\bm{U}_i(t,u)
\left[D\widehat{\bm{v}}_{\ell_i}\{\widehat{\bm{x}}_i(u)\}
-D\bm{v}_{\ell_i}\{\bm{x}_i(u)\}\right]
\widehat{\bm{U}}_i(u,s)\,du.
\]
Therefore
\[
\eta_n\le O_{\mathrm p}(1)(e_{1,n}+C\Delta_n)=O_{\mathrm p}\!\left(h+\sqrt{\frac{\log n}{nh^{d+2}}}+\Delta_n\right)=o_{\mathrm p}(1).
\]

\end{proof}

\begin{proof}[Proof of \cref{thm:general-matching-covariance}]
The individual lower-chord condition makes each $\bm{x}_j:[0,T]\to\mathbb R^d$
continuous and injective. Since $[0,T]$ is compact and its image is
Hausdorff, its inverse on $\bm{x}_j([0,T])$ is continuous. Consequently,
$A_{ij}=\bm{x}_i^{-1}\{\bm{x}_j([0,T])\}$ is closed and the matching map
$\lambda_{ij}=\bm{x}_j^{-1}\circ \bm{x}_i$ is continuous on $A_{ij}$.

By \cref{lem:master-cross-covariance}, it suffices to analyze the
leading deterministic shifted-kernel integral. For fixed $s,t_2$, put
\[
\bm L_h(s,t_2)=\frac1{h}\int_0^{t_2}
\Psi\!\left(\frac{\bm{x}_j(u)-\bm{x}_i(s)}{h}\right)
\bm{U}_j(t_2,u)^\top du.
\]
The tube-time bound, support of $\Psi$, and boundedness of $\bm{U}_j$ give
\[
\sup_{n,s,t_2}\|\bm L_h(s,t_2)\|
\le \frac{4c_K}{\gamma}\|\Psi\|_\infty
\sup_{0\le u\le t\le T}\|\bm{U}_j(t,u)\|<\infty.
\]
For $t_2=0$ the integral is zero. For $t_2>0$, if $s\notin A_{ij}$, the compact set $\bm{x}_j([0,T])$ has positive
distance from $\bm{x}_i(s)$, so $\bm L_h(s,t_2)=0$ eventually. If $s\in A_{ij}$,
write $u_0=\lambda_{ij}(s)$. When $u_0\in(0,t_2)$, substitute $u=u_0+h\tau$, with $du=h d\tau$. Wherever the integrand is nonzero,
$\gamma h|\tau|\le2c_Kh$, hence
$|\tau|\le2c_K/\gamma$. Uniform continuity of $\dot{\bm{x}}_j$
and $\bm{U}_j$ on this bounded interval gives
\[
\frac{\bm{x}_j(u_0+h\tau)-\bm{x}_i(s)}{h}
\longrightarrow \tau \bm{v}_{\ell_j}\{\bm{x}_i(s)\},
\]
\[
\bm{U}_j(t_2,u_0+h\tau)\longrightarrow \bm{U}_j(t_2,u_0).
\]
The bounded-support dominated-convergence theorem therefore yields
\[
\bm L_h(s,t_2)\longrightarrow
\bm{U}_j(t_2,u_0)^\top\omega_K\!\left[\bm{v}_{\ell_j}\{\bm{x}_i(s)\}\right].
\]
When $u_0>t_2$, $\bm L_h(s,t_2)$ is eventually zero because the distance to the compact prefix $\bm{x}_j([0,t_2])$ is positive. The exceptional conditions $u_0=0$
and $u_0=t_2$ occur for at most two distinct $s$ because $\bm{x}_i$ is
injective. Thus, for Lebesgue-almost every $s$, the limit equals
\[
\begin{cases}
\bm{U}_j(t_2,\lambda_{ij}(s))^\top\omega_K(\bm{v}_{\ell_j}(\bm{x}_i(s))),&s\in A_{ij},\ \lambda_{ij}(s)<t_2,\\
0,&\text{otherwise}.
\end{cases}
\]
Multiplying by the bounded continuous factor
$\bm{U}_i(t_1,s)\bm{H}_{\ell_i\ell_j}\{\bm{x}_i(s)\}$ and using the uniform
bound on $\bm L_h$ permits dominated convergence in $s\in[0,t_1]$.
This proves pointwise convergence to
\eqref{eq:general-matching-covariance} without any decomposition of
$A_{ij}$ into intervals and isolated points.

By \cref{lem:psi-fourth-moment} and Cauchy--Schwarz, uniformly in $n$,
\[
\|\bm{C}_{ij,h}(t_1,t_2)-\bm{C}_{ij,h}(s_1,s_2)\|
\le C(|t_1-s_1|^{1/2}+|t_2-s_2|^{1/2}).
\]
The limit inherits the same modulus. For a finite $\delta$-net $\mathcal G_\delta$ of $[0,T]^2$,
\[
\sup_{t,u\in[0,T]}\|\bm C_{ij,h}(t,u)-\bm C_{ij}(t,u)\|
\le\max_{(s,v)\in\mathcal G_\delta}\|\bm C_{ij,h}(s,v)-\bm C_{ij}(s,v)\|+C\delta^{1/2}.
\]
Taking the limit superior and then $\delta\downarrow0$ proves uniform convergence.
Each finite-$n$ covariance matrix is positive semidefinite and
has symmetric transpose blocks. Taking limits preserves both
properties. When $i=j$, injectivity forces $A_{ii}=[0,T]$ and
$\lambda_{ii}(s)=s$.  The formula then coincides with the diagonal
integral. If $A_{ij}$ is null, the displayed integral is zero.
By \cref{lem:trajectory-linearization}, uniformly over the fixed family,
\[
a_n(\widehat{\bm{x}}_i-\bm{x}_i)
=a_n\bm{B}_i+\frac1{\sqrt n}\sum_{r=1}^n\bm{\xi}_{r,i}+o_{\mathrm p}(1)
\quad\text{in }C([0,T];\mathbb R^d).
\]
Because \(a_nh^2\to\sqrt{\kappa}\),
\[
\max_{i\le m}
\|a_n\bm{B}_i-\bm{\mu}_i\|_\infty\le
\left|a_nh^2-\sqrt{\kappa}\right|
\max_{i\le m}\sup_{t\le T}
\left\|\int_0^t\bm{U}_i(t,s)\bm{\beta}_{\ell_i}\{\bm{x}_i(s)\}\,ds\right\|\longrightarrow0.
\]

For fixed time points $t_1,\ldots,t_k$ (here $k$ counts times) and arbitrary coefficients $\bm c_{ij}\in\R^d$, with $i=1,\ldots,m$ indexing trajectories and $j=1,\ldots,k$ indexing times in this calculation, consider the Cram\'er--Wold projection
\[
\frac1{\sqrt n}\sum_{r=1}^n
\sum_{i=1}^m\sum_{j=1}^k
\bm{c}_{ij}^\top\bm{\xi}_{r,i}(t_j).
\]
The variance is
\[
\sum_{i,i'=1}^m\sum_{j,j'=1}^k
\bm{c}_{ij}^\top \bm{C}_{ii',h}(t_j,t_{j'})\bm{c}_{i'j'}
\longrightarrow
\sum_{i,i'=1}^m\sum_{j,j'=1}^k
\bm{c}_{ij}^\top \bm{C}_{ii'}(t_j,t_{j'})\bm{c}_{i'j'}
\]
by the covariance convergence just established. The limit is nonnegative
because each finite-\(n\) variance is nonnegative.  Moreover,
\cref{lem:psi-fourth-moment} and fixed \(m,k\) give
\begin{align*}
\frac1n\E\left|
\sum_{i=1}^m\sum_{j=1}^k
\bm{c}_{ij}^\top\bm{\xi}_{1,i}(t_j)
\right|^4 &\le \frac Cn\max_{i\le m}\sup_{t\le T}
\E\|\bm{\xi}_{1,i}(t)\|^4\\
&\le\frac{C}{nh^{d-1}}
=\frac{C}{a_n^2}\longrightarrow0.
\end{align*}
Hence the triangular-array Lyapunov theorem gives a centered Gaussian
limit for each projection with positive limiting variance.  If the
limiting variance is zero, convergence to zero follows from Chebyshev's
inequality.  Cram\'er--Wold yields finite-dimensional convergence with
covariance \(\bm{C}_{ij}\).

The centered processes are tight in \(C([0,T];\mathbb R^{md})\) by
\cref{lem:oracle-tightness}.  Finite-dimensional convergence and
tightness yield a continuous Gaussian limit for the centered process with covariance
blocks \(\bm{C}_{ij}(t_1,t_2)\).  Deterministic mean convergence, trajectory
linearization, and Slutsky's theorem then give the stated \(\bm{Z}\) with
\[
\E\{\bm{Z}_i(t)\}=\bm{\mu}_i(t),\qquad
\Cov\{\bm{Z}_i(t_1),\bm{Z}_j(t_2)\}=\bm{C}_{ij}(t_1,t_2)
\]
in \(C([0,T];\mathbb R^{md})\).  The off-diagonal covariance blocks retain the dependence between field channels.
\end{proof}

For a single path the matching-time substitution in the proof is $u=s+h\tau$. The moment, tightness and finite-dimensional arguments with that single path give the marginal law without a pairwise covariance calculation. The same covariance proof applies to bounded Lipschitz kernels with common compact support converging uniformly to a fixed kernel, and to a continuous conditional second moment in place of $\bm H$. The autocorrelation converges uniformly by the common support and the error in the scaled double integral is bounded by its uniform error times the tube-time bound.

At a transverse intersection $(s_0,u_0)$, put $\bm F(s,u)=\bm x_j(u)-\bm x_i(s)$ and $\bm z=(s-s_0,u-u_0)^\top$. Then
\[
D\bm F(s_0,u_0)=[-\dot{\bm x}_i(s_0),\dot{\bm x}_j(u_0)],\qquad
\bm F(s,u)=D\bm F(s_0,u_0)\bm z+o(\|\bm z\|).
\]
The derivative has rank two. With $\sigma_{\min}$ denoting the smallest singular value, locally $\|\bm F(s,u)\|\ge\sigma_{\min}\{D\bm F(s_0,u_0)\}\|\bm z\|/2$. For finitely many transverse intersections and no other matching, compactness gives positive separation outside their neighborhoods. Consequently,
\[
\int_0^{t_1}\int_0^{t_2}\ind\{\|\bm F(s,u)\|\le2c_Kh\}\,du\,ds=O(h^2),\qquad
\|\bm C_{ij,h}(t_1,t_2)\|\le Ch^{-1}O(h^2)+Ch^{d-1}=O(h).
\]
For the tangency example $(s,0,0)$ and $(u,\zeta(u-t_*)^2,0)$, with fixed $\zeta\ne0$ and $t_*\in(0,T)$,
\[
\|\bm F(s,u)\|^2=(u-s)^2+\zeta^2(u-t_*)^4.
\]
The overlap thus requires $|u-s|\le2c_Kh$ and $|u-t_*|\le(2c_Kh/|\zeta|)^{1/2}$. Its area is at most $8c_Kh(2c_Kh/|\zeta|)^{1/2}$, giving
\[
\|\bm C_{ij,h}(t_1,t_2)\|\le Ch^{-1}O(h^{3/2})+Ch^{d-1}=O(h^{1/2}).
\]
Both are upper bounds, not uniform rates over changing geometries.

\section{Supporting proofs for contact inference}\label{app:contact}
Under the pilot kernel and basis conditions of Section~\ref{sec:dependent-fdr}, the population Gram matrix and effective kernel satisfy the following identities. For a polynomial $f$ of degree at most two, write $f(\bm u)=\bm p(\bm u)^\top\bm\theta$ in this calculation. Then
\[
\int K_{\mathrm p}(\bm u)f(\bm u)d\bm u=\bm q^\top\bm\theta
=\int K(\bm z)\{f(\bm z)-f(0)-Df(0)\bm z\}d\bm z.
\]
This establishes the moment identities for $K_c$ when $c<\infty$. The Gram matrix is positive definite because a nonzero polynomial cannot vanish on the open ball where $J$ is positive. For any bounded compactly supported kernel $Q$ with $\int Q=1$ (including a signed kernel) and $\bm w\ne\bm0$, with $\bm e=\bm w/\|\bm w\|$,
\[
\omega_Q(\bm w)=\frac1{\|\bm w\|}\int_{\bm e^\perp}\left\{\int_{\R}Q(\bm y+u\bm e)du\right\}^2 d\bm y>0.
\]
If the integral were zero, Fubini's theorem would imply $\int Q=0$. The integral over $\bm e^\perp$ uses $(d-1)$-dimensional Lebesgue measure on that hyperplane. To see the equivalence of the nondegeneracy conditions, use the diagonal case of \eqref{eq:general-projected-covariance}. For any vector $\bm z\in\R^d$, the quadratic form is
\begin{align*}
\bm z^\top\bm V_i\bm z=\int_0^{\tau_i}\omega_{K_c}(\dot{\bm x}_i(s))\,\big\|\bm\Omega_{\ell_i\ell_i}\{\bm x_i(s)\}^{1/2}\bm U_i(\tau_i,s)^\top\bm\Pi_i\bm z\big\|^2\,ds.
\end{align*}
Here the square root is the symmetric nonnegative matrix square root. All the line weights are strictly positive, so this quadratic form vanishes for the same vectors whether $K_c$ or $K$ is used.

\begin{lemma}[Integrated pilot expansion]\label{lem:integrated-pilot}
Under the standing conditions and the pilot kernel and basis conditions of Section~\ref{sec:dependent-fdr}, suppose $b\to0$ and $\liminf b/h>0$. Uniformly over the fixed trajectory family,
\begin{equation}\label{eq:comparable-pilot-expansion}
\begin{aligned}
 a_n\{\widehat{\bm B}_i(t)-\bm B_i(t)\}
 &=\frac{h^{(d-1)/2}}{\sqrt n}\frac{h^2}{b^2}\sum_{r=1}^n\int_0^t\bm U_i(t,s)
 K_{\mathrm p,b}\{\bm X_r-\bm x_i(s)\}\bm\varepsilon_{\ell_i r}\,ds+o_{\mathrm p}(1).
\end{aligned}
\end{equation}
with the remainder taken in $C([0,T];\mathbb R^d)$. The leading processes on the right are tight, and the pilot Gram matrices are uniformly invertible with probability tending to one.
\end{lemma}
\begin{proof}
For either bandwidth $\rho=h$ or $\rho=b$, put $r_\rho=\{\log n/(n\rho^d)\}^{1/2}$. The main bandwidth conditions and $\liminf b/h>0$ imply
\begin{equation}\label{eq:comparable-rates}
 r_h/h=o(1),\quad a_nr_h^2=\frac{\log n}{\sqrt{nh^{d+1}}}=o(1),\quad a_nh^2=O(1).
\end{equation}
For the second relation use $a_nr_h^2=(r_h/h)\sqrt{h\log n}$ and $h=O(n^{-1/(d+3)})$. Moreover $r_b=O(r_h)$, $r_b/b=o(1)$ and the tail condition holds at $b$ as well. The rates below use $r_b$.

We first establish the stochastic bounds needed for the fitted evaluation path. Define the matrix-valued noise average
\[
 \bm S_\ell(\bm x)=\frac1n\sum_r J_b(\bm X_r-\bm x)\bm p\{(\bm X_r-\bm x)/b\}\bm\varepsilon_{\ell r}^\top.
\]
For any fixed constant $D_0>0$, set $\delta_n=D_0/a_n$. The main derivative condition implies $a_nh=\sqrt{nh^{d+1}}\to\infty$. Since $b/h$ is bounded below, $\delta_n/b\to0$. With all center suprema taken over $G_0$,
\begin{align}
 \sup_{\bm x}\|\widehat{\bm M}(\bm x)-\bm M\|&=O_{\mathrm p}(r_b),\label{eq:comparable-gram-rate}\\
 \max_\ell\sup_{\bm x}\|\bm S_\ell(\bm x)\|&=O_{\mathrm p}(r_b),\label{eq:comparable-noise-rate}\\
 \max_\ell\sup_{\|\bm x-\bm y\|\le\delta_n}\|\bm S_\ell(\bm x)-\bm S_\ell(\bm y)\|&=O_{\mathrm p}\{(\delta_n/b)r_b\}.\label{eq:comparable-increment-rate}
\end{align}
We give the increment argument because it does not require the derivative of $J$ to be Lipschitz. For a coordinate of $g(\bm u)=J(\bm u)\bm p(\bm u)$, the function $g$ is compactly supported and Lipschitz. The normalized difference
\[
 \frac{b}{\delta_n}b^{-d}\big[g\{(\bm X-\bm x)/b\}-g\{(\bm X-\bm y)/b\}\big]
\]
has envelope $Cb^{-d}$ for $\|\bm x-\bm y\|\le2\delta_n$ and support contained in two balls of radius $Cb$. Its product with an error coordinate has second moment at most $Cb^{-d}$. Its untruncated mean is zero by conditional mean zero. Truncate the errors at $r_b^{-1}$. By the standing tail condition, the probability of any relevant truncation is $o(1)$. The truncated summands have envelope $Cb^{-d}/r_b$ and variance at most $Cb^{-d}$. The absolute truncation mean is at most $Cr_b^{3+\nu}=o(r_b)$ by the conditional moment bound and the support volume. For a fixed pair of centers, Bernstein's inequality for the truncated centered average at threshold $A r_b$ has exponent at least $C_A\log n$, where $C_A$ can be made arbitrarily large by increasing $A$ (use $nb^dr_b^2\asymp\log n$). The same envelope, variance and mean bounds apply to a single center without the difference normalization.

Cover the bounded center set by a net of mesh $n^{-M}$, with centers in the set. Both the number of centers and the number of pairs are polynomial in $n$ for fixed $M$. Retain pairs at distance at most $2\delta_n$. Any original pair at distance at most $\delta_n$ has such a net approximation for large $n$. The Lipschitz bound for the normalized difference in the two center arguments is $Cb^{-d}/\delta_n$ before multiplication by the error. On the truncation event the discretization error of the empirical average is at most $Cb^{-d}r_b^{-1}n^{-M}/\delta_n$, and the same deterministic bound applies to its mean. All inverse scales here grow at most polynomially by the standing bandwidth bounds and $a_n\le\sqrt n$ for large $n$. Choose fixed $M$ large enough that this error is $o(r_b)$, then choose $A$ to dominate the net cardinality exponent. A union bound proves \eqref{eq:comparable-increment-rate}. The single-center bound \eqref{eq:comparable-noise-rate} follows by the same argument with Lipschitz constant $Cb^{-d-1}$. For \eqref{eq:comparable-gram-rate} use $J\bm p\bm p^\top$ in place of $g$, bounded responses equal to one, and $\E\widehat{\bm M}=\bm M$ on the interior. These estimates imply uniform invertibility and $\sup_{\bm x}\|\widehat{\bm M}^{-1}-\bm M^{-1}\|=O_{\mathrm p}(r_b)$ by the inverse identity.

Let $\bm\theta_\ell(\bm x)$ be the coefficient matrix of the Taylor polynomial at scale $b$, so that
\[
\bm\theta_\ell(\bm x)^\top\bm p(\bm u)=\bm v_\ell(\bm x)+bD\bm v_\ell(\bm x)\bm u+\tfrac12 b^2D^2\bm v_\ell(\bm x)[\bm u,\bm u].
\]
Subtract this polynomial from each response in the normal equations. If $\bm E_\ell$ is the average of the Taylor remainders weighted by $J_b\bm p$, polynomial reproduction gives
\[
 \widehat{\bm\theta}_\ell(\bm x)-\bm\theta_\ell(\bm x)
 =\widehat{\bm M}(\bm x)^{-1}\{\bm S_\ell(\bm x)+\bm E_\ell(\bm x)\},
 \qquad \sup_{\ell,\bm x}\|\bm E_\ell(\bm x)\|=O_{\mathrm p}\{b^2\omega_2(b)\}.
\]
The last bound follows from the $C^2$ Taylor remainder and the constant coordinate of $\widehat{\bm M}$. The polynomial moments give $\bm\theta_\ell(\bm x)^\top\bm q/b^2=\bm\beta_\ell(\bm x)$. Contracting the transpose with $\bm q/b^2$ and using polynomial reproduction before replacing the Gram matrix yields
\begin{align}\label{eq:comparable-pilot-pointwise}
 \widehat{\bm\beta}_\ell(\bm x)-\bm\beta_\ell(\bm x)
 =\frac1{nb^2}\sum_r K_{\mathrm p,b}(\bm X_r-\bm x)\bm\varepsilon_{\ell r}
 +O_{\mathrm p}\{b^{-2}r_b^2+\omega_2(b)\},
\end{align}
uniformly, with the $O_{\mathrm p}$ interpreted as a uniform bound on the vector remainder. In particular the response in the leading term is the measurement error, not $\bm Y_{\ell r}$. Multiplication by $a_nh^2$ gives $o_{\mathrm p}(1)$, since $a_n(h/b)^2r_b^2=O(a_nr_h^2)=o(1)$ and $a_nh^2\omega_2(b)=o(1)$. This conclusion does not require $b^{-2}r_b\to0$.

By \cref{lem:trajectory-linearization}, $\Delta_n=O_{\mathrm p}(a_n^{-1})$, $\eta_n=o_{\mathrm p}(1)$, and $\Delta_n/b=o_{\mathrm p}(1)$. The deterministic bias integral with fitted path and propagator differs uniformly from $\bm B_i$ by $h^2o_{\mathrm p}(1)$, by uniform continuity of $\bm\beta_\ell$ and consistency of the path and propagator. Since $a_nh^2=O(1)$, its scaled error tends to zero. For the leading noise term, use \eqref{eq:comparable-increment-rate} on $\{\Delta_n\le D_0/a_n\}$. Its change on replacing the fitted path by the population path, with the fitted propagator held fixed, has scaled supremum of order
\[
 O_{\mathrm p}\left(a_n\frac{h^2}{b^2}\frac{D_0}{a_nb}r_b\right)=o_{\mathrm p}(1).
\]
The bound holds for every fixed $D_0$. Tightness of $a_n\Delta_n$ then removes the restriction. No independence of the fitted path and the data has been used.

It remains to replace the fitted Green matrix. Let $\bm f_i(s)$ denote the scaled noise forcing along the population path in \eqref{eq:comparable-pilot-expansion}, so that its integral against $\bm U_i(t,s)$ is $\bm u_i(t)$. Write $\bm u_i$ as $(h/b)^{(d+3)/2}$ times the centered integrated process using bandwidth $b$ and kernel $K_{\mathrm p}(-\cdot)$ with response $\bm\varepsilon_{\ell_i r}$. The moment and tightness arguments of \cref{lem:psi-fourth-moment,lem:oracle-tightness} apply at scale $b$ since $nb^d\to\infty$. The multiplier is bounded and tends to zero if $b/h\to\infty$. Thus $\bm u_i$ is tight in $C([0,T];\mathbb R^d)$ and $\|\bm u_i\|_\infty=O_{\mathrm p}(1)$. Let $\widetilde{\bm u}_i(t)=\int_0^t\widehat{\bm U}_i(t,s)\bm f_i(s)ds$. Writing $\bm A_i(t)=D\bm v_{\ell_i}\{\bm x_i(t)\}$ and $\widehat{\bm A}_i(t)=D\widehat{\bm v}_{\ell_i}\{\widehat{\bm x}_i(t)\}$, the difference satisfies
\[
 (\widetilde{\bm u}_i-\bm u_i)'=\widehat{\bm A}_i(\widetilde{\bm u}_i-\bm u_i)+(\widehat{\bm A}_i-\bm A_i)\bm u_i,
 \qquad (\widetilde{\bm u}_i-\bm u_i)(0)=0.
\]
Uniform main derivative consistency and path consistency imply $\|\widehat{\bm A}_i-\bm A_i\|_\infty=o_{\mathrm p}(1)$ and $\|\widehat{\bm A}_i\|_\infty=O_{\mathrm p}(1)$. Gronwall's inequality gives
\[
\|\widetilde{\bm u}_i-\bm u_i\|_\infty\le T\exp(T\|\widehat{\bm A}_i\|_\infty)\|\widehat{\bm A}_i-\bm A_i\|_\infty\|\bm u_i\|_\infty=o_{\mathrm p}(1).
\] In particular a bound on the integral of the absolute pointwise Hessian noise is not needed. Combining these estimates proves \eqref{eq:comparable-pilot-expansion}. All errors are uniform for the fixed finite family.
\end{proof}

\begin{lemma}[Adjusted score approximation]\label{lem:adjusted-score}
Assume the conditions of \cref{lem:integrated-pilot} and \eqref{eq:pilot-bandwidth}. For each trajectory under consideration, fix a time $t_i\in(0,T]$ and let $\widehat t_i\in[0,T]$ be a possibly data-dependent time with $\widehat t_i\pto t_i$. The fitted scores $\widehat{\bm\psi}_{r,i}(\widehat t_i)$ have bounded empirical second moments in probability. Their centered sample cross-covariance, projected on the left and right by $\widehat{\bm\Pi}_i(\widehat t_i)$ and $\widehat{\bm\Pi}_j(\widehat t_j)$, converges in probability. The limit is \eqref{eq:general-projected-covariance} with $\tau_i,\tau_j$ replaced by $t_i,t_j$ and the projectors evaluated at those times. For finite $c$, the unprojected score covariance has the same matching formula with $\bm H$ and weight $\omega_{K_c}$. For $c=\infty$ it has the original kernel limit. The diagonal assertion requires only the single path. For the raw scores obtained by omitting the pilot term, the corresponding covariance convergence holds with the original kernel under the standing conditions alone, without pilot conditions.
\end{lemma}
\begin{proof}
Use the oracle counterpart of \eqref{eq:fitted-adjusted-score} with the population paths, Green matrices and Gram matrix. Its main term is \eqref{eq:uncentered-influence}. Its pilot term is $(h/b)^{(d+3)/2}$ times
\[
b^{(d-1)/2}\int_0^t\bm U_i(t,s)K_{\mathrm p,b}\{\bm X_r-\bm x_i(s)\}\bm Y_{\ell_i r}\,ds.
\]
At either scale $\rho=h,b$, the kernel is bounded, Lipschitz and compactly supported in rescaled coordinates. On events of probability tending to one, replacing the population path and propagator by their fitted counterparts changes a score at scale $\rho$ by at most
\[
C\rho^{-(d-1)/2}\|\bm Y_{\ell_i r}\|\left(\eta_n+\Delta_n/\rho+\|\widehat{\bm M}^{-1}-\bm M^{-1}\|_{\infty,G_0}\right)
\ind\{\dist(\bm X_r,\bm x_i([0,T]))\le C\rho\}.
\]
The Gram error term is only needed for the pilot. Since $\Delta_n/\rho=o_{\mathrm p}(1)$, the enlarged tube around any observation is occupied for time at most $C\rho$ by \eqref{eq:lower-chord}. Uniform Gram replacement changes the pilot kernel by at most a constant times the inverse error at scale $b$. The population tube is covered by $O(1/\rho)$ balls of radius $C\rho$, so the expectation of $\rho^{-(d-1)}\|\bm Y_{\ell_i r}\|^2$ times its indicator is bounded. Markov's inequality gives an $O_{\mathrm p}(1)$ empirical average of this quantity. Squaring the displayed pointwise bound and averaging over $r$ therefore gives an error of order
\[
O_{\mathrm p}\bigl((\eta_n+\Delta_n/\rho+r_b)^2\bigr)
\]
for the pilot component before its multiplier, where $r_b=\{\log n/(nb^d)\}^{1/2}$. The $r_b$ term is omitted for the main component. The squared pilot multiplier is $(h/b)^{d+3}$, which is bounded. Both contributions thus tend to zero in empirical squared supremum norm. This argument controls the fitted scores on the same observations used to estimate the paths and Gram matrices.

For either component denote its oracle score at scale $\rho$ by $\bm s_r(t)$, fixing the trajectory for this calculation. To justify selected times compare $\bm s_r(t_i)$ with $\bm s_r(t)$ for $|t-t_i|\le\delta$. By the semigroup identity the contribution from the common prefix changes by at most $C\delta$ times the earlier score. The remaining integral is over the arc $[t_i-\delta,t_i+\delta]\cap[0,T]$. Its tube is covered by $O(1+\delta/\rho)$ balls and has volume at most $C\rho^{d-1}(\delta+\rho)$. The same empirical tube bound gives
\[
\frac1n\sum_r\sup_{|t-t_i|\le\delta}\|\bm s_r(t)-\bm s_r(t_i)\|^2=O_{\mathrm p}(\delta^2+\delta+\rho).
\]
Here the bound for the common prefix uses its bounded empirical squared supremum moment, which follows from the full-path tube bound. Take a deterministic $\delta\downarrow0$ slowly enough that $|\widehat t_i-t_i|\le\delta$ with probability tending to one. No rate relative to $h$ is needed. The fitted adjusted scores at the selected times thus approximate the oracle adjusted scores at fixed times in empirical squared norm.

The moment bounds at scales $h$ and $b$, together with the positive lower bound on $b/h$, imply bounded oracle second moments and fourth moments at most $Ch^{-(d-1)}$. For a pair of score vectors, Cauchy--Schwarz bounds the variance of each empirical second-moment entry by $C/(nh^{d-1})$. Empirical means converge to their expectations by the bounded second moments. Thus the centered empirical covariance differs from the population covariance by $o_{\mathrm p}(1)$. For the transfer, denote the fitted and oracle selected-time scores by $\widehat{\bm s}_{r,i}$ and $\bm s_{r,i}$ within this calculation. Write $\|\bm s_i\|_n^2=n^{-1}\sum_r\|\bm s_{r,i}\|^2$. Then
\begin{align*}
\left\|n^{-1}\sum_r(\widehat{\bm s}_{r,i}\widehat{\bm s}_{r,j}^\top-\bm s_{r,i}\bm s_{r,j}^\top)\right\|\le\|\widehat{\bm s}_i-\bm s_i\|_n\|\widehat{\bm s}_j\|_n+\|\bm s_i\|_n\|\widehat{\bm s}_j-\bm s_j\|_n=o_{\mathrm p}(1).
\end{align*}
The same bound applies after empirical centering, which contracts the empirical squared norm. For finite $c$, the oracle score uses the rescaled kernel $K_{b/h}$, with common bounded support and uniform convergence to $K_c$. The matching covariance proof in Appendix~\ref{app:trajectory} applies. For $c=\infty$, the pilot multiplier tends to zero and its second moments are bounded, giving the raw covariance limit. The fitted projectors converge by field and path consistency. The identity \eqref{eq:tangential-cancellation} eliminates the design term in the limiting score covariance. This establishes the projected limit, including the diagonal case. The proof for the main component alone establishes the raw covariance limit and uses none of the pilot assumptions.
\end{proof}

\paragraph{Proof of Theorem~\ref{thm:feasible-contact}.}
By the trajectory linearization and integrated pilot expansion, the process $a_n(\widehat{\bm x}_i-\bm x_i-\widehat{\bm B}_i)$ is tight. The localization inequality in Section~\ref{subsec:joint-contact-limit} gives $\widehat\tau_i-\tau_i=O_{\mathrm p}(a_n^{-1})$. Taylor expansion and asymptotic equicontinuity give
\begin{align*}
a_n\{\widehat{\bm x}_i(\widehat\tau_i)-\bm a-\widehat{\bm B}_i(\widehat\tau_i)\}
=a_n\{\widehat{\bm x}_i(\tau_i)-\bm x_i(\tau_i)-\widehat{\bm B}_i(\tau_i)\}+a_n(\widehat\tau_i-\tau_i)\dot{\bm x}_i(\tau_i)+o_{\mathrm p}(1).
\end{align*}
The right-hand side is $O_{\mathrm p}(1)$. Since $\widehat{\bm\Pi}_i\xrightarrow{\mathrm p}\bm\Pi_i$ and $\bm\Pi_i\dot{\bm x}_i(\tau_i)=\bm0$, the projected residual equals the population projection of the first term up to $o_{\mathrm p}(1)$.

The centered main design score at $\tau_i$ is negligible after projection. Indeed, \eqref{eq:design-covariance-order} below with $Q=K$ bounds its covariance by $O(h^2)$. Independence across observations implies the same bound for the covariance of its normalized sum, which is therefore $o_{\mathrm p}(1)$. The measurement-error term alone gives
\begin{multline}\label{eq:common-contact-expansion}
\widehat{\bm R}_i=\frac{h^{(d-1)/2}}{\sqrt n}\sum_r\int_0^{\tau_i}\bm\Pi_i\bm U_i(\tau_i,s)\big[K_h\{\bm x_i(s)-\bm X_r\}\\
-(h/b)^2K_{\mathrm p,b}\{\bm X_r-\bm x_i(s)\}\big]\bm\varepsilon_{\ell_i r}\,ds+o_{\mathrm p}(1).
\end{multline}
For finite $c$ the bracket is the effective kernel at scale $h$. The covariance calculation of Appendix~\ref{app:trajectory}, applied to the error cross-blocks, gives \eqref{eq:general-projected-covariance}. For $c=\infty$ the scaled pilot process vanishes and the limit uses $K$. The fourth-moment bound and the triangular-array Lyapunov argument apply to the projected score, with variance-zero directions handled by Chebyshev's inequality. This proves the Gaussian limit directly, without requiring the entire corrected trajectory covariance. \Cref{lem:adjusted-score} proves consistency of the projected score covariance. The single-curve argument uses only the diagonal case and requires no off-diagonal limits.

Under \cref{ass:studentization}, $\bm V_i$ has rank $d-1$ and the fitted covariance has rank at most $d-1$. Weyl's inequality \citep{StewartSun1990Matrix} gives exactly $d-1$ positive eigenvalues with probability tending to one. For a covariance $\bm V=\bm\Pi\bm V\bm\Pi$ positive definite on the normal space, the identity
\[
\bm V^+=(\bm V+\bm I_d-\bm\Pi)^{-1}-(\bm I_d-\bm\Pi)
\]
follows by acting on the normal and tangent subspaces. Inverse continuity proves fitted pseudoinverse consistency. Interior localization, uniform field consistency, interior containment and the pilot Gram bound make the guard failure probabilities vanish, also for the specified tolerances. The quadratic mapping gives the claimed laws. The proof uses no interior first-order condition, so it also applies at a terminal null for the auxiliary test omitting only the endpoint guard. Finally, if $\liminf b/h>0$, every subsequence has a further subsequence with ratio converging in $(0,\infty]$. The marginal chi-square limit is the same for all of them. A fixed joint covariance limit need not exist without convergence of the ratio.

\paragraph{Consistency under fixed noncontact alternatives.} Retain the standing and pilot conditions, including ratio convergence in \eqref{eq:pilot-bandwidth}. If its population minimizing time is unique and interior, uniform path consistency gives $\widehat\tau_i\to\tau_i$ in probability. Positive curvature of the distance function is unnecessary. The score approximation applies at this time and the same rank argument applies if $\bm V_i$ is positive definite on the normal space. Since $a_n\widehat{\bm B}_i$ is tight, and the fitted minimizer satisfies the interior first-order condition with probability tending to one, $\widehat{\bm R}_i/a_n\to\bm x_i(\tau_i)-\bm a$ in probability. This nonzero vector is normal to the population tangent, so
\[
\widehat T_i/a_n^2\to\{\bm x_i(\tau_i)-\bm a\}^\top\bm V_i^+\{\bm x_i(\tau_i)-\bm a\}>0
\]
in probability and $\widehat P_i\to0$. This covariance assumption is specific to the alternative and is not needed for false discovery control at the nulls.

\begin{corollary}[Dependence of studentized contact statistics]
\label{cor:projected-studentized-dependence}
For distinct $i,j\in I_0$, under \cref{thm:feasible-contact,ass:studentization} with both contacts interior, the limiting statistics satisfy $\Cov(T_i,T_j)=2\|(\bm{V}_i^+)^{1/2}\bm{\Gamma}_{ij}(\bm{V}_j^+)^{1/2}\|_{\mathrm F}^2.$

Their correlation is
\begin{equation}\label{eq:quadratic-correlation}
\operatorname{Corr}(T_i,T_j)=\frac{\|(\bm{V}_i^+)^{1/2}\bm{\Gamma}_{ij}(\bm{V}_j^+)^{1/2}\|_{\mathrm F}^2}{d-1}.
\end{equation}
They are independent if and only if $\bm{\Gamma}_{ij}=0$. In addition, writing $A_{ij}^{\bm a}=\{s\in A_{ij}:s\le\tau_i,\ \lambda_{ij}(s)\le\tau_j\}$ for the pre-contact matching set,
\[
\operatorname{Corr}(T_i,T_j)\le C\operatorname{Leb}(A_{ij}^{\bm a})^2\sup_{\bm x\in G_0}\|\bm\Omega_{\ell_i\ell_j}(\bm x)\|_{\mathrm F}^2.
\]
The constant depends on the fixed paths, effective kernel and marginal positive eigenvalues. Pairwise nonnegative covariance does not by itself establish positive regression dependence on a subset (PRDS).
\end{corollary}
\begin{proof}
Write $\bm{A}=\bm{V}_i^+$ and $\bm{B}=\bm{V}_j^+$ within this proof. Expanding $T_i=\bm{W}_i^\top\bm{A}\bm{W}_i$ and $T_j=\bm{W}_j^\top\bm{B}\bm{W}_j$ gives a sum of products of Gaussian coordinates. Isserlis' identity \citep{Isserlis1918} gives
\[
\Cov(W_{i,a}W_{i,b},W_{j,c}W_{j,e})=(\bm{\Gamma}_{ij})_{ac}(\bm{\Gamma}_{ij})_{be}+(\bm{\Gamma}_{ij})_{ae}(\bm{\Gamma}_{ij})_{bc}.
\]
Multiplication by $A_{ab}B_{ce}$ and summation over the four indices, using symmetry of $\bm{B}$, yields
\[
\Cov(T_i,T_j)=2\sum_{a,b,c,e}A_{ab}B_{ce}(\bm{\Gamma}_{ij})_{ac}(\bm{\Gamma}_{ij})_{be}.
\]
Symmetry of $\bm{A},\bm{B}$ gives
\[
\Cov(T_i,T_j)=2\operatorname{tr}(\bm{A}\bm{\Gamma}_{ij}\bm{B}\bm{\Gamma}_{ij}^\top)=2\|\bm{A}^{1/2}\bm{\Gamma}_{ij}\bm{B}^{1/2}\|_{\mathrm F}^2.
\]
The marginal chi-square laws have variance $2(d-1)$, giving the correlation identity. If $\bm{\Gamma}_{ij}=0$, Gaussianity implies independence of the residuals and their quadratic forms. Conversely, independence gives $\bm{A}^{1/2}\bm{\Gamma}_{ij}\bm{B}^{1/2}=0$. Multiplication by $\bm{V}_i^{1/2}$ and $\bm{V}_j^{1/2}$ gives $\bm{\Pi}_i\bm{\Gamma}_{ij}\bm{\Pi}_j=0$ since $\bm{V}_i^{1/2}(\bm{V}_i^+)^{1/2}=\bm{\Pi}_i$ by the rank result. As $\bm{\Gamma}_{ij}=\bm{\Pi}_i\bm{\Gamma}_{ij}\bm{\Pi}_j$, it follows that $\bm{\Gamma}_{ij}=0$.

To obtain the bound, use \eqref{eq:general-projected-covariance}, bounded Green matrices and bounded line weights along the regular paths to get
\[
\|\bm\Gamma_{ij}\|_{\mathrm F}\le C\operatorname{Leb}(A_{ij}^{\bm a})\sup_{\bm x\in G_0}\|\bm\Omega_{\ell_i\ell_j}(\bm x)\|_{\mathrm F}.
\]
If $\lambda_i^{\min}$ and $\lambda_j^{\min}$ denote the smallest positive eigenvalues of $\bm V_i$ and $\bm V_j$, respectively, \eqref{eq:quadratic-correlation} is bounded by $\|\bm\Gamma_{ij}\|_{\mathrm F}^2/\{(d-1)\lambda_i^{\min}\lambda_j^{\min}\}$. Combining the two bounds proves the claim. It does not imply monotonicity in matching duration when the propagation matrices or marginal covariances also change.
\end{proof}
\begin{corollary}[Joint Gaussian reference for BY]
\label{cor:global-null-fdr}
For $m_0>0$, suppose all true nulls are interior and satisfy \cref{thm:feasible-contact,ass:studentization}, and every fixed false null has a unique interior minimizing time and positive normal covariance at that time. No alternative condition is needed under the global null. Let $(\bm{W}_i)_{i\in I_0}\sim\mathrm{N}_{m_0d}(0,\bm{\Gamma})$. Form a reference vector $P^*$ with entries $\overline F_{\chi^2_{d-1}}(\bm{W}_i^\top\bm{V}_i^+\bm{W}_i)$ for true nulls and zero for false nulls. Denote by $\operatorname{FDP}(P^*,I_0)$ the false discovery proportion obtained by applying the same BY rule to this vector. Then
\begin{equation}\label{eq:global-null-probability}
\operatorname{FDR}_n\longrightarrow\E\{\operatorname{FDP}(P^*,I_0)\}.
\end{equation}
The expression is zero if $m_0=0$. Under the global null it equals the probability of at least one BY rejection. Conditional Gaussian simulation with the estimated true-null covariance submatrix and the corresponding estimated marginal pseudoinverses consistently approximates this reference expectation as $n$ and the number of independent conditional simulation draws both tend to infinity. This statement uses known null labels, as in a synthetic experiment, or assumes the global null. It is not a finite-sample guarantee or a procedure for estimating the actual FDR with unknown null labels.
\end{corollary}
\begin{proof}
For $m_0=0$ the FDP is identically zero. Otherwise, let $f(p)=\operatorname{FDP}(p,I_0)$ for $p\in[0,1]^m$. Write $\widehat P=(\widehat P_1,\ldots,\widehat P_m)$. The joint true-null law and fixed-alternative consistency give $\widehat P\Rightarrow P^*$. The discontinuity set of $f$ satisfies
\[
\operatorname{Disc}(f)\subseteq\bigcup_{i=1}^m\bigcup_{k=1}^m\{p:p_i=c_k\},\qquad
\Prob\{P^*\in\operatorname{Disc}(f)\}\le\sum_{i=1}^m\sum_{k=1}^m\Prob(P_i^*=c_k)=0.
\]
Here $\operatorname{Disc}(f)$ denotes the discontinuity set. The last equality uses the uniform true-null marginals and the zero false-null coordinates. By the continuous mapping theorem and boundedness of $f$ \citep{vanderVaart1998Asymptotic},
\[
f(\widehat P)\Rightarrow f(P^*),\qquad \E f(\widehat P)\to\E f(P^*).
\]
For the conditional reference, take $\bm Z\sim N(\bm0,\bm I_{m_0d})$ independent of the data. Write $\widehat{\bm\Gamma}$ for the estimated true-null covariance submatrix. Couple the estimated and population Gaussian vectors by
\[
\widehat{\bm W}^*=\widehat{\bm\Gamma}^{1/2}\bm Z,\qquad \bm W^*=\bm\Gamma^{1/2}\bm Z.
\]
Continuity of the nonnegative matrix square root and the normal-space rank argument give
\[
\|\widehat{\bm\Gamma}^{1/2}-\bm\Gamma^{1/2}\|\xrightarrow{\mathrm p}0,\qquad
\widehat{\bm V}_i^+\xrightarrow{\mathrm p}\bm V_i^+\quad(i\in I_0).
\]
Along every subsequence with almost sure convergence of these estimates, the induced reference vector $\widehat P^*$ (using estimated marginal pseudoinverses and zeros at false nulls) converges to $P^*$ for almost every $\bm Z$. Bounded convergence and the subsequence criterion yield
\[
\E_{\bm Z} f(\widehat P^*)\xrightarrow{\mathrm p}\E_{\bm Z} f(P^*).
\]
For $B$ independent conditional draws $\widehat P^{*(j)}$,
\[
\operatorname{Var}\left\{B^{-1}\sum_{j=1}^B f(\widehat P^{*(j)})\,\middle|\,\text{data}\right\}\le(4B)^{-1}.
\]
Conditional Chebyshev's inequality completes the proof as $B\to\infty$. No full covariance inverse is required.
\end{proof}

\paragraph{Exact variance comparison.}
For the radial kernel $K=J$ specified in Section~\ref{sec:numerical} in $d=3$, rotational invariance and the polynomial moment equations imply
\[
 K_{\mathrm p}(\bm z)=K(\bm z)(39\|\bm z\|^2-9)/4.
\]
Writing the radial factor as $A+B\|\bm z\|^2$, use $\int\|\bm z\|^2K(\bm z)d\bm z=3/13$ and $\int\|\bm z\|^4K(\bm z)d\bm z=1/13$. The constant and second-moment conditions give
\[
\begin{pmatrix}1&3/13\\3/13&1/13\end{pmatrix}\begin{pmatrix}A\\B\end{pmatrix}=\begin{pmatrix}0\\3/13\end{pmatrix},\qquad (A,B)=(-9/4,39/4).
\]
The linear and mixed moments vanish by symmetry. At $c=1$, take a unit vector $\bm e$ and $u=\|\bm y\|^2<1$ for $\bm y\perp\bm e$. Direct integration gives
\begin{align*}
\frac{\int t^2K(\bm y+t\bm e)\,dt}{\int K(\bm y+t\bm e)\,dt}&=\frac{1-u}{11},\\
\frac{\int K_1(\bm y+t\bm e)\,dt}{\int K(\bm y+t\bm e)\,dt}&=\frac14\{13-39u-39(1-u)/11\}=\frac{52-195u}{22}.
\end{align*}
The squared line integral of $K$ is proportional to $(1-u)^9$. Radial integration in the normal plane yields
\begin{align*}
\frac{\omega_{K_1}(\bm e)}{\omega_K(\bm e)}&=\frac{\int_0^1(52-195u)^2(1-u)^9\,du}{22^2\int_0^1(1-u)^9\,du}\\
&=\frac{52^2-2(52)(195)/11+2(195)^2/(11\cdot12)}{22^2}=\frac{2873}{968}.
\end{align*}
 For the straight field with isotropic noise, the corrected projected covariance and the raw covariance differ by this scalar ratio on the normal space. Therefore the raw statistic has the scaled chi-square limit asserted in the main text. The example is analytical and does not use Monte Carlo evidence.

\paragraph{Fixed-path covariance calculation.}
For fixed times $t_i,t_j\in[0,T]$, let $\bm N_i$ and $\bm N_j$ be orthonormal normal frames at those times. In this calculation put $\bm L_i(s)=\bm N_i^\top\bm U_i(t_i,s)$ and $\bm L_j(u)=\bm N_j^\top\bm U_j(t_j,u)$. Under the standing observation and path conditions, take any bounded compactly supported kernel $Q$. The exact cross-covariance of its integrated normal-coordinate noise scores is
\begin{align}\label{eq:finite-bandwidth-noise}
h^{d-1}\int_0^{t_i}\!\int_0^{t_j}\bm L_i(s)\left[\int_G Q_h\{\bm x_i(s)-\bm z\}Q_h\{\bm x_j(u)-\bm z\}\bm\Omega_{\ell_i\ell_j}(\bm z)\,d\bm z\right]
\bm L_j(u)^\top\,du\,ds.
\end{align}
This follows by conditioning on the design and applying Fubini. For constant noise cross-blocks and bandwidth small enough that the kernel supports along the paths lie inside $G$, changing variables in the spatial integral gives the factor $h^{-1}\Psi_Q\{(\bm x_j(u)-\bm x_i(s))/h\}$. Its matching-set limit follows from the covariance proof above. For the full fixed-path response score, define within this calculation
\[
\bm L_{i,h}(\bm z)=h^{(d-1)/2}\int_0^{t_i}\bm L_i(s)Q_h\{\bm x_i(s)-\bm z\}\,ds.
\]
The score is $\bm L_{i,h}(\bm X_r)\bm Y_{\ell_i r}$. By conditional centering,
\begin{align*}
\Cov\{\bm L_{i,h}(\bm X_r)\bm Y_{\ell_i r},\bm L_{j,h}(\bm X_r)\bm Y_{\ell_j r}\}&=\E\{\bm L_{i,h}(\bm X_r)\bm\Omega_{\ell_i\ell_j}(\bm X_r)\bm L_{j,h}(\bm X_r)^\top\}\\
&\qquad+\Cov\{\bm L_{i,h}(\bm X_r)\bm v_{\ell_i}(\bm X_r),\bm L_{j,h}(\bm X_r)\bm v_{\ell_j}(\bm X_r)\}.
\end{align*}
The first term is \eqref{eq:finite-bandwidth-noise}. By \cref{lem:projected-covariance}, $\bm L_i(s)\bm v_{\ell_i}\{\bm x_i(s)\}=\bm 0$. Consequently,
\begin{align*}
\bm L_{i,h}(\bm z)\bm v_{\ell_i}(\bm z)
&=h^{(d-1)/2}\int_0^{t_i}\bm L_i(s)Q_h\{\bm x_i(s)-\bm z\}[\bm v_{\ell_i}(\bm z)-\bm v_{\ell_i}\{\bm x_i(s)\}]\,ds.
\end{align*}
On the support of $Q_h$, the bracket has norm at most $Ch$ by local Lipschitz continuity. The lower-chord bound and the tube-volume estimate in Appendix~\ref{app:trajectory} give
\[
\|\bm L_{i,h}(\bm z)\bm v_{\ell_i}(\bm z)\|
\le Ch^{1-(d-1)/2}\ind\{\dist(\bm z,\bm x_i([0,t_i]))\le Ch\}
\]
and
\[
\E\|\bm L_{i,h}(\bm X_r)\bm v_{\ell_i}(\bm X_r)\|^2
\le Ch^{2-(d-1)}h^{d-1}=Ch^2.
\]
Write $\bm\Gamma_h^{\rm full}$ and $\bm\Gamma_h^{\rm noise}$ for the stacked normal-coordinate covariances of these response and noise scores. For a fixed family, Cauchy--Schwarz gives
\begin{equation}\label{eq:design-covariance-order}
\|\bm\Gamma_h^{\rm full}-\bm\Gamma_h^{\rm noise}\|_{\rm F}=O(h^2).
\end{equation}
The constant depends on the fixed fields, paths and kernel. This bound also applies to $Q=K_c$ for any fixed finite $c$. It explains why the design term vanishes in the projected limit without requiring it to be negligible at a practical bandwidth. The full adjusted-score reference uses $K_c$ for both response components; the linearized bias-corrected residual instead uses $K$ on the design component and $K_c$ on the noise component. Neither is the exact covariance of the nonlinear fitted residual.

\section{Numerical implementation and additional diagnostics}
\label{sec:numerical-appendix}
\subsection{Numerical implementation of the projected procedure}

For $d=3$, the statistic on valid calculations equals $\widehat{\bm R}_i^\top\widehat{\bm N}_i(\widehat{\bm N}_i^\top\widehat{\bm C}_{ii}\widehat{\bm N}_i)^{-1}\widehat{\bm N}_i^\top\widehat{\bm R}_i$, where $\widehat{\bm N}_i$ is any orthonormal normal frame. Thus $\widehat P_i=\exp(-\widehat T_i/2)$. The same theory holds in this coordinate form because the normal-coordinate inverse is the ambient pseudoinverse restricted to the normal plane.

The numerical estimator uses the same field and a grid-based minimum of the distance. The next result gives sufficient error requirements for transferring continuous-time validity to the computed statistic. It does not verify those requirements for a particular solver.

\begin{proposition}[Numerical stability of the projected test]
\label{prop:numerical-equivalence}
In this subsection a tilde denotes the numerical counterpart of a continuous estimator. Let the grid contain both endpoints of $[0,T]$ and let $\Delta t_n$ be its largest spacing. Denote the numerical path and propagated bias by $\widetilde{\bm{x}}_i$ and $\widetilde{\bm{B}}_i$, and let $\widetilde{\tau}_i$ minimize the numerical distance over the grid, with the same tie-breaking convention as for $\widehat\tau_i$. The numerical normal projector uses the kernel field evaluated at the numerical closest point. Define $\widetilde{\bm{\psi}}_{r,i}$ by numerical evaluation of the adjusted score in \eqref{eq:fitted-adjusted-score} at $\widetilde{\tau}_i$. Its continuous counterpart is the adjusted score at $\widehat\tau_i$ used in \eqref{eq:adjusted-covariance}. Define the numerical residual, projected covariance, test statistic and $p$-value by \eqref{eq:feasible-residual}, \eqref{eq:adjusted-covariance}, \eqref{eq:fitted-projected-covariance}, \eqref{eq:projected-statistic}, using these numerical quantities and the same fallback convention.
Suppose that, jointly for the fixed trajectory family,
\begin{equation}
\label{eq:num-path-error}
a_n\max_i\|\widetilde{\bm{x}}_i-\widehat{\bm{x}}_i\|_\infty=o_{\mathrm p}(1),
\end{equation}
\begin{equation}
\label{eq:num-bias-error}
a_n\max_i\|\widetilde{\bm{B}}_i-\widehat{\bm{B}}_i\|_\infty=o_{\mathrm p}(1),
\end{equation}
\begin{equation}
\label{eq:num-influence-error}
\max_i\frac1n\sum_{r=1}^n\|\widetilde{\bm{\psi}}_{r,i}-\widehat{\bm{\psi}}_{r,i}\|^2=o_{\mathrm p}(1),
\end{equation}
\begin{equation}
\label{eq:num-grid-error}
a_n(\Delta t_n)^2=o(1).
\end{equation}
The supremum-norm requirements \eqref{eq:num-path-error} and \eqref{eq:num-bias-error} can be taken over the grid, since the proof compares numerical values with the continuous solutions only at grid times.
Under the standing conditions, the pilot conditions including \eqref{eq:pilot-bandwidth}, and \cref{ass:studentization}, suppose all true-null contacts are interior and that any additional numerical guards have failure probabilities tending to zero under these nulls. The requirement \eqref{eq:num-influence-error} is at the selected numerical time, not merely at the same fixed population time. Then for every true null,
\begin{equation}
\label{eq:numerical-statistic-transfer}
\widetilde{T}_i-\widehat T_i=o_{\mathrm p}(1),
\end{equation}
\begin{equation}
\label{eq:numerical-pvalue-transfer}
\widetilde{P}_i-\widehat P_i=o_{\mathrm p}(1).
\end{equation}
Consequently BY retains its asymptotic guarantee for the numerically computed procedure.
The statistic and $p$-value equivalences also hold at the local target of \cref{prop:local-projected-power} for a fixed reference contact, provided the same numerical error requirements and vanishing guard-failure probabilities hold at the corresponding selected times. The local conclusion transfers the marginal power formula, not an FDR assertion for a changing family of targets.
The weakened grid condition \eqref{eq:num-grid-error} uses the fact that the statistic projects
out tangential first-order time displacement. It does not relax the
separate $L^2$ error requirement for computed integrated influences.
\end{proposition}
\begin{proof}
Fix a true null $i$. Set $t_* =\widehat\tau_i$ and
$t_n=\widetilde{\tau}_i$, and let
$e_n=\max_j\|\widetilde{\bm{x}}_j-\widehat{\bm{x}}_j\|_\infty
=o_{\mathrm p}(a_n^{-1})$. The true contact is $\bm{x}_i(\tau_i)=\bm{a}$. A grid point
lies within $\Delta t_n$ of $\tau_i$. Using the minimizing property,
$\|\widehat{\bm{x}}_i-\bm{x}_i\|_\infty=O_{\mathrm p}(a_n^{-1})$, and bounded population
speed, we obtain
\[
\|\widetilde{\bm{x}}_i(t_n)-\bm{a}\|
=O_{\mathrm p}(a_n^{-1}+\Delta t_n).
\]
The individual lower-chord condition then gives
$|t_n-\tau_i|=O_{\mathrm p}(a_n^{-1}+\Delta t_n)$, while
the localization bound in Section~\ref{subsec:joint-contact-limit} gives
$|t_*-\tau_i|=O_{\mathrm p}(a_n^{-1})$.  Consequently, with
$\delta_n=t_n-t_*$,
\[
\delta_n=O_{\mathrm p}(a_n^{-1}+\Delta t_n)=o_{\mathrm p}(1),
\]
\[
a_n\delta_n^2=O_{\mathrm p}(a_n^{-1}+a_n\Delta t_n^2)=o_{\mathrm p}(1).
\]

Recall the estimated normal projector $\widehat{\bm{\Pi}}_i(t)$.
On a fixed neighborhood of the true contact time,
$\inf_t\|\widehat{\bm{v}}_{\ell_i}\{\widehat{\bm{x}}_i(t)\}\|$
is bounded away from zero with probability tending to one, while
$\sup_t(\|\widehat{\bm{v}}_{\ell_i}(\widehat{\bm{x}}_i(t))\|
+\|D\widehat{\bm{v}}_{\ell_i}(\widehat{\bm{x}}_i(t))\|)=O_{\mathrm p}(1)$.
Thus $\widehat{\bm{\Pi}}_i$ is $O_{\mathrm p}(1)$-Lipschitz in time and
$\widehat{\bm{x}}_i''(t)=D\widehat{\bm{v}}_{\ell_i}\{\widehat{\bm{x}}_i(t)\}
\widehat{\bm{v}}_{\ell_i}\{\widehat{\bm{x}}_i(t)\}$ is uniformly $O_{\mathrm p}(1)$.
Taylor expansion backward from $t_n$ gives
\[
\widehat{\bm{x}}_i(t_n)-\widehat{\bm{x}}_i(t_*)
=\delta_n\widehat{\bm{v}}_{\ell_i}\{\widehat{\bm{x}}_i(t_n)\}
+O_{\mathrm p}(\delta_n^2).
\]
As $\widehat{\bm{\Pi}}_i(t_n)\widehat{\bm{v}}_{\ell_i}\{\widehat{\bm{x}}_i(t_n)\}=0$,
$\|\widehat{\bm{x}}_i(t_*)-\bm{a}\|=O_{\mathrm p}(a_n^{-1})$, and
$\|\widehat{\bm{\Pi}}_i(t_n)-\widehat{\bm{\Pi}}_i(t_*)\|=O_{\mathrm p}(|\delta_n|)$,
\begin{align*}
&a_n\widehat{\bm{\Pi}}_i(t_n)\{\widehat{\bm{x}}_i(t_n)-\bm{a}\}
-a_n\widehat{\bm{\Pi}}_i(t_*)\{\widehat{\bm{x}}_i(t_*)-\bm{a}\}\\
&\quad=a_n\{\widehat{\bm{\Pi}}_i(t_n)-\widehat{\bm{\Pi}}_i(t_*)\}
\{\widehat{\bm{x}}_i(t_*)-\bm{a}\}
+a_n\widehat{\bm{\Pi}}_i(t_n)
\{\widehat{\bm{x}}_i(t_n)-\widehat{\bm{x}}_i(t_*)\}\\
&\quad=O_{\mathrm p}(|\delta_n|+a_n\delta_n^2)=o_{\mathrm p}(1).
\end{align*}
The numerical projector uses the same kernel field evaluated at
$\widetilde{\bm{x}}_i(t_n)$. Uniform derivative consistency and
$e_n=o_{\mathrm p}(a_n^{-1})$ imply
$\|\widetilde{\bm{\Pi}}_i-\widehat{\bm{\Pi}}_i(t_n)\|
=O_{\mathrm p}(e_n)$, and
\[
e_n a_n\|\widetilde{\bm{x}}_i(t_n)-\bm{a}\|
=O_{\mathrm p}\{(a_ne_n)(a_n^{-1}+\Delta t_n)\}=o_{\mathrm p}(1).
\]
The numerical path itself contributes $a_ne_n=o_{\mathrm p}(1)$.
Thus the projected, scaled distance vectors for $t_n$ and $t_*$
differ by $o_{\mathrm p}(1)$.

The integrated pilot expansion makes $a_n(\widehat{\bm B}_i-\bm B_i)$ tight. The scaled population bias is uniformly bounded and equicontinuous, since $a_nh^2=O(1)$ and the propagated bias coefficient is continuous. Together with the integrated pilot expansion, this gives boundedness in probability and asymptotic equicontinuity of the scaled fitted bias. In particular $a_n\|\widehat{\bm B}_i(t_n)-\widehat{\bm B}_i(t_*)\|=o_{\mathrm p}(1)$.
Combining this with the assumed uniform numerical bias error,
projector consistency, and the scaled distance comparison proves
$\widetilde{\bm{R}}_i-\widehat{\bm{R}}_i=o_{\mathrm p}(1)$.

Finally, the empirical $L^2$ influence approximation and
$n^{-1}\sum_r\|\widehat{\bm{\psi}}_{r,i}\|^2=O_{\mathrm p}(1)$ from
\cref{lem:adjusted-score} yield
$\widetilde{\bm{C}}_{ii}-\widehat{\bm{C}}_{ii}=o_{\mathrm p}(1)$ by
Cauchy--Schwarz. Normal-projector convergence and the normal-space rank argument in Appendix~\ref{app:contact} give
$\{\widetilde{\bm{V}}_i\}^+-\bm{V}_i^+=o_{\mathrm p}(1)$.
On the event of valid calculations, whose probability tends to one under the stated interior conditions,
\begin{align*}
\widetilde T_i-\widehat T_i=&(\widetilde{\bm R}_i-\widehat{\bm R}_i)^\top\widetilde{\bm V}_i^+\widetilde{\bm R}_i+\widehat{\bm R}_i^\top\widetilde{\bm V}_i^+(\widetilde{\bm R}_i-\widehat{\bm R}_i)+\widehat{\bm R}_i^\top(\widetilde{\bm V}_i^+-\widehat{\bm V}_i^+)\widehat{\bm R}_i=o_{\mathrm p}(1).
\end{align*}
Continuity of the chi-square survival function gives the second.
The fixed-family BY argument then applies
to the numerical marginal null limits.

For the local target $\bm a'$, the same grid-point comparison adds only $\|\bm{\delta}\|/a_n$ to the distance bound. The lower-chord inequality applied relative to $\bm{a}$ then adds a second term of this order, so $|t_n-\tau_i|=O_{\mathrm p}(a_n^{-1}+\Delta t_n)$ still holds. The continuous minimizing time at the shifted target satisfies $|t_*-\tau_i|=O_{\mathrm p}(a_n^{-1})$ by \cref{prop:local-projected-power}, and $\|\widehat{\bm{x}}_i(t_*)-\bm a'\|=O_{\mathrm p}(a_n^{-1})$. These are precisely the distance and time bounds used in the projected comparison above. The population bias bound is unchanged. Applying the selected-time numerical influence requirement at the local target and the covariance and rank conclusions of \cref{prop:local-projected-power} proves the same equivalences. Continuity of the noncentral limiting law at the fixed marginal critical value transfers \eqref{eq:local-contact-power}.
\end{proof}

These approximation requirements are explicit error targets.  They do
not assert that an arbitrary fixed-step solver already satisfies them.
For example, the first condition requires the trajectory discretization
error to be negligible relative to $a_n^{-1}$, while the third requires
an empirical $L^2$ quadrature check at the integrated-influence level.
The numerical and statistical errors are distinct, as discussed in the numerical analysis of \citet{Sakhanenko2012Numerical} and the
ODE stability theory of \citet{HairerNorsettWanner1993}.

\paragraph{Per-field numerical fallback.}
For a calculation at a prespecified target, set the computed $p$-value to one if the
numerical fit is invalid, the covariance in the normal space is singular,
or the closest grid time is an endpoint. Record the reason separately
for every curve and target. Do not drop the complete Monte Carlo
replication. For a true interior null, if the numerical approximation
conditions hold and failure probabilities vanish, the change occurs
with probability tending to zero. More generally, replacing an otherwise
valid $p$-value by one on any event can only decrease its marginal
lower-tail probability, so the marginal calibration argument for BY still
applies. This argument is about marginal validity, not monotonicity of
the realized FDP under removal of rejections. The continuous endpoint-null result in \cref{cor:by-contact} does not by itself establish the corresponding numerical transfer. Nor does the fallback repair miscalibration of the remaining values.
Nonrejection due to fallback is not evidence of
contact.

\subsection{Numerical and comparative diagnostics}\label{subsec:p2-diagnostics}
Fourth-order Runge--Kutta integration solves the estimated flow and fundamental matrix equation with time step $0.01$. The selected contact time minimizes Euclidean distance over the grid. The bias and integrated scores use trapezoidal quadrature and the covariance uses normalization $1/n$. In particular, the same pilot weights enter the propagated bias and the adjusted influence. The main-kernel support is checked at all Runge--Kutta evaluation points and pilot support at integration grid points through the selected time. The smallest-eigenvalue tolerance for the pilot Gram and normal covariance is $10^{-8}/n$ times the larger of one and the largest eigenvalue. The velocity tolerance is $10^{-8}/n$. Failed calculations, including endpoints, return a $p$-value of one and remain in the testing denominators. Grid path error is the maximum Euclidean distance from the population path over the evaluation grid. A separate refinement compares the same datasets at step $0.005$. Neither fixed grid certifies the continuous-time requirements of \cref{prop:numerical-equivalence}.

For numerical refinement, the first 20 correlated shared-segment datasets at $n=24{,}000$ are refitted using step $0.005$. Across the 980 matched method--curve--target calculations, the median and 95th percentile absolute $p$-value differences are $0.000087$ and $0.004934$, and the maximum is $0.025897$. One marginal $0.05$ decision changes and none of the guard indicators changes. This is a finite-grid sensitivity check, not a uniform approximation bound. The geometry study in \cref{subsec:simulation-limitations} examines substantial residual inflation. Neither study establishes uniform validity over shrinking transition widths.

\Cref{tab:p2-matched} summarizes the held-out marginal calibration comparison in \cref{subsec:p2-studentization}. Known-null quantiles are used for descriptive power comparisons only, and the standard errors ignore their estimation uncertainty. \Cref{tab:p2-covariance} compares estimated covariance and empirical residual covariance from disjoint halves of each simulation configuration. All reported full-matrix, scalar-rescaled and whitened errors use the same reference within a configuration. For the ten-curve experiments, one complete joint vector per configuration is unavailable. These vectors are excluded from the covariance diagnostic but all fallback $p$-values remain in the testing denominators. The replication records retain all guard indicators, exact $p$-values, Monte Carlo standard errors and paired differences.
\input{tables/p2_refit_comparison.tex}
\input{tables/p2_branch_comparison.tex}

Because methods with different marginal sizes cannot be compared on power alone, \cref{tab:p2-matched} uses null quantiles estimated on disjoint halves of the simulation datasets. Known-null labels enter this descriptive comparison only; the standard errors ignore uncertainty in the estimated cutoffs. These are marginal, not BY, power estimates.
\input{tables/p2_matched_calibration.tex}
\input{tables/p2_covariance_audit.tex}
\FloatBarrier

\section{Analytical benchmark calculation}\label{app:benchmark}
Set $d=3$, $L=m=2$, $\ell_i=i$, $G=[0,1]^3$, and
$T=0.56$.  The $C^3$ transition function is
\[
\phi(u)=
\begin{cases}
0,&u\le0,\\
35u^4-84u^5+70u^6-20u^7,&0<u<1,\\
1,&u\ge1.
\end{cases}
\]
For $u<v$ and $w>0$, the plateau function
$p_{u,v,w}(y)=\phi\{(y-u+w)/w\}\phi\{(v+w-y)/w\}$
equals one on $[u,v]$ and zero outside $[u-w,v+w]$.
Write $g(y)=0.12\{1-p_{0.40,0.58,0.12}(y)\}$. For $\bm{z}=(z_1,z_2,z_3)^\top$, define
\(\bm{v}_1(\bm{z})=(0,1,0)^\top\) and
\(\bm{v}_2(\bm{z})=\{g'(z_2),1,0\}^\top\). The corresponding trajectories are
\(\bm{x}_1(t)=(0.5,\ 0.22+t,\ 0.5)^\top\),
$\bm{x}_2(t)=\{0.5+g(0.22+t),\ 0.22+t,\ 0.5\}^\top$.
The trajectories satisfy $\dot{\bm{x}}_i=\bm{v}_i(\bm{x}_i)$, with the initial
points $\bm{x}_{0,i}=\bm{x}_i(0)$ for $i=1,2$.  Moreover,
\(\|\bm{x}_i(t)-\bm{x}_i(s)\|\ge|t-s|\) and
\[
\bm{x}_1(t)=\bm{x}_2(t)\quad\Longleftrightarrow\quad t\in[0.18,0.36].
\]
Thus each curve satisfies the lower-chord condition, although the two
curves share a segment of positive length.  The fixed target
$\bm{a}=(0.5,0.5,0.5)^\top$ has the unique interior contact time
$\tau_1=\tau_2=\tau=0.28$.  The shared segment preceding the contact
time is $[0.18,0.28]$, of length $0.10$. The remaining shared segment
has no contribution to the covariance evaluated at $\tau$.

\begin{figure}[!htbp]
\centering\includegraphics[width=0.82\linewidth]{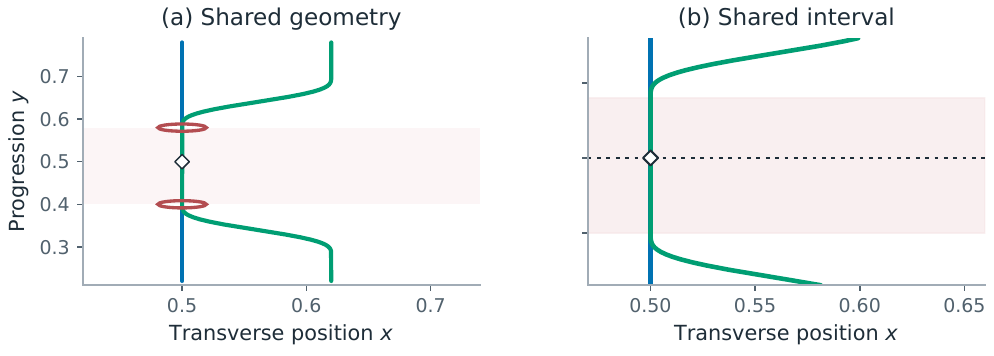}
\caption{Two-curve analytical benchmark. Shading and ellipses identify the shared interval; the diamond marks the target.}\label{fig:straight-branching-geometry}
\end{figure}
The observational design is
\(\bm{X}_r\overset{\mathrm{iid}}{\sim}\operatorname{Unif}([0,1]^3)\),
with \(\bm{Y}_{ir}=\bm{v}_i(\bm{X}_r)+\bm{\varepsilon}_{ir}\) for \(i=1,2\). The errors are \(\bm{\varepsilon}_{1r}=\sigma\bm{Z}_{1r}\) and
$\bm{\varepsilon}_{2r}=\sigma\{\rho\bm{Z}_{1r}+\sqrt{1-\rho^2}\,\bm{Z}_{2r}\}$,
where $\bm{Z}_{1r},\bm{Z}_{2r}$ are independent $\mathrm N_3(\bm 0,\bm I_3)$ vectors, independent of $\bm{X}_r$, and i.i.d. across $r$. Let $\sigma>0$ and $|\rho|<1$.  The same design point
$\bm{X}_r$ enters both field estimators.  In particular,
$\bm{\Omega}_{11}=\bm{\Omega}_{22}=\sigma^2\bm{I}_3$ and
$\bm{\Omega}_{12}=\bm{\Omega}_{21}=\rho\sigma^2\bm{I}_3$.
The conditional block-noise covariance is positive definite for
$|\rho|<1$.

\begin{proposition}[Exact covariance in the straight--branching model]
\label{prop:analytic-synthetic-covariance}
For the straight--branching model just specified, assume the standing kernel and bandwidth conditions, take the radial kernel of Section~\ref{subsec:straight-branching} and use $c=\infty$ for the projected covariance. Write $\bm e=(0,1,0)^\top$ for the common unit tangent at the target. Then
the Green matrices are \(\bm{U}_1(t,s)=\bm{I}_3\) and
\begin{equation}
\label{eq:synthetic-green-2}
\bm{U}_2(t,s)=
\begin{pmatrix}
1&g'(0.22+t)-g'(0.22+s)&0\\
0&1&0\\
0&0&1
\end{pmatrix}.
\end{equation}
At $\bm{a}$, both population normal projectors are
$\bm{\Pi}_1=\bm{\Pi}_2=\operatorname{diag}(1,0,1)$.  Consequently,
\begin{equation}
\label{eq:synthetic-cross-cov}
\bm{C}_{12}(\tau,\tau)=0.10\,\omega_K(\bm{e})\{\bm{e}\bm{e}^\top+\rho\sigma^2\bm{I}_3\},
\end{equation}
\begin{equation}
\label{eq:synthetic-projected-cross-cov}
\bm{\Pi}_1\bm{C}_{12}(\tau,\tau)\bm{\Pi}_2=0.10\,\rho\sigma^2\omega_K(\bm{e})\bm{\Pi}_1.
\end{equation}
The marginal projected covariance matrices satisfy
\begin{equation}
\label{eq:synthetic-normal-var}
\bm{V}_1=\tau\sigma^2\omega_K(\bm{e})\bm{\Pi}_1,
\end{equation}
\begin{equation}
\label{eq:synthetic-normal-var-2}
\bm{V}_2=\sigma^2\omega_K(\bm{e})
\begin{pmatrix}
\displaystyle\int_0^\tau\sqrt{1+g'(0.22+s)^2}\,ds&0&0\\
0&0&0\\
0&0&\displaystyle\int_0^\tau\frac{ds}{\sqrt{1+g'(0.22+s)^2}}
\end{pmatrix}.
\end{equation}
In particular, $\operatorname{rank}(\bm{V}_1)=\operatorname{rank}(\bm{V}_2)=2$
for every $\sigma>0$. Hence \cref{ass:studentization} holds.
The projected cross-covariance vanishes for $\rho=0$, even though the unprojected tangent covariance contains a random-design component.
\end{proposition}

\begin{proof}
The first field is constant, so $D\bm v_1=0$. For the second field,
\[
D\bm{v}_2(\bm{z})=
\begin{pmatrix}0&g''(z_2)&0\\0&0&0\\0&0&0\end{pmatrix}.
\]
Direct multiplication gives
\[
\partial_t\bm U_2(t,s)=\begin{pmatrix}0&g''(0.22+t)&0\\0&0&0\\0&0&0\end{pmatrix}
=D\bm v_2\{\bm x_2(t)\}\bm U_2(t,s),\qquad \bm U_2(s,s)=\bm I_3.
\]
Uniqueness gives \eqref{eq:synthetic-green-2}.
On $[0.18,0.36]$, $g=g'=0$, so both velocities equal $\bm{e}$ and
both Green matrices equal $\bm{I}_3$ for times within that interval.
The matching-time map is the identity.  Thus
\[
\bm C_{12}(\tau,\tau)=\omega_K(\bm e)\int_{0.18}^{0.28}(\bm e\bm e^\top+\rho\sigma^2\bm I_3)\,ds,
\]
which is \eqref{eq:synthetic-cross-cov}.  Since
$\bm{\Pi}_i \bm{e}=0$, the random-design term disappears after projection.

For a radial kernel, the line weight satisfies
$\omega_K(\bm{w})=\omega_K(\bm{e})/\|\bm{w}\|$ for every nonzero $\bm{w}$.
Along $\bm{x}_2$, $\|\bm{v}_2\|=\sqrt{1+g'^2}$.  Since
$g'(0.22+\tau)=0$,
\[
\bm{\Pi}_2\bm{U}_2(\tau,s)
=\begin{pmatrix}1&-g'(0.22+s)&0\\0&0&0\\0&0&1\end{pmatrix}.
\]
With $g'=g'(0.22+s)$ in the following integral, substitution in \eqref{eq:general-projected-covariance} gives
\[
\bm V_2=\sigma^2\omega_K(\bm e)\int_0^\tau\frac{1}{\sqrt{1+g'^2}}
\begin{pmatrix}1+g'^2&0&0\\0&0&0\\0&0&1\end{pmatrix}ds.
\]
For the straight path the corresponding integral is $\tau\bm\Pi_1$. Both normal eigenvalues are strictly positive because $\sigma>0$, $\tau>0$ and $\omega_K(\bm e)>0$.
\end{proof}
\section{Additional numerical studies and implementation details}\label{app:p2r-history}
\subsection{Simulation models}\label{app:simulation-models}
For the smooth-model experiments, $d=3$, $L=4$, $T=0.78$, and the unit-volume design domain is $G=[0,1.5]\times[-0.25,1.25]\times[5/18,13/18]$. Set $y=0.10+t$, $\bm a=(0.8,0.72,0.5)^\top$, and $f(y)=0.04\sin\{3(y-0.72)\}$. The coefficients are $(\vartheta_1,\ldots,\vartheta_4)=(-0.12,0,0.12,0)$ and $(s_1,\ldots,s_4)=(0,0,0,0.022)$. The crossing profiles are $g_i(y)=f(y)+\vartheta_i(y-0.72)+s_i$. For the shared-segment profiles, set
\[
g_i(y)=f(y)+\frac{\vartheta_i}{0.30^3}\{(0.40-y)_+^4+(y-0.72)_+^4\}+s_i.
\]
In either model the field and its population trajectory are
\[
\bm v_i(\bm z)=\big(g_i'(z_2)+0.03\{z_1-0.8-g_i(z_2)\}^2,1,0\big)^\top,
\]
and
\[
\bm x_i(t)=\{0.8+g_i(0.10+t),0.10+t,0.5\}^\top.
\]
Take $\bm x_{0,i}=\bm x_i(0)$ and $\ell_i=i$. Direct substitution verifies the ODE. Since $g_i\in C^3$, the fields are $C^2$. The longitudinal coordinate gives $\|\bm x_i(t)-\bm x_i(s)\|\ge |t-s|$. The first three trajectories meet $\bm a$ at $\tau_i=0.62$ and the fourth misses it. The first three meet only at the target in the crossing model and share a pre-contact interval of length 0.32 in the shared model. All paths lie in the interior of $G$. Gaussian errors have covariance $0.16^2(\bm Q\otimes\bm I_3)$, where $\bm Q=\bm I_4$ or $0.35\bm I_4+0.65\bm 1_4\bm 1_4^\top$. The global family uses curves 1--3, and the mixed family uses curves 1, 2 and 4. The kernel has coordinate second moment $1/13$, so the pilot functional uses $1/26$ times the sum of the scaled pure quadratic coefficients. The design and error draws are shared across methods within each dataset.

We next consider ten curves with two distinct matching groups. Retain the observation domain, target, horizon, base profile $f$ and off-path quadratic term of the smooth models. For indices $i=1,\ldots,10$, assign group $k_i=1$ to $i\in\{1,2,3,4,9\}$ and $k_i=2$ otherwise. For the two groups $k=1,2$, let $(\alpha_1,\alpha_2)=(-0.08,0.08)$ be the slopes and $(l_1,l_2)=(0.40,0.52)$ the longitudinal coordinates where alignment begins. Define
\[
g_i(y)= f(y)+\alpha_{k_i}(y-0.72)+\frac{\vartheta_i}{0.30^3}\{(l_{k_i}-y)_+^4+(y-0.72)_+^4\}+s_i,
\]
where the first eight coefficients $(\vartheta_1,\ldots,\vartheta_8)$ are $(-0.12,-0.04,0.04,0.12,-0.12,-0.04,0.04,0.12)$, the last two are $(-0.04,0.04)$, and the offsets are $(s_1,\ldots,s_{10})=(0,\ldots,0,0.022,0.05)$. The population paths are generated by the same field formula as in the smooth models. The first eight meet the target at $\tau=0.62$ and the last two do not. Within each group the pre-contact matching durations are $0.32$ and $0.20$, respectively. The two groups have different slopes at the contact, and their pre-contact matching sets have measure zero across groups. This follows by examining the finitely many polynomial pieces of the difference of their profiles, in which the common $f$ cancels and the difference of the group slopes is nonzero. The longitudinal coordinate again ensures the individual lower-chord bound. All fields are $C^2$ and all paths lie in the interior of the design domain.

For the geometry/noise factorial in \cref{fig:successive-matching}, keep the same field formula, domain, horizon, base profile and target. In the shared design use the first three shared profiles above. In the successive design define, for $l<r$,
\[
B_{l,r}(y)=256\{u(1-u)\}_+^4,\qquad u=(y-l)/(r-l).
\]
The bump is $C^3$ and vanishes outside $[l,r]$. The three profiles are
\begin{align*}
g_1(y)&=f(y),\\
g_2(y)&=f(y)+0.035B_{0.28,0.48}(y)+0.012B_{0.64,0.72}(y),\\
g_3(y)&=f(y)+0.035\{B_{0.02,0.28}(y)+B_{0.48,0.64}(y)\}-0.012B_{0.64,0.72}(y).
\end{align*}
On the pre-contact interval $y\in[0.10,0.72]$, curves 1 and 2 coincide on $[0.10,0.28]\cup[0.48,0.64]$ up to isolated matches, whereas curves 1 and 3 coincide on $[0.28,0.48]$ up to isolated matches. The remaining pair has only isolated matches. For the mixed family retain the first two profiles and replace the third by two copies of $g_3$ with offsets 0.022 and 0.065. These are lateral offsets rather than exact minimum distances. Each shifted profile is assigned a separate channel. The longitudinal coordinate guarantees the same lower-chord condition as before.

In both factorial geometries, let $\bm D=\operatorname{diag}(0.08^2,0.16^2,0.24^2)$ and $\bm Q=0.35\bm I_L+0.65\bm 1_L\bm 1_L^\top$, with $L=3$ or 4. Define the conditional Gaussian covariance by
\[
\bm\Omega_{\ell k}(\bm z)=Q_{\ell k}\bm A_\ell(\bm z)\bm A_k(\bm z)^\top,\qquad
\bm A_\ell(\bm z)=\bm R_{\theta_\ell(\bm z)}\bm D^{1/2},
\]
where $\bm R_\theta$ is the orthogonal rotation
\[
\bm R_\theta=\begin{pmatrix}\cos\theta&0&-\sin\theta\\0&1&0\\\sin\theta&0&\cos\theta\end{pmatrix}.
\]
Use $\theta_\ell(\bm z)=0$ in the constant arm and $\theta_\ell(\bm z)=\pi(z_2+0.25)/3+(\ell-1)\pi/6$ in the varying arm. This construction preserves the marginal eigenvalues and gives a continuous positive definite joint covariance by congruence of $\bm Q\otimes\bm I_3$ with the block-diagonal matrix of the $\bm A_\ell$. The varying arm need not have Kronecker structure. The fields, target and bandwidths are fixed across the noise arms. Global-null results combine 64 initial and 136 additional seed blocks; mixed-null results combine 24 initial and 76 additional blocks. Each cohort is paired across the four configurations. The sample-size continuation retains the successive geometry with $b=h$ and uses the first 100 global-null seed identifiers at both sample sizes, but the datasets are not nested.

\subsection{Successive-alignment covariance diagnostics}\label{app:successive-diagnostics}
For the first 32 global-null seed blocks of each arm, let $\overline{\bm\Gamma}^{\rm oracle}$ be the mean empirical covariance of the continuous fixed-path adjusted scores and $\overline{\widehat{\bm\Gamma}}$ the mean fitted covariance. All comparisons use the same population normal coordinates. The population references are computed by spatial and path quadrature, split at the bump boundaries. The matrix differences satisfy
\begin{align*}
\overline{\widehat{\bm\Gamma}}-\bm\Gamma_h^{\rm noise}
&=(\overline{\widehat{\bm\Gamma}}-\overline{\bm\Gamma}^{\rm oracle})+(\overline{\bm\Gamma}^{\rm oracle}-\bm\Gamma_h^{\rm full})+(\bm\Gamma_h^{\rm full}-\bm\Gamma_h^{\rm noise}).
\end{align*}
The terms quantify fitting effects, Monte Carlo discrepancy and design contribution, respectively. The norms in \cref{tab:successive-covariance} do not add. The archive also retains the separate linearized reference with the main kernel for design and effective kernel for noise, as in the expansion of \cref{lem:integrated-pilot}.
\input{tables/successive_covariance.tex}

To isolate the numerical and fitting operations, replace the continuous oracle quadrature, population pilot Gram rule, population path, population propagator, fixed contact time and population projector in that order. \Cref{tab:successive-replacements} reports the successive matrix changes. Path replacement changes the centers at which the empirical Gram rule is evaluated; time replacement changes the integration limit and terminal propagator. The decomposition is not causal. Holding the grid, empirical Gram rule, population time and normal frame fixed, write $\bm\Gamma(P,G)$ for the mean score covariance at a chosen path $P$ and propagator $G$ (local notation). The crossed comparison in \cref{tab:successive-interaction} uses the matrix contrast
\[
\bm\Gamma(\widehat P,\widehat G)-\bm\Gamma(\widehat P,G_0)
-\bm\Gamma(P_0,\widehat G)+\bm\Gamma(P_0,G_0).
\]
Its magnitude remains substantial at the larger sample size. This precludes attributing the total discrepancy to a path-only effect. The final fitted covariance is reproduced by the last replacement up to numerical roundoff.
\input{tables/successive_replacements.tex}
\input{tables/successive_interaction.tex}
\FloatBarrier

\Cref{tab:successive-larger} compares the successive design at two sample sizes. The paired FDR changes are $-2$ and $-1$ percentage points (MCSEs 1.41 and 1.74 points). Both the design contribution and fitted/full covariance discrepancy decrease descriptively. At $n=96{,}000$ increasing the split Gauss--Legendre order from 40 to 56 changes each of the six noise, full and linearized covariance references by less than $0.005\%$ in relative Frobenius norm. This is a refinement check, not a certified integration bound. A separate grid comparison at $n=24{,}000$ uses eight mixed-null datasets per arm, with steps 0.01 and 0.005. Across the 128 matched adjusted $p$-values the maximum absolute difference is 0.01633, with identical BY decisions and no fallback at either step. Neither diagnostic demonstrates uniform numerical accuracy. \Cref{tab:successive-uncertainty} records marginal lower tails and pointwise Monte Carlo intervals for the main factorial results.
\input{tables/successive_larger.tex}
\input{tables/successive_uncertainty.tex}
\FloatBarrier

\subsection{Additional experiments}

The additional geometry and distributional studies use the same unnormalized kernel, local quadratic bias functional, integrated response-linear scores, normal projection and BY rule as the current fits. They differ in numerical conventions. Covariance uses $1/(n-1)$ rather than $1/n$, and the time step is 0.005. The pilot requires at least 30 neighbors and a Gram condition number at most $10^9$. Both raw and adjusted normal covariance eigenvalues must exceed $10^{-10}$. The solver for these studies checks that grid states remain inside the domain with a small margin, not full kernel support at all Runge--Kutta stages. Invalid calculations and endpoint minima return one. The coupled covariance check can affect both comparators. The continuation in these studies uses $h=0.135(24000/n)^{1/6}$ and $b=0.20(24000/n)^{1/8}$, not the fixed-ratio sequences of the current refits. Consequently the studies are reported separately and not pooled. The continuation has $b/h\to\infty$ and satisfies \eqref{eq:pilot-bandwidth}. This does not certify its finite-grid implementation. The finite-sample comparisons are not a proof of numerical equivalence.

The numerical archive includes the implementation, fixed simulation plans, replication records and aggregation scripts. All precision and closing summaries are reconstructed from those records. Representative reruns reproduce stored $p$-values and guard statuses for three datasets (gentle short, sharp transition and correlated $t_8$).
\input{tables/p2r_tails.tex}
\FloatBarrier

The matched noise diagnostic in \cref{tab:noise-sensitivity} uses the long and intermediate trunk geometries. With covariance $\sigma^2(\bm Q\otimes\bm R)$, the baseline has $\sigma=0.16$ and identity factors. The half- and double-SD arms change only $\sigma$. The channel-correlation arm uses $\bm Q=0.35\bm I_3+0.65\bm 1_3\bm 1_3^\top$. The directional arm replaces $\bm R$ by a matrix with diagonal $(0.6,1,1.4)$ and $R_{13}=R_{31}=0.3$, all other off-diagonal entries zero. The combined arm changes both factors. The coordinate-correlation-only arm has unit diagonal, $R_{13}=R_{31}=0.45$ and independent channels. The comparison uses matched design and standardized errors. Its $B=32$ seed blocks are distinct in reporting from the 200-refit isotropic geometry study.
\input{tables/noise_sensitivity.tex}
\FloatBarrier

\begin{figure}[!htbp]
\centering\includegraphics[width=\linewidth]{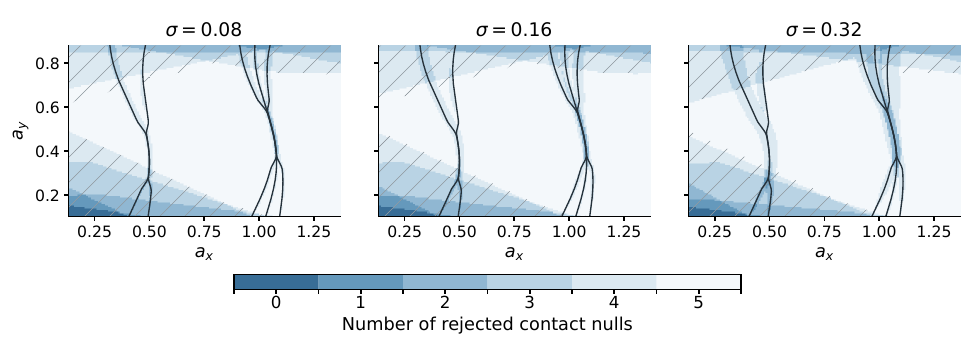}
\caption{Targetwise BY rejection counts for one matched five-curve realization at three measurement SDs. Population paths are black; hatching marks locations outside the common grid of targets without endpoint fallback. All panels use the same grid and color scale, with darker shades indicating fewer rejections. This is a descriptive map, not spatially pooled FDR control.}\label{fig:noise-maps}
\end{figure}
The maps in \cref{fig:noise-maps} use independent Gaussian channels. On the common grid of 11,364 points without endpoint fallback at any of the three noise levels (63.59\% of all grid points), the fractions with at least one nonrejected contact hypothesis are 6.09, 9.06 and 14.90 percent. These single-realization quantities illustrate resolution loss with increasing uncertainty; they do not estimate anatomical connection probabilities.
\FloatBarrier

\input{tables/p2_gaussian_reference.tex}
\Cref{tab:p2-gaussian} compares fitted FDR with the joint Gaussian references of \cref{cor:global-null-fdr} and \cref{thm:feasible-contact}. The population calculation uses the projected matching-set covariance, whereas the mean-estimate reference uses the mean adjusted normal covariance of complete true-null residual vectors from the first half of the datasets. The corresponding Gaussian statistics are studentized by their own marginal blocks. Each reference is evaluated with 500,000 Gaussian draws. Under the mixed-null limiting reference, the fixed regular noncontacts have $p$-values zero. At the simulated sample sizes the near alternative need not be rejected. The limiting reference is therefore not a finite-sample mixed-null FDR target. It also uses known true-null labels and is not a feasible estimator of FDR for observed data. Under the independent global-null law the ordered-uniform identity of \citet{Simes1986} gives the exact probability $q_0/H_m$. The similarity of the Gaussian references across the smooth configurations reflects this baseline and the relatively modest effect of their standardized correlations. The ten-curve calculation shows how group geometry and noise covariance enter the limiting rejection law without changing BY thresholds. The fitted global-null intervals are wide enough that many differences among these references cannot be distinguished reliably from Monte Carlo variation.

A separate experiment extends the distributional comparison to variance-preserving multivariate $t_8$ errors. Ten curves are arranged in three spatially separated bundles, with nested families of sizes 3, 5 and 10 and six prespecified targets. For a bundle label $k_i$ of channel $i$, the correlated Gaussian and $t_8$ arms use $0.16^2(\bm Q\otimes\bm R)$ with $Q_{ij}=0.4\ind\{i=j\}+0.2+0.4\ind\{k_i=k_j\}$ and
\[
\bm R=\begin{pmatrix}0.7&0&0.25\\0&1&0\\0.25&0&1.3\end{pmatrix}.
\]
The independent Gaussian arm uses identity factors. The $t_8$ arm multiplies each correlated Gaussian error row by $\sqrt{6/S_r}$, with independent $S_r\sim\chi^2_8$ independent of the Gaussian errors and design. This scaling preserves the error covariance. The three noise arms share 100 seed blocks. Each target is tested separately, not as a pooled family. The same numerical conventions apply as in the preceding study.
At target 6, three nulls coexist with two near and five far alternatives (FDR bound 1.5\%). The overall power in \cref{tab:p2r-closing} is driven by the far alternatives. Near power remains below 20\%. In the 32-seed correlated Gaussian continuation from $n=24{,}000$ to $96{,}000$, near power increases by 32.81 percentage points (MCSE 5.77). At the three-curve pair target, FDR decreases by 4.69 points (MCSE 4.11), too imprecisely to establish improved calibration.
\input{tables/p2r_closing.tex}
\FloatBarrier

\end{document}

%% file: tables/successive_performance.tex
\begin{table}[!htbp]
\centering\small\manuscripttable\setlength{\tabcolsep}{3pt}
\caption{Factorial comparison at $n=24{,}000$ and $b=h$. Global-null families have three nulls ($B=200$); mixed families have two nulls and two alternatives ($B=100$). All entries are percentages. Raw and adjusted use the same corrected residual. Mixed adjusted FDR includes dataset-level MCSE in parentheses. Null size and near/far power refer to the adjusted mixed-family statistic (size at marginal level $0.05$, power under BY). The mixed-family asymptotic FDR bound is $2.5\%$.}\label{tab:successive-performance}
\begin{tabular}{lrrrrrrr}
\toprule
& \multicolumn{2}{c}{Global FDR} & \multicolumn{2}{c}{Mixed FDR} & Null & Near & Far \\\cmidrule(lr){2-3}\cmidrule(lr){4-5} Geometry / noise & Raw & Adj. & Raw & Adj. (SE) & size & power & power \\
\midrule
Shared / constant & 48.5 & 3.5 & 19.50 & 1.17 (0.68) & 7.5 & 97 & 100 \\
Shared / varying & 42.5 & 3.0 & 21.83 & 1.83 (0.91) & 7.5 & 19 & 100 \\
Successive / constant & 42.5 & 2.0 & 18.83 & 2.67 (1.38) & 10.0 & 5 & 72 \\
Successive / varying & 47.5 & 2.5 & 22.00 & 1.50 (0.86) & 7.5 & 6 & 66 \\
\bottomrule
\end{tabular}
\end{table}

%% file: tables/p2_refit_comparison.tex
{\small\manuscripttable\setlength{\tabcolsep}{2.8pt}
\begin{longtable}{lllrrrrrr}
\caption{Independent full-refit comparison for the smooth models. Calibration, FDR, power, and null fallback are percentages. $B$ counts datasets. The last column is the median grid supremum path error; methods sharing a fitted path have the same path error. Global families have three nulls, and mixed families have two nulls and one noncontact. Raw and adjusted refer to covariance choices for bias-corrected residuals; parentheses give $b/h$.}\label{tab:p2-refits}\\
\toprule
Model & $B$ & Method & Null 5\% & Global & Mixed & Power & Fallback & Path err. \\
\midrule
\endfirsthead
\caption[]{Full-refit comparison (continued).}\\
\toprule
Model & $B$ & Method & Null 5\% & Global & Mixed & Power & Fallback & Path err. \\
\midrule
\endhead
\midrule\multicolumn{9}{r}{\small Continued on next page}\\
\endfoot
\bottomrule
\endlastfoot
Shared, corr., 24k & 200 & Undersmooth & 5.5 & 4.0 & 3.3 & 61.0 & 0.3 & 0.054 \\
Shared, corr., 24k & 200 & Uncorrected & 5.7 & 5.0 & 3.3 & 81.5 & 0.0 & 0.041 \\
Shared, corr., 24k & 200 & Raw (1) & 37.5 & 45.0 & 25.2 & 82.0 & 0.0 & 0.041 \\
Shared, corr., 24k & 200 & Adjusted (1) & 6.0 & 3.0 & 2.5 & 34.0 & 0.0 & 0.041 \\
Shared, corr., 24k & 200 & Raw (1.48) & 15.3 & 14.5 & 8.3 & 79.5 & 0.0 & 0.041 \\
Shared, corr., 24k & 200 & Adjusted (1.48) & 4.7 & 4.5 & 2.8 & 60.5 & 0.0 & 0.041 \\
Crossing, corr., 24k & 200 & Undersmooth & 7.5 & 2.5 & 1.5 & 58.0 & 1.0 & 0.049 \\
Crossing, corr., 24k & 200 & Uncorrected & 6.5 & 3.5 & 1.2 & 84.5 & 0.0 & 0.038 \\
Crossing, corr., 24k & 200 & Raw (1) & 41.3 & 60.0 & 30.5 & 79.0 & 0.0 & 0.038 \\
Crossing, corr., 24k & 200 & Adjusted (1) & 5.7 & 2.5 & 1.2 & 29.0 & 0.0 & 0.038 \\
Crossing, corr., 24k & 200 & Raw (1.48) & 17.7 & 17.5 & 10.2 & 82.5 & 0.0 & 0.038 \\
Crossing, corr., 24k & 200 & Adjusted (1.48) & 6.3 & 2.0 & 1.0 & 60.0 & 0.0 & 0.038 \\
Shared, ind., 24k & 200 & Undersmooth & 6.7 & 4.5 & 2.0 & 65.5 & 0.5 & 0.050 \\
Shared, ind., 24k & 200 & Uncorrected & 8.3 & 5.0 & 2.8 & 84.0 & 0.0 & 0.038 \\
Shared, ind., 24k & 200 & Raw (1) & 40.5 & 54.5 & 28.6 & 78.0 & 0.0 & 0.038 \\
Shared, ind., 24k & 200 & Adjusted (1) & 5.7 & 2.0 & 1.8 & 30.0 & 0.0 & 0.038 \\
Shared, ind., 24k & 200 & Raw (1.48) & 16.8 & 15.0 & 9.2 & 82.5 & 0.0 & 0.038 \\
Shared, ind., 24k & 200 & Adjusted (1.48) & 5.3 & 3.5 & 2.1 & 62.0 & 0.0 & 0.038 \\
Shared, corr., 96k & 100 & Undersmooth & 8.3 & 7.0 & 4.0 & 98.0 & 0.0 & 0.034 \\
Shared, corr., 96k & 100 & Uncorrected & 7.7 & 5.0 & 3.3 & 100.0 & 0.0 & 0.025 \\
Shared, corr., 96k & 100 & Raw (1) & 41.0 & 49.0 & 27.0 & 99.0 & 0.0 & 0.025 \\
Shared, corr., 96k & 100 & Adjusted (1) & 7.3 & 6.0 & 4.5 & 80.0 & 0.0 & 0.025 \\
Shared, corr., 96k & 100 & Raw (1.48) & 15.0 & 11.0 & 8.7 & 100.0 & 0.0 & 0.025 \\
Shared, corr., 96k & 100 & Adjusted (1.48) & 6.0 & 3.0 & 2.2 & 99.0 & 0.0 & 0.025 \\
\end{longtable}
}

%% file: tables/p2_branch_comparison.tex
{\small\manuscripttable\setlength{\tabcolsep}{3pt}
\begin{longtable}{llrrrrrr}
\caption{Ten-curve partial-branching model, 200 datasets per directional noise configuration. Percentages: null rejection at marginal level 5\%, global-null BY FDR on eight nulls, mixed-null BY FDR on ten curves, power for offsets 0.022 and 0.05, and null fallback. Mixed-family asymptotic upper bound: 4\%.}\label{tab:p2-branching}\\
\toprule
Noise & Method & Null 5\% & Global & Mixed & Near & Far & Fallback \\
\midrule
\endfirsthead
\caption[]{Partial-branching comparison (continued).}\\
\toprule
Noise & Method & Null 5\% & Global & Mixed & Near & Far & Fallback \\
\midrule
\endhead
\midrule\multicolumn{8}{r}{\small Continued on next page}\\
\endfoot
\bottomrule
\endlastfoot
Branch, $x$-low & Undersmooth & 8.6 & 6.5 & 4.0 & 98.5 & 99.0 & 1.2 \\
 & Uncorrected & 14.3 & 14.0 & 8.4 & 99.5 & 100.0 & 0.2 \\
 & Raw (1) & 37.4 & 57.0 & 31.6 & 98.5 & 100.0 & 0.2 \\
 & Adjusted (1) & 5.5 & 3.0 & 2.1 & 86.0 & 100.0 & 0.2 \\
Branch, $z$-low & Undersmooth & 7.1 & 5.0 & 3.6 & 19.0 & 83.5 & 1.4 \\
 & Uncorrected & 6.1 & 6.5 & 3.8 & 34.0 & 98.5 & 0.2 \\
 & Raw (1) & 37.9 & 53.5 & 37.7 & 55.0 & 94.0 & 0.2 \\
 & Adjusted (1) & 5.3 & 2.0 & 2.2 & 5.5 & 54.0 & 0.2 \\
\end{longtable}
}

%% file: tables/p2_matched_calibration.tex
{\small\manuscripttable\setlength{\tabcolsep}{3pt}
\begin{longtable}{llrrr}
\caption{Descriptive marginal power at approximately matched calibration. Each half of the independent datasets supplies a pooled empirical 5\% null quantile used on the other half; known null labels are used only for this diagnostic. The resulting marginal power is not BY power. MCSE is the dataset-level descriptive standard error, ignoring variability of the estimated cutoffs.}\label{tab:p2-matched}\\
\toprule
Model & Method & Held-out null (\%) & Near power (\%) & MCSE (\%) \\
\midrule
\endfirsthead
\caption[]{Matched-calibration comparison (continued).}\\
\toprule
Model & Method & Held-out null (\%) & Near power (\%) & MCSE (\%) \\
\midrule
\endhead
\midrule\multicolumn{5}{r}{\small Continued on next page}\\
\endfoot
\bottomrule
\endlastfoot
Shared, corr., 24k & Undersmooth & 4.7 & 79.5 & 2.9 \\
 & Adjusted (1) & 4.8 & 53.0 & 3.5 \\
 & Adjusted (1.48) & 5.3 & 79.0 & 2.9 \\
Crossing, corr., 24k & Undersmooth & 4.8 & 74.0 & 3.1 \\
 & Adjusted (1) & 5.0 & 47.0 & 3.5 \\
 & Adjusted (1.48) & 5.0 & 80.5 & 2.8 \\
Shared, ind., 24k & Undersmooth & 5.0 & 77.0 & 3.0 \\
 & Adjusted (1) & 5.5 & 52.5 & 3.5 \\
 & Adjusted (1.48) & 4.7 & 79.0 & 2.9 \\
Shared, corr., 96k & Undersmooth & 4.7 & 99.0 & 1.0 \\
 & Adjusted (1) & 5.0 & 92.0 & 2.7 \\
 & Adjusted (1.48) & 5.7 & 100.0 & 0.0 \\
Branch, $x$-low & Undersmooth & 4.9 & 99.0 & 0.7 \\
 & Adjusted (1) & 5.1 & 96.5 & 1.3 \\
Branch, $z$-low & Undersmooth & 4.6 & 45.0 & 3.5 \\
 & Adjusted (1) & 4.8 & 23.0 & 3.0 \\
\end{longtable}
}

%% file: tables/p2_covariance_audit.tex
{\small\manuscripttable\setlength{\tabcolsep}{3pt}
\begin{longtable}{llrrrrr}
\caption{Split-dataset covariance comparison. The first half supplies mean estimated covariance and the second half supplies the empirical covariance of corrected residuals in population normal coordinates. The last three columns report relative Frobenius discrepancies (percent), with no rescaling, after optimal scalar rescaling, and for whitened off-diagonal blocks. The reference is a finite Monte Carlo covariance, not a known covariance.}\label{tab:p2-covariance}\\
\toprule
Model & Method & Train/ref. & Trace ratio & Full & Rescaled & Whitened \\
\midrule
\endfirsthead
\caption[]{Split-dataset covariance comparison (continued).}\\
\toprule
Model & Method & Train/ref. & Trace ratio & Full & Rescaled & Whitened \\
\midrule
\endhead
\midrule\multicolumn{7}{r}{\small Continued on next page}\\
\endfoot
\bottomrule
\endlastfoot
Shared, corr., 24k & Raw (1) & 100/100 & 0.32 & 69.0 & 24.4 & 17.7 \\
 & Adjusted (1) & 100/100 & 1.02 & 25.1 & 24.5 & 17.3 \\
Crossing, corr., 24k & Raw (1) & 100/100 & 0.31 & 68.9 & 19.2 & 36.5 \\
 & Adjusted (1) & 100/100 & 0.96 & 17.5 & 16.6 & 27.2 \\
Shared, ind., 24k & Raw (1) & 100/100 & 0.32 & 71.1 & 26.2 & 100.3 \\
 & Adjusted (1) & 100/100 & 0.98 & 25.7 & 25.6 & 98.9 \\
Shared, corr., 96k & Raw (1) & 50/50 & 0.34 & 69.1 & 28.3 & 21.4 \\
 & Adjusted (1) & 50/50 & 1.03 & 28.6 & 28.3 & 21.8 \\
Branch, $x$-low & Raw (1) & 100/99 & 0.34 & 66.2 & 30.6 & 44.6 \\
 & Adjusted (1) & 100/99 & 1.06 & 25.9 & 24.7 & 32.4 \\
Branch, $z$-low & Raw (1) & 100/99 & 0.32 & 66.8 & 30.0 & 44.9 \\
 & Adjusted (1) & 100/99 & 0.99 & 22.4 & 21.5 & 30.4 \\
\end{longtable}
}

%% file: tables/successive_covariance.tex
\begin{table}[!htbp]
\centering\small\manuscripttable\setlength{\tabcolsep}{3pt}
\caption{Covariance decomposition at $n=24{,}000$ using the first 32 global-null seed blocks. All entries are relative Frobenius discrepancies in percent. The first four columns use the noise-only reference norm; the last uses the full fixed-path reference norm. The increments are matrix differences and their norms need not add.}\label{tab:successive-covariance}
\begin{tabular}{lrrrrr}
\toprule
Geometry / noise & Fit--oracle & Oracle--full & Design & Fit--noise & Fit--full \\
\midrule
Shared / constant & 4.63 & 3.85 & 0.23 & 1.96 & 1.90 \\
Shared / varying & 3.29 & 3.38 & 0.24 & 3.18 & 3.07 \\
Successive / constant & 31.45 & 3.76 & 34.29 & 63.79 & 29.42 \\
Successive / varying & 35.25 & 4.52 & 35.28 & 70.40 & 32.93 \\
\bottomrule
\end{tabular}
\end{table}

%% file: tables/successive_replacements.tex
\begin{table}[!htbp]
\centering\small\manuscripttable\setlength{\tabcolsep}{3pt}
\caption{Ordered replacements of the continuous fixed-path oracle score, using 32 seed blocks per arm. Increments and total are norms of differences of mean covariances, divided by the continuous-oracle norm, in percent. Path replacement reevaluates the empirical Gram weights at the moved centers. The time replacement also changes the terminal propagator.}\label{tab:successive-replacements}
\begin{tabular}{llrrrrrrr}
\toprule
$n$ & Geometry / noise & Grid & Gram & Path & Green & Time & Proj. & Total \\
\midrule
24k & Shared / constant & 0.06 & 0.66 & 1.36 & 6.73 & 2.91 & 0.88 & 4.46 \\
24k & Shared / varying & 0.06 & 0.73 & 1.49 & 3.56 & 2.39 & 1.45 & 3.19 \\
24k & Successive / constant & 0.09 & 1.82 & 28.83 & 9.16 & 8.64 & 5.24 & 28.56 \\
96k & Successive / constant & 0.12 & 1.12 & 25.98 & 8.22 & 9.71 & 12.18 & 26.79 \\
24k & Successive / varying & 0.09 & 2.02 & 29.18 & 6.29 & 8.05 & 5.74 & 28.80 \\
96k & Successive / varying & 0.12 & 1.30 & 26.54 & 6.04 & 9.54 & 11.59 & 24.60 \\
\bottomrule
\end{tabular}
\end{table}

%% file: tables/successive_interaction.tex
\begin{table}[!htbp]
\centering\small\manuscripttable\setlength{\tabcolsep}{3pt}
\caption{Crossed path and Green replacements in the same 32-seed diagnostic. The grid, empirical Gram rule, population contact time and population normal frame are fixed. Entries are relative norms in percent, using the same denominator as \cref{tab:successive-replacements}. $P_0,G_0$ are the population path and propagator; hats denote fitted counterparts.}\label{tab:successive-interaction}
\begin{tabular}{llrrrrr}
\toprule
& & \multicolumn{2}{c}{Path change given} & \multicolumn{2}{c}{Green change given} & \\\cmidrule(lr){3-4}\cmidrule(lr){5-6} $n$ & Geometry / noise & $G_0$ & $\widehat G$ & $P_0$ & $\widehat P$ & Interaction \\
\midrule
24k & Shared / constant & 1.36 & 1.01 & 6.17 & 6.73 & 0.81 \\
24k & Shared / varying & 1.49 & 1.16 & 2.90 & 3.56 & 1.03 \\
24k & Successive / constant & 28.83 & 5.26 & 38.06 & 9.16 & 32.92 \\
96k & Successive / constant & 25.98 & 9.37 & 38.24 & 8.22 & 33.61 \\
24k & Successive / varying & 29.18 & 2.92 & 34.12 & 6.29 & 30.61 \\
96k & Successive / varying & 26.54 & 7.72 & 34.04 & 6.04 & 32.20 \\
\bottomrule
\end{tabular}
\end{table}

%% file: tables/successive_larger.tex
\begin{table}[!htbp]
\centering\small\manuscripttable\setlength{\tabcolsep}{3pt}
\caption{Successive alignment at two sample sizes, using the same 100 seed identifiers per arm (not nested datasets). FDR and pointwise exact 95\% intervals are in percent. Design is relative to the noise-only covariance; fitted versus full and full versus matching use the respective latter reference norms. The population comparisons are deterministic quadrature, not Monte Carlo rates.}\label{tab:successive-larger}
\begin{tabular}{lrrrrrr}
\toprule
Noise & $n$ & FDR & FDR CI & Design (\%) & Fit--full (\%) & Full--limit (\%) \\
\midrule
Constant & 24k & 3.0 & [0.62, 8.52] & 34.29 & 27.97 & 67.40 \\
Constant & 96k & 1.0 & [0.03, 5.45] & 24.85 & 24.76 & 59.31 \\
Varying & 24k & 2.0 & [0.24, 7.04] & 35.28 & 32.36 & 57.03 \\
Varying & 96k & 1.0 & [0.03, 5.45] & 25.53 & 23.65 & 49.56 \\
\bottomrule
\end{tabular}
\end{table}

%% file: tables/successive_uncertainty.tex
\begin{table}[!htbp]
\centering\small\manuscripttable\setlength{\tabcolsep}{3pt}
\caption{Additional calibration and uncertainty for \cref{tab:successive-performance}. Tail denotes the mean marginal null rejection frequency at the first BY cutoff. Intervals are pointwise exact 95\% binomial intervals for global-null rejection and individual alternative power. All entries are percentages. The first cutoffs are $0.05/(3H_3)$ and $0.05/(4H_4)$, respectively.}\label{tab:successive-uncertainty}
\begin{tabular}{lrrrrrr}
\toprule
Geometry / noise & Global size & Global tail & Global FDR CI & Mixed tail & Near CI & Far CI \\
\midrule
Shared / constant & 5.50 & 1.17 & [1.42, 7.08] & 1.50 & [91.5, 99.4] & [96.4, 100.0] \\
Shared / varying & 3.67 & 1.00 & [1.11, 6.42] & 1.00 & [11.8, 28.1] & [96.4, 100.0] \\
Successive / constant & 4.17 & 0.67 & [0.55, 5.04] & 1.00 & [1.6, 11.3] & [62.1, 80.5] \\
Successive / varying & 4.33 & 0.83 & [0.82, 5.74] & 1.00 & [2.2, 12.6] & [55.8, 75.2] \\
\bottomrule
\end{tabular}
\end{table}

%% file: tables/p2r_tails.tex
\begin{table}[!htbp]\centering\small
\caption{Earlier precision study: null lower tails and global-null FDR (percent). Each row uses 200 datasets. The first BY threshold is 0.00909; its uniform reference is 0.909 percent. The last three rows are historical transition stress settings not displayed in the main figure.}\label{tab:p2r-tails}
\begin{tabular}{lrrrr}\toprule Geometry & Raw FDR & Adjusted FDR & First BY tail & 5\% tail \\ \midrule
Crossing & 19.00 & 3.50 & 1.17 & 6.67 \\
Merging & 17.50 & 4.50 & 1.50 & 5.67 \\
Branching & 24.50 & 4.00 & 1.50 & 6.50 \\
Short trunk & 17.50 & 4.50 & 1.50 & 5.33 \\
Long trunk & 22.00 & 3.50 & 1.33 & 7.00 \\
Intermediate trunk & 19.50 & 3.50 & 1.33 & 6.00 \\
Bent 3D trunk & 19.50 & 3.50 & 1.17 & 6.00 \\
Late merging & 21.50 & 6.50 & 2.17 & 6.67 \\
Late trunk & 21.00 & 5.50 & 2.00 & 6.67 \\
\midrule
Historical moderate transition & 25.50 & 12.00 & 4.33 & 9.00 \\
Historical long trunk & 33.50 & 14.50 & 5.17 & 11.67 \\
Historical sharp transition & 50.00 & 36.00 & 13.50 & 19.67 \\
\bottomrule\end{tabular}\end{table}

%% file: tables/noise_sensitivity.tex
\begin{table}[!htbp]
\centering\small\manuscripttable\setlength{\tabcolsep}{3pt}
\caption{Matched noise diagnostic ($B=32$ per setting, $n=24{,}000$, historical numerical conventions). FDR at the global-null target and power at offset $0.010$ are percentages. The last three columns use mean fitted adjusted score covariances: out-of-plane variance relative to the independent baseline, correlation between the first two out-of-plane components, and mean within-curve normal cross-covariance.}\label{tab:noise-sensitivity}
\begin{tabular}{llrrrrr}
\toprule
Geometry & Noise & FDR & Power & Variance ratio & Correlation & Cross-cov. \\
\midrule
Long trunk & Half SD & 6.2 & 95.8 & 0.249 & -0.020 & -0.0000 \\
Long trunk & Independent & 6.2 & 28.1 & 1.000 & -0.021 & -0.0001 \\
Long trunk & Double SD & 6.2 & 6.2 & 4.059 & -0.024 & -0.0005 \\
Long trunk & Channel corr. & 6.2 & 33.3 & 0.975 & 0.635 & -0.0001 \\
Long trunk & Directional & 6.2 & 18.8 & 1.403 & -0.031 & 0.0027 \\
Long trunk & Both & 6.2 & 28.1 & 1.358 & 0.629 & 0.0026 \\
Long trunk & Coordinate corr. & 6.2 & 34.4 & 1.001 & -0.035 & 0.0041 \\
Intermediate & Half SD & 3.1 & 95.8 & 0.248 & -0.023 & -0.0001 \\
Intermediate & Independent & 3.1 & 25.0 & 1.000 & -0.024 & -0.0001 \\
Intermediate & Double SD & 3.1 & 9.4 & 4.066 & -0.026 & -0.0006 \\
Intermediate & Channel corr. & 3.1 & 33.3 & 0.974 & 0.602 & -0.0001 \\
Intermediate & Directional & 3.1 & 17.7 & 1.404 & -0.033 & 0.0026 \\
Intermediate & Both & 3.1 & 30.2 & 1.357 & 0.597 & 0.0025 \\
Intermediate & Coordinate corr. & 3.1 & 34.4 & 1.002 & -0.037 & 0.0040 \\
\bottomrule
\end{tabular}
\end{table}

%% file: tables/p2_gaussian_reference.tex
\begin{table}[!htbp]
\centering\small\manuscripttable
\caption{Gaussian and fitted BY rejection probabilities (percent). The limiting reference uses population normal covariance. The mean-estimate reference uses adjusted covariance matrices from the first half of complete vectors. Mixed-null Gaussian references set alternative $p$-values to zero. Fitted global-null intervals are exact individual 95\% binomial intervals. Gaussian references use 500,000 draws each.}\label{tab:p2-gaussian}
\begin{tabular}{lrrrrrr}
\toprule
Model & Limit & Mean est. & Fitted & 95\% CI & Mixed limit & Mixed fit \\
\midrule
Shared, corr., 24k & 2.7 & 2.5 & 3.0 & [1.1, 6.4] & 1.8 & 2.5 \\
Crossing, corr., 24k & 2.7 & 2.7 & 2.5 & [0.8, 5.7] & 1.8 & 1.2 \\
Shared, ind., 24k & 2.7 & 2.8 & 2.0 & [0.5, 5.0] & 1.8 & 1.8 \\
Shared, corr., 96k & 2.7 & 2.5 & 6.0 & [2.2, 12.6] & 1.8 & 4.5 \\
Branch, $x$-low & 1.8 & 1.8 & 3.0 & [1.1, 6.4] & 1.4 & 2.1 \\
Branch, $z$-low & 1.8 & 1.7 & 2.0 & [0.5, 5.0] & 1.4 & 2.2 \\
\bottomrule
\end{tabular}
\end{table}

%% file: tables/p2r_closing.tex
{\small
\begin{longtable}{lrrrr}
\caption{Earlier ten-curve mixed-null study at target 6 ($m_0=3$, $B=100$ per noise arm). Entries are percentages; parentheses give dataset-level Monte Carlo standard errors.}\label{tab:p2r-closing}\\
\toprule
Noise & FDR & Power & Near power & Far power \\
\midrule
\endfirsthead
\caption[]{Ten-curve mixed-null comparison (continued).}\\
\toprule
Noise & FDR & Power & Near power & Far power \\
\midrule
\endhead
\midrule\multicolumn{5}{r}{\small Continued on next page}\\
\endfoot
\bottomrule
\endlastfoot
Correlated Gaussian & 1.08 (0.44) & 76.43 (0.68) & 17.50 (2.40) & 100.00 (0.00) \\
Correlated $t_8$ & 0.50 (0.29) & 77.00 (0.76) & 19.50 (2.65) & 100.00 (0.00) \\
Independent Gaussian & 0.67 (0.33) & 74.00 (0.55) & 9.00 (1.93) & 100.00 (0.00) \\
\end{longtable}
}